\documentclass[11pt,letterpaper]{article}
\usepackage[T1]{fontenc}
\usepackage[utf8]{inputenc}
\usepackage{lmodern}
\usepackage[margin=1in]{geometry}
\usepackage{amsmath,amssymb,amsthm,mathtools}
\usepackage{microtype,booktabs,array,enumitem}
\usepackage[numbers,sort&compress]{natbib}
\usepackage{tikz}
\usepackage{flafter}
\usepackage{needspace}
\usepackage[section]{placeins}
\usepackage{xcolor}
\usepackage{comment}
\definecolor{inkblue}{RGB}{25,60,95}
\definecolor{softgray}{RGB}{90,95,100}
\usepackage[colorlinks=true,linkcolor=inkblue,citecolor=inkblue,urlcolor=inkblue]{hyperref}
\usepackage{fancyhdr}
\setlist{topsep=4pt,itemsep=3pt,parsep=0pt}
\newcommand{\R}{\mathbb R}
\newcommand{\Z}{\mathbb Z}
\newcommand{\E}{\mathbb E}
\newcommand{\PP}{\mathbb P}
\newcommand{\cN}{\mathcal N}
\newcommand{\cC}{\mathcal C}
\newcommand{\Id}{I}
\newcommand{\1}{\mathbf 1}
\newcommand{\eps}{\varepsilon}
\DeclareMathOperator{\tr}{tr}
\DeclareMathOperator{\supp}{supp}
\DeclareMathOperator{\vol}{vol}
\newtheorem{theorem}{Theorem}[section]
\newtheorem{lemma}[theorem]{Lemma}
\newtheorem{proposition}[theorem]{Proposition}
\newtheorem{corollary}[theorem]{Corollary}
\theoremstyle{remark}
\newtheorem{remark}[theorem]{Remark}
\numberwithin{equation}{section}
\hypersetup{pdftitle={Strict convexity of hive surface tension},pdfauthor={Hariharan Narayanan and Truong Vu},pdfsubject={Strict convexity, periodic concentration, and variational rigidity for hives},pdfkeywords={hives, surface tension, optimal transport, large deviations}}
\title{Strict convexity of hive surface tension}
\author{Hariharan Narayanan\thanks{School of Technology and Computer Science, TIFR} \and Truong Vu\thanks{Departments of Mathematics and Computational Medicine, UCLA}}
\date{December 3, 2026}
\begin{document}
\maketitle
\begin{abstract}
We prove strict convexity throughout the positive orthant of the
surface tension defined by normalized volumes of periodic hive
polytopes. Consequently, uniform mean-zero periodic hives have height
$o(n^2)$ and first differences $o(n)$ in probability for every positive
curvature parameter; the corresponding normalized norms also converge
to zero in every finite moment.

The proof combines finite modifications with quadratic optimal
transport between the uniform laws on periodic hive polytopes.
A quadratic approximation of stationary curvature fields permits a
finite modification that saturates any prescribed rhombus inequality.
Forward and inverse flux estimates then turn an assumed affine segment
of the entropy into equality of the sets of admissible finite
perturbations in coupled local limits. This equality identifies their slacks and
hence their parameters, without ergodicity or differentiability of
the surface tension.

A relative-energy identity controls singular curvature and gives
stability of continuum periodic near minimizers in total variation of
curvature and in $W^{1,\infty}$, uniformly on compact parameter sets.
For the triangular continuum variational problem, strict convexity
identifies the absolutely continuous curvature of all minimizers.
The boundary energy identifies their common diagonal trace and gives
unconditional concentration of that trace. A single minimizer with no
singular curvature in one rhombus orientation suffices for uniqueness
of the full surface and a conditional limit shape. An explicit
construction shows why strict convexity of the integrand alone does
not establish strict convexity of the full functional on hives with
measure-valued Hessians.
\end{abstract}
\vspace{.3in}

\section{Introduction}\label{sec:setup}

The surface tension of a random hive describes the exponential volume growth of height configurations subject to bounds on their discrete curvature. Narayanan--Sheffield~\cite{NarayananSheffield2024} established the periodic volume limit and used the resulting function in large-deviation principles for random hives and for spectra of sums of random matrices. They asked whether this surface tension is strictly convex~\cite[Section 9, problem 1]{NarayananSheffield2024}. We prove strict convexity for every positive parameter vector.

The difficulty is to preserve strictness as the number of height variables tends to infinity. Concavity of the finite-dimensional logarithmic volumes gives convexity of the limiting surface tension, but its strictness requires additional control. Our proof obtains that control by combining two statements: a finite perturbation can exhaust the slack of any chosen rhombus in a local limit, and affinity of the limiting entropy would force two such limits to have exactly the same admissible finite perturbations. These statements recover the parameter vector from the local constraints.

\subsection{The model and the main theorem}

Let $e_1=(1,0)$, $e_2=(0,1)$, and $e_{12}=e_1+e_2$. For a lattice function $g$, write $D_vg(z)=g(z+v)-g(z)$ and define
\[
 \Delta_0=D_{e_1}D_{e_{12}},\qquad
 \Delta_1=-D_{e_1}D_{e_2},\qquad
 \Delta_2=D_{e_2}D_{e_{12}}.
\]
Each operator annihilates affine functions. For $n\ge5$, we set
\[
 \mathbb T_n=(\Z/n\Z)^2,\qquad N=n^2,\qquad d=N-1,
 \qquad H_n=\left\{x\in\R^{\mathbb T_n}:\sum_{z\in\mathbb T_n}x(z)=0\right\}.
\]
The rhombus operators are periodic on $\mathbb T_n$. For $a=(a_0,a_1,a_2)\in(0,\infty)^3$, let
\begin{equation}
 \begin{aligned}
 P_n(a)&=\{x\in H_n:\Delta_i x(z)\le a_i
                    \text{ for every }i\in\{0,1,2\},\ z\in\mathbb T_n\},\\
 V_n(a)&=\vol_d P_n(a),\qquad
 F_n(a)=\log V_n(a),\qquad f_n(a)=\frac{F_n(a)}N.
 \end{aligned}
 \label{eq:polytopes}
\end{equation}
Here $\vol_d$ is Euclidean Lebesgue measure on the mean-zero space
$H_n$, with its inherited inner product. The two counts have different
roles: $N=n^2$ is the number of lattice sites and normalizes entropy,
whereas $d=N-1$ is the dimension of the space on which volume and
transport are computed. In particular, $\tr I_{H_n}=d$ even though
$F_n$ is divided by $N$.

For $x\in P_n(a)$, the nonnegative quantity $a_i-\Delta_i x(z)$ is
the \emph{slack} of the constraint at $(i,z)$. It measures the remaining
margin before that rhombus inequality becomes an equality. A
perturbation that saturates the constraint uses precisely this margin.

The periodic volume-limit theorem of Narayanan--Sheffield~\cite[Definition 16, Lemma 6, and Section 3.1]{NarayananSheffield2024} gives a finite limit
\begin{equation}
 f(a)=\lim_{n\to\infty}f_n(a),\qquad \sigma(a)=-f(a),
 \qquad a\in(0,\infty)^3.
 \label{eq:surface-tension}
\end{equation}
We call $f$ the limiting entropy. Strict convexity of $\sigma$ is
equivalent to strict concavity of $f$; the volume and transport
arguments below are written in terms of the concave functions $f_n$.
The operators and mean-zero volume normalization in~\cite{NarayananSheffield2024} agree with \eqref{eq:polytopes}.
The lattice maps $(x,y)\mapsto(y,x)$ and $(x,y)\mapsto(x-y,x)$
generate all permutations of the three rhombus orientations, up to
translations of their base points. On $\mathbb T_n$ they permute height
coordinates, preserving the mean-zero space, Euclidean volume, and
the sup norm. Thus the parameters may be ordered before applying a
normalized volume or concentration statement.
The normalized statement with $\min_i a_i=2$ implies the general
positive-parameter case by scaling: if $m=\min_i a_i$ and
$\widehat a=2a/m$, then
\begin{equation}
 V_n(a)=(m/2)^d V_n(\widehat a),\qquad \min_i\widehat a_i=2,
 \label{eq:normalization}
\end{equation}
and $d/N\to1$. Concavity of $f_n$ passes to $f$, so $\sigma$ is convex. Our main result is

\begin{theorem}[Strict convexity]\label{thm:main}
For distinct $a,b\in(0,\infty)^3$ and $0<\theta<1$,
\[
 \sigma((1-\theta)a+\theta b)
 <(1-\theta)\sigma(a)+\theta\sigma(b).
\]
\end{theorem}

The theorem immediately removes the strict-convexity hypothesis from
the periodic concentration theorem of Narayanan~\cite{Narayanan2025}.

\begin{corollary}[Periodic concentration throughout the positive orthant]
\label{cons:concentration}
Fix $a\in(0,\infty)^3$, and let $X_n$ be uniformly distributed on
$P_n(a)$. For every $\eps>0$,
\begin{equation}
 \lim_{n\to\infty}
 \PP\bigl(\|X_n\|_\infty>\eps n^2\bigr)=0.
 \label{cons:eq:concentration}
\end{equation}
Moreover, for every $1\le q<\infty$,
\begin{equation}
 \lim_{n\to\infty}\E\!\left[
  \left(\frac{\|X_n\|_\infty}{n^2}
   +\frac1n\sum_{j=1}^2\|D_{e_j}X_n\|_\infty\right)^q
 \right]=0.
 \label{cons:eq:gradient-moments}
\end{equation}
Thus both the rescaled height and its rescaled first differences
converge uniformly to zero in probability, and their supremum norms converge
to zero in every finite moment.
\end{corollary}

For a continuum formulation, let $\widehat X_n$ be the continuous
piecewise affine function on $\R^2/\Z^2$ that takes the value
$n^{-2}X_n(z)$ at $z/n$, using the diagonal in direction $e_{12}$
in each grid square. With the norm
$\|v\|_{W^{1,\infty}}=\|v\|_\infty+
\|\partial_1v\|_\infty+\|\partial_2v\|_\infty$,
\eqref{cons:eq:gradient-moments} is precisely
$\E\|\widehat X_n\|_{W^{1,\infty}}^q\to0$.
In particular, $\widehat X_n$ converges to zero in
$W^{1,\infty}$ in probability.

The deduction, including the volume normalization, is given in
Section~\ref{cons:section}. As further consequences of strict convexity,
that section proves a uniform entropy
gap on compact parameter sets at a fixed positive separation. At finite
volume this becomes an exponential gain of order $\exp(cn^2)$ over the
geometric interpolation of endpoint volumes. The same gap controls
disagreement between curvature fields with a small integrated Jensen
defect. A dual minimization problem selects a unique curvature parameter
for every positive pressure and has a $C^1$ value function.

Periodicity also gives a deterministic stability statement.
Proposition~\ref{cons:periodic-rigidity} treats continuum periodic
heights with measure-valued curvature. Their total curvature masses
are fixed by the parameter, so the energy excess controls the total
variation distance of the full curvature measures from the constant
curvature measures, including their singular parts. One-sided curvature
bounds then control the weak gradient. Along any sequence approaching
the minimum, the curvature measures converge in total variation and
the heights converge to zero in $W^{1,\infty}$. The estimates are
uniform on compact parameter sets and do not restrict the local
curvature densities to a compact range.

Section~\ref{var:section} treats the continuum variational problem.
All minimizers have the same absolutely continuous curvature and
diagonal boundary. The common diagonal trace yields an unconditional
concentration statement through the established large-deviation
principle. Full-surface uniqueness follows if one minimizer has no
singular curvature in even one rhombus orientation. This gives a
conditional limit-shape theorem in the full class of hives with
measure-valued Hessians. Appendix~\ref{var:singular-appendix} constructs
distinct equal-energy competitors with the same bulk curvature and
boundary values, showing why strict convexity of the whole functional
is unavailable as a shortcut. A smooth competitor has strictly smaller
energy, so the construction does not produce multiple minimizers.

Scaling gives $\sigma(ca)=\sigma(a)-\log c$. Thus strictness along
a ray follows already from the logarithm; the content of
Theorem~\ref{thm:main} is that no other nontrivial segment is affine
either. All parameter derivatives used in its proof are finite-volume
derivatives of $F_n$ and $f_n$. The limiting function is used through
concavity and local uniform convergence, without assuming that
$\sigma$ is differentiable.

For reference, the three operators have the explicit forms
\begin{align}
 \Delta_0g(z)&=g(z)-g(z+e_1)-g(z+e_{12})+g(z+e_1+e_{12}),\label{eq:delta0}\\
 \Delta_1g(z)&=-g(z)+g(z+e_1)+g(z+e_2)-g(z+e_{12}),\label{eq:delta1}\\
 \Delta_2g(z)&=g(z)-g(z+e_{12})-g(z+e_2)+g(z+e_2+e_{12}).\label{eq:delta2}
\end{align}
These sign conventions are illustrated in Figure~\ref{fig:stencils}. A function $g:\Z^2\to\R$ is called \emph{$a$-admissible} if $\Delta_i g(z)\le a_i$ for every $i,z$. Its \emph{slack} at $(i,z)$ is $a_i-\Delta_i g(z)$.

A rhombus is indexed by its orientation $i\in\{0,1,2\}$ and its base point $z$.
Its \emph{stencil} is the set of four vertices in the corresponding formula
\eqref{eq:delta0}--\eqref{eq:delta2}. Unless a torus is specified, base points
and stencil vertices lie in $\Z^2$.

\begin{figure}[htbp]
\centering
\begin{tikzpicture}[scale=1.12, every node/.style={font=\small},
  boundary/.style={draw=softgray,line width=.5pt},
  shared/.style={draw=inkblue,line width=1.4pt}]
\begin{scope}
\node at (1,2.15) {$\Delta_0$};
\fill[inkblue!5] (0,0)--(1,0)--(2,1)--(1,1)--cycle;
\draw[boundary] (0,0)--(1,0)--(2,1)--(1,1)--cycle;
\draw[shared] (1,0)--(1,1);
\foreach \x/\y in {1/0,1/1,2/1}{\fill (\x,\y) circle (1.4pt);}
\fill[inkblue] (0,0) circle (2pt);
\node[below left] at (0,0) {$+1$};
\node[below right] at (1,0) {$-1$};
\node[above left] at (1,1) {$-1$};
\node[above right] at (2,1) {$+1$};
\node at (1,-1.15) {vertical edge};
\end{scope}
\begin{scope}[shift={(3.75,0)}]
\node at (.5,2.15) {$\Delta_1$};
\fill[inkblue!5] (0,0)--(1,0)--(1,1)--(0,1)--cycle;
\draw[boundary] (0,0)--(1,0)--(1,1)--(0,1)--cycle;
\draw[shared] (0,0)--(1,1);
\foreach \x/\y in {1/0,1/1,0/1}{\fill (\x,\y) circle (1.4pt);}
\fill[inkblue] (0,0) circle (2pt);
\node[below left] at (0,0) {$-1$};
\node[below right] at (1,0) {$+1$};
\node[above right] at (1,1) {$-1$};
\node[above left] at (0,1) {$+1$};
\node at (.5,-1.15) {diagonal edge};
\end{scope}
\begin{scope}[shift={(7.05,-.5)}]
\node at (.5,2.65) {$\Delta_2$};
\fill[inkblue!5] (0,0)--(0,1)--(1,2)--(1,1)--cycle;
\draw[boundary] (0,0)--(0,1)--(1,2)--(1,1)--cycle;
\draw[shared] (0,1)--(1,1);
\foreach \x/\y in {0/1,1/1,1/2}{\fill (\x,\y) circle (1.4pt);}
\fill[inkblue] (0,0) circle (2pt);
\node[below left] at (0,0) {$+1$};
\node[above left] at (0,1) {$-1$};
\node[below right] at (1,1) {$-1$};
\node[above right] at (1,2) {$+1$};
\node at (.5,-.65) {horizontal edge};
\end{scope}
\end{tikzpicture}
\caption{The three rhombus stencils in affine lattice coordinates. Each blue point is the base point $z$, and the numbers give the coefficients in \eqref{eq:delta0}--\eqref{eq:delta2}. The thick edge is the shared triangulation edge across which the corresponding gradient jump is measured.}
\label{fig:stencils}
\end{figure}

\subsection{Relation to other hive and random-surface results}
 For convex nearest-neighbor difference potentials,
Sheffield~\cite{Sheffield2005} proves strict convexity using cluster
swapping and develops the associated theory of gradient phases.
Lammers--Tassy~\cite{LammersTassy2024}
establish strict convexity for their class of real-valued Lipschitz surface models
whose specifications are monotone in the boundary conditions. Their
framework allows long- and infinite-range interactions and includes
submodular Lipschitz potentials satisfying the FKG lattice condition.

The unrestricted local hive class is not closed under pointwise maximum
in the usual order on heights. Indeed, $g_0(x,y)=0$ and $g_1(x,y)=Mx$
are both $a$-admissible, whereas
\begin{equation*}
 \Delta_0(g_0\vee g_1)(-1,0)=M>a_0
 \qquad\text{if }M>a_0.
\end{equation*}
Thus the standard lattice-closure argument does not give a direct
application of the monotone-surface theory in these height variables.
This observation concerns the unrestricted local class; it does not
exclude another representation or order, or a specially restricted
boundary class.

Hives impose inequalities on second differences: changing a height
affects overlapping rhombi in three orientations. Here the local object
that identifies a curvature parameter is the entire set of admissible
finite perturbations. The accessibility theorem recovers each slack
from that set, while optimal transport compares the sets at different
parameters. This mechanism accommodates nonergodic local limits and
requires only qualitative curvature asymptotics.

For periodic hives, Narayanan~\cite{Narayanan2025} proves concentration
at scale $n^2$ conditional on strict convexity at the parameter, and a
stronger $n^{7/4+\eps}$ bound under an additional condition on a
supergradient of the limiting volume root. Corollary~
\ref{cons:concentration} makes the former conclusion unconditional
throughout the positive orthant and records its deterministic
consequences for first differences and finite moments. The additional
hypothesis in the stronger bound is a separate issue. For GUE boundary data,
Narayanan--Sheffield--Tao~\cite{NarayananSheffieldTao2024} prove
concentration of augmented hives using the octahedron recurrence and
correlation decay of eigengaps. Narayanan~\cite{NarayananGUE2025}
subsequently obtains convergence to a single continuum hive and a
variational description through lozenge tilings. These results concern
specific random boundary ensembles; the present theorem supplies a
property of the three-parameter periodic surface tension itself.

Gangopadhyay--Narayanan~\cite{GangopadhyayNarayanan2025} (see also the correction  \cite{GangopadhyayNarayanan2026}) give upper
and lower bounds for that surface tension, compute the minimum surface
tension integral for semicircle boundary data, and study numerical
hives and tilings. Our result establishes strict convexity without an
explicit formula for $\sigma$. The variational consequences in
Section~\ref{var:section} also distinguish the bulk curvature seen by
the entropy integral from singular curvature carried by sets of zero
area. This distinction is necessary when using the large-deviation
principle of Narayanan--Sheffield~\cite{NarayananSheffield2024}
to deduce uniqueness of a complete surface. The common diagonal trace
uses only the previously known convexity of $\sigma$ and strictness of
the boundary logarithmic energy; the new strict-convexity theorem adds
rigidity of the bulk curvature. The remaining regularity hypothesis for
the full continuum limit shape concerns a minimizer, and is not supplied
by the existence of a smooth admissible competitor.

\subsection{The two ingredients of the proof}

We first describe the local modification result. At finite volume, the
mean-zero condition removes the constant mode of a periodic height
function. For local limits, we also subtract an affine function to fix
the heights at three reference sites. Both operations preserve all
rhombus differences; their precise definitions are given in
Section~\ref{sec:foundations}. The laws of these affinely normalized
random fields are tight in the product topology. Any subsequential
limit is the law of a random lattice function $g$ whose slack field
is stationary. Every slack is strictly positive almost surely, and
\[
 \E\bigl[s_i-\Delta_i g(z)\bigr]=s_i.
\]
The proof preserves this expectation through a uniform second-moment bound. It also gives a polynomial lower bound on the smallest slack in a growing box.

Stationarity of the curvature yields a quadratic polynomial $q$ such
that $g-q$ is subquadratic and its first differences are sublinear.
More precisely, with $\mathcal I$ the invariant sigma-field of the
joint slack field,
\begin{equation*}
 b_i=\E[s_i-\Delta_i g(0)\mid\mathcal I]>0,
 \qquad \Delta_iq=s_i-b_i,\qquad \E b_i=s_i.
\end{equation*}
Thus $b_i$ is the slack of the random quadratic profile; its value may
depend on the invariant component and need not equal $s_i$. For almost
every realization, we use these margins to replace $g$ by $q$ on any
prescribed finite region while modifying only finitely many heights.
A compact stripe perturbation then saturates a chosen rhombus
inequality. Equivalently, if $\cC_s(g)$ is the set of finitely supported
functions $u$ for which $g+u$ is $s$-admissible, then we have
\begin{equation}
 \max_{u\in\cC_s(g)}\Delta_i u(z)=s_i-\Delta_i g(z) \qquad \text{a.s.}.
 \label{eq:intro-accessibility}
\end{equation}
Thus the set of admissible finite perturbations determines every slack.
The upper bound in \eqref{eq:intro-accessibility} follows immediately
from admissibility. The content is attainment: the chosen constraint
can reach equality while every overlapping constraint remains valid.
The quadratic used in this construction is strictly admissible; it
need not be a convex function.

The second ingredient compares two parameters through transport on the full finite torus. Let $T_n$ be the quadratic optimal transport map from the uniform law on $P_n(s)$ to the uniform law on $P_n(t)$, and write $A_n=DT_n$. By a volume first-variation formula and the divergence theorem, we have
\begin{equation}
 \E\tr\bigl(A_n+A_n^{-1}-2I_{H_n}\bigr)
 \le (t-s)\cdot\bigl(\nabla F_n(s)-\nabla F_n(t)\bigr),
 \label{eq:intro-flux}
\end{equation}
where expectation is taken under the uniform source law. The matrix inside the trace is positive semidefinite. Translation equivariance of the transport turns a small normalized trace into control of every fixed local derivative. Integration along a fixed finite perturbation then controls the change of the transport under that perturbation.

Suppose now that $f=-\sigma$ were affine on a nontrivial segment, and choose distinct interior points $s,t$ of that segment. By the concavity and local uniform convergence of $f_n$, we imply that the right-hand side of \eqref{eq:intro-flux} is $o(N)$. Let $(g,h)$ have a subsequential joint limit law of the affinely normalized transport couplings. The finite-shift estimates then yield
\begin{equation*}
 \cC_s(g)=\cC_t(h)\qquad\text{a.s.}.
\end{equation*}
Equation~\eqref{eq:intro-accessibility} identifies the two slack fields. Taking expectations gives $s_i=t_i$ for all $i$, a contradiction.

The order of the perturbation argument is essential. We first transfer
rational-valued perturbations with fixed finite support and strictly
positive source margins. Countability gives one event of probability
one. On that event, contraction and rational approximation extend
transfer to every finitely supported real perturbation. Only then do
we choose a saturating perturbation supplied by the local construction.
Its support may depend on the realization; no uniform support radius
is needed. This order allows us to use nonergodic local limits and
qualitative quadratic asymptotics.

Figure~\ref{fig:proof-roadmap} summarizes the two parts of this
contradiction. The local construction is established for each marginal
limit before the transport coupling is used to compare them.

\begin{figure}[htbp]
\centering
\begin{tikzpicture}[
  box/.style={draw=inkblue!65,fill=inkblue!4,rounded corners=2pt,
    text width=5.75cm,minimum height=1.12cm,align=center,
    inner sep=6pt,font=\small},
  arrow/.style={-stealth,draw=inkblue,line width=.8pt}]
\node[box] (local) at (0,0)
  {Local limits and positive slacks\\Lemma~\ref{lem:local}};
\node[box] (affine) at (6.8,0)
  {Assume an affine segment of $f$\\fixed interior points $s\ne t$};
\node[box] (modify) at (0,-1.75)
  {Quadratic approximation and\\finite admissible modifications};
\node[box] (transport) at (6.8,-1.75)
  {Forward and inverse transport\\normalized trace defect tends to zero};
\node[box] (access) at (0,-3.5)
  {Accessibility determines slacks\\$\displaystyle
    \max_{u\in\cC_s(g)}\Delta_i u(z)=s_i-\Delta_i g(z)$};
\node[box] (transfer) at (6.8,-3.5)
  {Transfer all finite perturbations\\$\cC_s(g)=\cC_t(h)$ almost surely};
\node[box,text width=9.2cm,fill=inkblue!9] (finish) at (3.4,-5.3)
  {Equal slack fields have equal means\\$s_i=t_i$ for every $i$: contradiction};
\draw[arrow] (local)--(modify);
\draw[arrow] (modify)--(access);
\draw[arrow] (affine)--(transport);
\draw[arrow] (transport)--(transfer);
\draw[arrow] (access.south)--(access.south |- finish.north);
\draw[arrow] (transfer.south)--(transfer.south |- finish.north);
\end{tikzpicture}
\caption{The two parts of the proof. The left branch holds almost
surely under each local limit law in Lemma~\ref{lem:local}. The right
branch uses an assumed affine segment and a weak limit of transport
couplings. They are combined after transfer has been established for
the entire sets of finitely supported perturbations on one event of
probability one.}
\label{fig:proof-roadmap}
\end{figure}

\subsection{Organization of the paper}

Two limits play distinct roles. As the torus size $n\to\infty$, the
laws of the normalized fields converge along subsequences in the
product topology, with every observed finite set held fixed. The spatial radius $R\to\infty$ in
Section~\ref{sec:geo} is then taken within one such infinite
configuration. This second limit supplies a quadratic approximation
and a finite modification radius that may depend on the realization.
For the transport comparison, a deterministic perturbation is fixed
before $n\to\infty$; the simultaneous transfer statement is established
before any configuration-dependent perturbation is selected.

The notation separates parameters, local curvatures, and transport
matrices as follows.
\begin{center}
\small
\renewcommand{\arraystretch}{1.15}
\begin{tabular}{@{}p{3.1cm}p{12.5cm}@{}}
\toprule
Notation & Meaning \\
\midrule
$a$; $s,t$ & A general positive parameter vector; a fixed pair of
parameters compared by transport. \\
$A_i(z)$ or $A_{i,z}$ & A scalar rhombus slack in an infinite local
limit. Its mean is the corresponding parameter. \\
$b_i$ & The conditional mean slack given the invariant
$\sigma$-field; it may depend on the invariant component. \\
$A_n=DT_n$ & The Jacobian matrix of the finite-volume transport on
$H_n$; it is unrelated to the scalar slack notation $A_i(z)$. \\
$F_n$, $f_n$ & Logarithmic volume and its normalization by $N$.
The unindexed $F$ in Section~\ref{sec:geo} is a convex interpolant. \\
\bottomrule
\end{tabular}
\end{center}

The periodic volume limit is the only hive-specific result used without proof in establishing Theorem~\ref{thm:main}. We prove the local compactness, curvature asymptotics, finite replacement, and facet-accessibility statements needed here. The general inputs are Pr\'ekopa's marginal log-concavity theorem~\cite{Prekopa1973}, the pointwise ergodic theorem for tempered F\o lner sequences~\cite{Lindenstrauss2001}, and the existence and interior regularity of quadratic optimal transport~\cite{Brenier1991,Caffarelli1992,DePhilippisFigalli2015}. Their hypotheses are stated and checked at the point of use. The consequences in Sections~\ref{cons:section} and~\ref{var:section} additionally use the concentration theorem of~\cite{Narayanan2025} and the continuum large-deviation principle of~\cite{NarayananSheffield2024,NarayananSheffield2026}, respectively.

Section~\ref{sec:foundations} develops the finite-volume geometry, slack estimates, local compactness, and volume first variation. Section~\ref{sec:geo} proves the quadratic asymptotics of stationary curvature. Section~\ref{sec:acc} constructs the finite perturbations and proves \eqref{eq:intro-accessibility}. Section~\ref{ot:section} establishes the transport and finite-shift estimates. Section~\ref{lim:section} passes to local limits and completes the proof of Theorem~\ref{thm:main}. Section~\ref{cons:section} gives concentration, stability, and duality consequences. Section~\ref{var:section} proves the variational rigidity and conditional limit-shape results; Appendix~\ref{var:singular-appendix} explains the singular-curvature obstruction by a local construction.

\section{Finite-volume geometry and local limits}
\label{sec:foundations}

We first prove tightness of the laws of the affinely anchored height fields
and establish properties of every subsequential weak limit. Random fields
with these limiting laws will be used in Sections~\ref{sec:geo} and
\ref{sec:acc}. We then compute the parameter derivatives of the
finite-volume entropy needed in the transport argument of
Section~\ref{ot:section}. All volumes and scalar products on $H_n$ are
inherited from its Euclidean embedding in $\R^{\mathbb T_n}$.

\subsection{Reconstruction, quadratic profiles, and normalization}

Products of difference operators denote composition; in particular,
$D_v^2g=D_v(D_vg)$. The next lemma makes precise why local curvature bounds
control local heights once their affine part has been fixed.

\begin{lemma}[Reconstruction modulo affine functions]
\label{alg:reconstruction}
For every lattice function $g:\Z^2\to\R$,
\begin{align}
 D_{e_1}^2g(z)&=\Delta_0g(z)+\Delta_1g(z+e_1),\nonumber\\
 D_{e_2}^2g(z)&=\Delta_2g(z)+\Delta_1g(z+e_2),\label{alg:second-differences}\\
 D_{e_1}D_{e_2}g(z)&=-\Delta_1g(z).\nonumber
\end{align}
Consequently, the values $g(0),g(e_1),g(e_2)$, together with the rhombus
differences, determine $g$ uniquely.  Each value on a fixed finite set is a
linear combination of these three values and finitely many rhombus differences.
In particular, a lattice function whose rhombus differences all vanish is
affine.
\end{lemma}

\begin{proof}
If $T_vg(z)=g(z+v)$, direct expansion gives
\[
 \Delta_0=D_{e_1}D_{e_{12}},\qquad
 \Delta_1=-D_{e_1}D_{e_2},\qquad
 \Delta_2=D_{e_2}D_{e_{12}}.
\]
The identity $D_{e_{12}}=D_{e_1}+T_{e_1}D_{e_2}$ proves the first formula
in \eqref{alg:second-differences}; interchanging the coordinate directions
proves the second.  The third is the displayed factorization of $\Delta_1$.
For a coordinate direction $e\in\{e_1,e_2\}$ and an integer $m\ge1$,
successive summation of second differences gives
\[
 g(me)=g(0)+m\bigl(g(e)-g(0)\bigr)
       +\sum_{j=0}^{m-2}(m-1-j)D_e^2g(je),
\]
where the sum is empty when $m=1$. The same second-difference recurrence,
solved backwards, determines the negative axis values. Thus the three
specified heights and finitely many rhombus differences determine each
axis value. Summing the mixed differences over a lattice rectangle, one has
\begin{equation*}
 g(x,y)=g(x,0)+g(0,y)-g(0,0)
       -\sum_{p=0}^{x-1}\sum_{q=0}^{y-1}\Delta_1g(p,q).
\end{equation*}
Here and below a sum with a negative upper endpoint is oriented:
$\sum_{p=0}^{m-1}a_p=-\sum_{p=m}^{-1}a_p$ for $m<0$.
This proves the reconstruction assertion. The formula has a useful
geometric interpretation: the second differences reconstruct each
coordinate axis, and the mixed differences then reconstruct the
interior from those two axes. If every rhombus difference vanishes,
the axis sequences are affine and the mixed term is zero.
\end{proof}

We will also need an explicit profile with prescribed constant rhombus
differences. For $a=(a_0,a_1,a_2)\in\R^3$, define
\begin{equation}
Q_a(x,y)=\frac12\bigl((a_0+a_1)x^2-2a_1xy+(a_1+a_2)y^2\bigr),
 \qquad
 H_a=\nabla^2Q_a=
 \begin{pmatrix}
 a_0+a_1&-a_1\\
 -a_1&a_1+a_2
 \end{pmatrix}.
 \label{alg:quadratic}
\end{equation}
For a quadratic polynomial with Hessian $H$, the identity
$D_vD_wQ=v^\top Hw$ yields
\begin{equation}
 \Delta_iQ_a=a_i,\qquad i=0,1,2.
 \label{alg:quadratic-rhombi}
\end{equation}
If $a_i>0$ for all $i$, then $H_a$ is positive definite; indeed,
for $\xi=(\xi_1,\xi_2)$,
\[
 \xi^\top H_a\xi
 =a_0\xi_1^2+a_1(\xi_1-\xi_2)^2+a_2\xi_2^2.
\]
This displays the three nonnegative curvature contributions separately.
Also $\det H_a=a_0a_1+a_0a_2+a_1a_2>0$.
The formula $\Delta_iQ_a=a_i$ remains valid for arbitrary real $a$.
The positive-parameter assumption guarantees convexity; the
difference identities themselves require no sign condition.

\begin{lemma}[Periodic polytopes]
\label{lem:polytope}
For $n\ge5$ and $a\in(0,\infty)^3$, $P_n(a)$ is a bounded,
full-dimensional convex polytope in $H_n$.  Its uniform probability measure,
denoted by $\mu_{n,a}$, is invariant under torus translations.
\end{lemma}

\begin{proof}
The defining constraints are finitely many closed halfspaces.  The origin is
strictly feasible: $4\|x\|_\infty<\min_i a_i$ implies all the constraints
strictly.  Hence the polytope has nonempty interior in $H_n$.

A recession direction is a vector $v$ such that $x+tv$ remains feasible
for every $t\ge0$ whenever $x$ is feasible. It satisfies
$\Delta_iv(z)\le0$ for all
$i,z$.  Periodicity gives
$\sum_{z\in\mathbb T_n}\Delta_iv(z)=0$, so every such difference is zero.
Lemma~\ref{alg:reconstruction} makes the periodic lift of $v$ affine.
An affine periodic function is constant, and the mean-zero condition then
gives $v=0$.  A nonempty polyhedron with trivial recession cone is bounded:
otherwise, subtracting one fixed feasible point from an unbounded sequence
and normalizing would produce a nonzero recession direction by compactness
of the unit sphere.  Finally, torus translations permute the constraints and
act orthogonally on $H_n$, so they preserve both volume and the uniform law.
\end{proof}

The orthogonal projection onto $H_n$ is
\begin{equation}
 \Pi_nu=u-\frac1N\left(\sum_{z\in\mathbb T_n}u(z)\right)\1.
 \label{alg:projection}
\end{equation}
Since the rhombus operators annihilate constants,
$\Delta_i\Pi_nu=\Delta_iu$.  Thus a perturbation can be projected onto
$H_n$ without changing any of its effects on the constraints.
In particular, when a finitely supported lattice perturbation is embedded
in a sufficiently large torus, the subtraction of its mean does not
alter any affected rhombus inequality.

\subsection{Slack bounds and anchored local limits}

We need two estimates for the rhombus slacks. A lower-tail bound implies
that every limiting slack is positive almost surely and bounds the
smallest slack in a growing box. A second-moment bound gives tightness
after anchoring and uniform integrability, so expected slacks are
preserved under weak convergence. Positivity will allow local
modifications, and the expected slacks will identify the parameters
at the end of the proof. Both estimates follow from one-dimensional
log-concavity, with constants independent of the torus size.

We use the marginal theorem of Pr\'ekopa:
integrating a nonnegative log-concave function over some of its variables
preserves log-concavity \cite[Theorems 6 and 8]{Prekopa1973}.
In particular, a nonconstant linear marginal of a uniform law on a
full-dimensional convex body has a log-concave density.

\begin{lemma}[Two bounds for a nonnegative log-concave variable]
\label{lem:slack-bounds}
Let $A\ge0$ have a log-concave density and let $a=\E A\in(0,\infty)$.
Then, one has
\begin{equation}
 \PP(A\le u)\le\frac ua\quad(u\ge0),
 \qquad
 \E A^2\le2a^2.
 \label{eq:scalar-slack}
\end{equation}
\end{lemma}

\begin{proof}
The survival function expresses the mean and second moment as tail
integrals. A product inequality for this function will give both the
lower-tail bound and the second-moment bound.

Extend the density $p$ by zero to $\R$.  The function
$p(u+v)\1_{\{v\ge0\}}$ is log-concave in $(u,v)$, so its integral in
$v$ shows that $S(u)=\PP(A>u)$ is log-concave.  Absolute continuity and
nonnegativity give $S(0)=1$.

For $u,v\ge0$, we claim that
\begin{equation}
 S(u+v)\le S(u)S(v).
 \label{eq:survival-product}
\end{equation}
The claim is immediate if $u+v=0$ or $S(u+v)=0$.  Otherwise, concavity of
$\log S$ on $[0,u+v]$ gives
\begin{equation*}
 \log S(u)\ge\frac{u}{u+v}\log S(u+v),\qquad
 \log S(v)\ge\frac{v}{u+v}\log S(u+v),
\end{equation*}
and addition proves \eqref{eq:survival-product}.  Therefore, we have
\begin{equation*}
 a=\int_0^uS(r)\,dr+\int_0^\infty S(u+v)\,dv
   \le u+S(u)a,
\end{equation*}
which is the first assertion of \eqref{eq:scalar-slack}.  Using Tonelli's theorem
and \eqref{eq:survival-product}, we have
\begin{equation*}
 \frac12\E A^2
 =\int_0^\infty rS(r)\,dr
 =\int_0^\infty\int_0^\infty S(u+v)\,du\,dv
 \le\left(\int_0^\infty S(u)\,du\right)^2=a^2.
\end{equation*}
This proves the second assertion, including the finiteness of the second
moment.
\end{proof}

For $x$ with law $\mu_{n,a}$, we set
\begin{equation*}
 A^{n,a}_{i,z}=a_i-\Delta_ix(z).
\end{equation*}
These nonnegative random variables have log-concave densities, since the
corresponding linear functionals are nonzero on $H_n$.
Translation invariance makes $\E\Delta_ix(z)$ independent of $z$;
periodic telescoping then makes it zero, since
$\sum_{z\in\mathbb T_n}\Delta_ix(z)=0$ for each configuration.
Lemma~\ref{lem:slack-bounds} gives
\begin{equation}\label{eq:finite-slacks}
 \E A^{n,a}_{i,z}=a_i,\qquad
 \PP(A^{n,a}_{i,z}\le u)\le\frac{u}{a_i},\qquad
 \E\bigl[(A^{n,a}_{i,z})^2\bigr]\le2a_i^2.
\end{equation}
In particular, the sharper second-moment estimate
\begin{equation}
 \E|\Delta_ix(z)|^2
 =\E\bigl[(A^{n,a}_{i,z})^2\bigr]-a_i^2\le a_i^2
 \label{eq:rhombus-second-moment}
\end{equation}
holds uniformly in $n$.

The preceding estimates control curvature. To turn them into estimates
for heights on a fixed finite set, we remove the three affine degrees of
freedom in Lemma~\ref{alg:reconstruction}. Lift a torus configuration
periodically to $\Z^2$, retaining the name $x$.
Its affine anchoring is
\begin{equation}
 (\cN x)(z)
 =x(z)-x(0)
  -z_1\bigl(x(e_1)-x(0)\bigr)
  -z_2\bigl(x(e_2)-x(0)\bigr),
 \qquad z=(z_1,z_2)\in\Z^2.
 \label{eq:anchoring}
\end{equation}
Thus $\cN x$ vanishes at $0,e_1,e_2$, and
$\Delta_i\cN x=\Delta_ix$. 

Both $\Pi_n$ and $\cN$ preserve every rhombus difference, and
$\cN\Pi_nx=\cN x$ on the periodic lift. A perturbation is called
finitely supported according to its original lattice values $u$;
subtracting a constant or an affine function need not preserve that
support. The normalized representatives
have the same effect on every constraint.

Stationarity below refers to the random field of all three rhombus
differences: translating every base point by the same lattice vector
leaves the law of $(\Delta_i g(z))_{i,z}$ unchanged. The slack field is
stationary under the same shifts. Affine anchoring preserves both fields,
although the law of the anchored heights need not be stationary.

\begin{lemma}[Local limits and positive slacks]
\label{lem:local}
Let $a_n\to a\in(0,\infty)^3$ as $n\to\infty$, and let
$x_n$ have law $\mu_{n,a_n}$. The laws of $\cN x_n$ are tight in
$\R^{\Z^2}$ with its product topology. If a subsequence of these laws
converges weakly, let $g$ be a random field with the limiting law.
Then its field of rhombus differences is stationary, and the slacks
$A_{i,z}=a_i-\Delta_ig(z)$ satisfy, simultaneously for all $i,z$,
\begin{equation}
 A_{i,z}>0\ \hbox{almost surely},\qquad
 \E A_{i,z}=a_i,\qquad
 \E A_{i,z}^2\le2a_i^2,\qquad
 \PP(A_{i,z}<u)\le\frac{u}{a_i}\quad(u>0).
 \label{eq:limit-slacks}
\end{equation}
Moreover, almost surely there is a finite integer $M_0$ such that for
every integer $M\ge M_0$,
\begin{equation}
 \min\{A_{i,z}:\text{the stencil of }(i,z)
                    \text{ is contained in }[-M,M]^2\}
 \ge M^{-6}.
 \label{eq:polynomial-slack}
\end{equation}
\end{lemma}

\begin{proof}
\emph{Step 1: obtain tightness after affine anchoring.}
By Lemma~\ref{alg:reconstruction}, for each fixed $z$, 
$(\cN x_n)(z)$ is a finite linear combination of rhombus differences,
with coefficients depending on $z$ but not on $n$. The parameters $a_n$
stay in a compact subset of the positive orthant for all sufficiently large
$n$, so \eqref{eq:rhombus-second-moment} gives a uniform second-moment
bound for every anchored coordinate. The finitely many remaining laws
also have finite moments because their polytopes are bounded. The bound
may depend on $z$; coordinatewise bounds suffice for tightness in the
product topology. Enumerate
$\Z^2=\{z_1,z_2,\ldots\}$. Given $\eps>0$, choose $R_j<\infty$ so that
\begin{equation*}
 \sup_n\PP\bigl(|(\cN x_n)(z_j)|>R_j\bigr)\le\eps 2^{-j}.
\end{equation*}
The product $\prod_j[-R_j,R_j]$ is compact in the countable product
topology, and the union bound gives it probability at least $1-\eps$
under every law. This proves tightness.

\emph{Step 2: pass the slack laws, means, and bounds to the limit.}
Each rhombus difference depends continuously on finitely many coordinates.
Thus feasibility and the stationarity identities for finite-dimensional
distributions pass to the limiting law. The scalar slacks converge in
distribution. Their second-moment bounds
give uniform integrability explicitly: for $K>0$,
\[
 \E\bigl[A^{n,a_n}_{i,z}\1_{\{A^{n,a_n}_{i,z}>K\}}\bigr]
 \le \frac1K\E\bigl[(A^{n,a_n}_{i,z})^2\bigr].
\]
Truncating the variables at $K$, passing to the distributional limit,
and then letting $K\to\infty$ therefore preserves their means
$\E A_{i,z}=a_i$. Lower semicontinuity gives the second-moment bound.
For $u>0$, the Portmanteau theorem for the open interval
$(-\infty,u)$ yields
\[
 \PP(A_{i,z}<u)
 \le\liminf_{n\to\infty}\PP(A^{n,a_n}_{i,z}<u)
 \le\lim_{n\to\infty}\frac{u}{(a_n)_i}
 =\frac{u}{a_i}.
\]
The limit slack is nonnegative by feasibility.  Letting $u\downarrow0$
shows that it has no mass at zero.  Since there are countably many
rhombi, their slacks are simultaneously positive on one event of
probability one.

\emph{Step 3: control all slacks in a growing box.}
There are at most $3(2M+1)^2$ stencils contained in $[-M,M]^2$.
The preceding lower-tail bounds and the union bound imply
\[
 \PP\bigl(\min A_{i,z}<M^{-6}\bigr)\le C_a M^{-4},
\]
where the minimum is over those stencils. The right side is summable
over positive integers $M$, so the Borel--Cantelli lemma proves
\eqref{eq:polynomial-slack}, without any independence assumption.
The exponent $6$ is a convenient choice: a threshold $M^{-p}$ would
give a summable bound $O(M^{2-p})$ for any $p>3$. The outer cutoff in Section~\ref{sec:acc} uses this boxwise
lower bound, which is allowed to decay as the box grows; no uniform
margin on the whole lattice is needed.
\end{proof}

\begin{remark}[Joint limits]
\label{rem:joint-limits}
Consider any sequence of couplings of two uniform laws whose parameter
vectors converge in the positive orthant. The joint laws of the two
anchored fields are tight. Indeed, choose one compact set of probability
at least $1-\eps$ for each marginal. Their Cartesian product has
probability at least $1-2\eps$ under every coupling. Every subsequential weak limit of
these joint laws has the marginal properties in Lemma~\ref{lem:local}.
The couplings may be chosen separately at each torus size.
\end{remark}

\subsection{First variation with fixed normals}

Moving a supporting hyperplane changes volume to first order by its
facet area times its displacement. The point requiring care here is that
a facet can disappear as the parameters change. We prove continuity of
the relevant section areas, which covers these parameter values as well.

For a constraint indexed by $(i,z)$, let $\nu_{i,z}\in H_n$ be the
vector representing the functional $x\mapsto\Delta_ix(z)$:
\[
 \Delta_ix(z)=\langle\nu_{i,z},x\rangle.
\]
It has four nonzero coefficients, all equal to $1$ or $-1$, whose sum
is zero.  In particular,
\begin{equation}
 \|\nu_{i,z}\|=2.
 \label{eq:normal-norm}
\end{equation}
The normal vectors themselves, rather than unit normals, encode the
right-hand sides $a_i$. An increase $h$ in a right-hand side moves
the corresponding hyperplane by the Euclidean distance $h/\|\nu_{i,z}\|$;
this explains the normalizing factor in the next lemma and in
Figure~\ref{fig:facet-variation}.

The next lemma excludes positive parallel normals so that each
supporting direction has only one parameter. If the same direction
were imposed twice, its effective bound would be the minimum of the
two normalized bounds, which can fail to be differentiable when they
coincide.

\begin{lemma}[Fixed-normal first variation]
\label{lem:variation}
Let $\nu_1,\dots,\nu_m$ be nonzero vectors in a Euclidean space of
dimension $d\ge2$, with no two positive scalar multiples of one another.
Suppose
\begin{equation*}
 P(b)=\{x:\langle\nu_j,x\rangle\le b_j,\ 1\le j\le m\}
\end{equation*}
is bounded and full-dimensional for $b$ in an open set $U\subset\R^m$.
Then $b\mapsto\vol_d P(b)$ is $C^1$ on $U$, and
\begin{equation}
 \frac{\partial}{\partial b_j}\vol_dP(b)
 =\frac{\vol_{d-1}
       \bigl(P(b)\cap\{\langle\nu_j,x\rangle=b_j\}\bigr)}
       {\|\nu_j\|}.
 \label{eq:general-facet-variation}
\end{equation}
The numerator is zero when the indicated face has dimension less than
$d-1$, including when the inequality is redundant.
\end{lemma}

\begin{figure}[htbp]
\centering
\begin{tikzpicture}[x=1.05cm,y=.85cm,every node/.style={font=\small}]
\fill[inkblue!7] (0,-2)--(2,-1)--(2,1)--(0,2)--cycle;
\fill[orange!24] (2,-1)--(2.6,-.7)--(2.6,.7)--(2,1)--cycle;
\draw[softgray,line width=.7pt] (0,-2)--(0,2);
\draw[softgray,line width=.7pt] (0,2)--(3.15,.425);
\draw[softgray,line width=.7pt] (0,-2)--(3.15,-.425);
\draw[inkblue,line width=1.5pt] (2,-1)--(2,1);
\draw[orange!80!black,dashed,line width=1.1pt] (2.6,-.7)--(2.6,.7);
\node at (.85,0) {$P(b)$};
\node[inkblue,above] at (1.9,1.25) {$F_j(b)$};
\draw[-stealth,line width=.8pt] (2,0)--(4.2,0);
\node[above,align=center] at (3.5,1.0) {$e=\nu_j/\|\nu_j\|$};
\draw[|<->|,line width=.6pt] (2,-1.5)--(2.6,-1.5);
\node[below] at (2.3,-1.57) {$\delta=h/\|\nu_j\|$};
\node[anchor=west,align=left,text width=8.2cm] at (5.0,1.25)
  {One right-hand side increases from $b_j$ to $b_j+h$.\\
   The other supporting hyperplanes remain fixed.};
\node[anchor=west,align=left,text width=8.2cm] at (5.0,-.15)
  {$\displaystyle
    \Delta V=\frac{h}{\|\nu_j\|}\,\vol_{d-1}F_j(b)+o(h).$};
\node[anchor=west,align=left,text width=8.2cm] at (5.0,-1.35)
  {For a hive constraint, $\|\nu_j\|=2$.\\
   Increasing an orientation parameter moves all its facets.};
\end{tikzpicture}
\caption{A two-dimensional illustration of fixed-normal first
variation. Here $F_j(b)=P(b)\cap\{\langle\nu_j,x\rangle=b_j\}$.
The supporting hyperplane of the blue face moves outward by
$h/\|\nu_j\|$ when its
right-hand side increases by $h>0$. The orange strip has, to first
order, the face area times this displacement. The section-continuity
argument below also covers parameter values at which a facet appears
or disappears.}
\label{fig:facet-variation}
\end{figure}

\begin{proof}
The recession cone is determined by the fixed normals and is trivial.
Consequently the polytopes are uniformly bounded when $b$ ranges in a
compact neighborhood of any $b^0\in U$.  Otherwise an unbounded sequence
of feasible points, divided by its norm, would have a subsequential unit
limit in the recession cone.

Fix $j$ and write $e=\nu_j/\|\nu_j\|$.  In the fixed space $e^\perp$,
we define the section of the other halfspaces at level
$\langle\nu_j,x\rangle=t$ by
\[
 C_j(t,b_{-j})
 =\left\{y\in e^\perp:
 \left\langle\nu_k,y+\frac{t}{\|\nu_j\|}e\right\rangle\le b_k
 \text{ for every }k\ne j\right\}.
\]
For $t$ and $b_{-j}$ near $b^0_j$ and $b^0_{-j}$, respectively,
these sections lie in a fixed bounded set, by the preceding boundedness
argument applied with the $j$-th right-hand side equal to $t$.

Their $(d-1)$-dimensional volumes are continuous in these parameters at
$(b^0_j,b^0_{-j})$.  To see this, consider their indicator functions on
the same fixed space $e^\perp$. If $\nu_k$ is not parallel to $\nu_j$, its restricted
equality set is a hyperplane of $(d-1)$-dimensional measure zero.
If $\nu_k=-c\nu_j$ for $c>0$, its scalar inequality at the reference
level is strict: full dimensionality requires
$-b^0_k/c<b^0_j$.  Such an inequality therefore remains satisfied near
the reference parameters.  Positive parallel normals have been excluded.
It follows that the section indicators converge almost everywhere.
Dominated convergence on the common bounded set proves continuity,
including when the limiting section has zero volume. Thus no assumption
about a locally constant list of facets is being made.

With the other right-hand sides fixed, Fubini's theorem gives
\[
 \vol_dP(b+h e_j^{\mathrm{par}})-\vol_dP(b)
 =\frac1{\|\nu_j\|}
   \int_{b_j}^{b_j+h}\vol_{d-1}C_j(t,b_{-j})\,dt,
\]
where $e_j^{\mathrm{par}}$ is the $j$-th coordinate vector in parameter
space and the integral is oriented for $h<0$.
Differentiation proves \eqref{eq:general-facet-variation}.  The section
continuity also proves joint continuity of each partial derivative,
and hence $C^1$ regularity. In geometric terms, any new face born at
a parameter change has area tending to zero, so its first-order volume
contribution joins continuously to the neighboring parameter values.
\end{proof}

For $n\ge5$, different hive constraints have no positively proportional
normals.  Indeed, positive proportionality would have factor one, since
all nonzero coefficients have magnitude one, and would force identical
supports. The numbers of distinct coordinates in the two coordinate
projections of these supports are respectively $(3,2)$, $(2,2)$, and
$(2,3)$. Hence supports of different orientations cannot agree after
translation. Within one
orientation, both coordinate projections are proper nonempty consecutive
cyclic intervals.  Each such interval has a unique outgoing boundary
edge, so a translation preserving it must be zero.  The support
therefore has no nontrivial translation stabilizer.  Only the identical
constraint has the same normal.

Apply Lemma~\ref{lem:variation} with all $3N$ right-hand sides varying
independently, then restrict to the three orientation parameters.
Strict feasibility and the fixed trivial recession cone ensure that its
hypotheses hold in a neighborhood of every positive parameter vector.
Varying $a_i$ moves every constraint of orientation $i$ by the same amount,
so the chain rule sums their individual first variations.
For
\[
 F_{i,z}(a)=P_n(a)\cap\{x:\Delta_ix(z)=a_i\},
\]
we obtain
\begin{equation}
 \partial_iV_n(a)
 =\sum_{z\in\mathbb T_n}\frac{\vol_{d-1}F_{i,z}(a)}{\|\nu_{i,z}\|}
 =\frac12\sum_{z\in\mathbb T_n}\vol_{d-1}F_{i,z}(a).
 \label{eq:facet-variation}
\end{equation}
This formula counts actual facets once, and assigns zero to constraints
that do not define facets.  It remains valid where a facet appears or
disappears.  In particular, $V_n$ and $F_n=\log V_n$ are $C^1$ on
the positive orthant.

Scaling gives $V_n(ca)=c^dV_n(a)$, while inclusion of polytopes gives
coordinatewise monotonicity. Differentiating the scaling identity in $c$
at $c=1$ and dividing by $V_n(a)$ gives the first identity below. Each
term $a_i\partial_iF_n(a)$ is nonnegative, so it is at most their sum $d$:
\begin{equation}
 a\cdot\nabla F_n(a)=d,\qquad
 0\le\partial_iF_n(a)\le\frac{d}{a_i}.
 \label{eq:euler}
\end{equation}

\subsection{Concavity and convergence of the entropy}

The next lemma gives local uniform convergence of the finite-volume
entropies. In Section~\ref{lim:section}, concavity will then control
their directional derivatives along a putative affine segment of the
limit by comparison with secant slopes. This comparison requires no
differentiability of the limiting entropy.

\begin{lemma}[Entropy regularity]
\label{lem:entropy}
The functions $F_n$ and $f_n=N^{-1}F_n$ are concave on
$(0,\infty)^3$.  The functions $f_n$ have uniform local Lipschitz bounds
and converge locally uniformly to $f=-\sigma$.  Thus $f$ is finite,
continuous, and concave.
\end{lemma}

\begin{proof}
The set
\begin{equation*}
 \{(a,x)\in(0,\infty)^3\times H_n:
            \Delta_ix(z)\le a_i\text{ for all }i,z\}
\end{equation*}
is convex.  Its indicator is log-concave, and integration in $x$ shows
that $V_n(a)$ is log-concave by Pr\'ekopa's theorem.  Taking logarithms
proves concavity.

Fix a compact subset of the positive orthant whose coordinates are
bounded below by $a_*>0$.  If $a,b$ lie in this set,
$r=\|b-a\|_\infty<a_*/2$, and $\eta=r/a_*$, then
\begin{equation*}
     (1-\eta)a\le b\le(1+\eta)a \qquad \text{coordinatewise. }
\end{equation*}

By inclusion and scaling, one yields
\begin{equation*}
 (1-\eta)^dV_n(a)\le V_n(b)\le(1+\eta)^dV_n(a).
\end{equation*}
Since $|\log(1\pm\eta)|\le2\eta$ for $0\le\eta\le1/2$, it follows that
\begin{equation}
 |f_n(b)-f_n(a)|
 \le\frac{2d}{Na_*}\|b-a\|_\infty
 \le\frac2{a_*}\|b-a\|_\infty.
 \label{eq:entropy-lipschitz}
\end{equation}
Passing to the established pointwise limit in
\eqref{eq:entropy-lipschitz} gives the same local modulus for $f$.
To obtain uniform convergence on a compact set, choose a finite fine net,
use pointwise convergence at its points, and use the common modulus for
$f_n$ and $f$ between net points. Thus $f$ is continuous, and concavity
passes to the finite pointwise limit.
\end{proof}

\section{Stationary curvature and quadratic asymptotics}
\label{sec:geo}

We show that a stationary, integrable field of positive slacks gives
an almost sure quadratic approximation to the heights. The Hessian
of the approximating quadratic is determined by conditional expectations
with respect to the invariant $\sigma$-field. We prove this by representing
the slacks as the curvature of a convex interpolant and applying the
ergodic theorem to that curvature. Convexity then gives uniform control
of the height error and its first differences. Both estimates are needed
in Section~\ref{sec:acc}, where they multiply the second and first
differences of the cutoff, respectively.

We use the Euclidean norm on $\R^2$ and set
$B_R=\{x\in\R^2:|x|\le R\}$.
Every sum or supremum over lattice points in $B_R$ is taken over
$B_R\cap\Z^2$. Integrals over $B_R$ use the continuous ball.

Triangulate each unit square by the diagonal from $z$ to $z+e_{12}$.
For a lattice function $v$, let $\mathcal P v$ be the continuous interpolant
that is affine on each of the triangles
$[z,z+e_1,z+e_{12}]$ and $[z,z+e_2,z+e_{12}]$.
The interpolant has constant gradient inside each triangle, so its
curvature is carried by the edges where that gradient jumps. A positive
jump in the normal direction is a convex fold. The following identity
makes this description precise and fixes its signs and normalization.
The one-dimensional analogue is a piecewise linear function whose
second derivative places an atom of mass equal to each slope jump.
Here the jump occurs across an edge, so the atom is replaced by length
measure on that edge.
We will apply the edge-Hessian identity to $v=Q_s|_{\Z^2}-g$, whose rhombus differences
are the positive slacks of $g$.

\begin{lemma}[The edge Hessian]
\label{geo:edge}
Set
\begin{equation*}
 E_0(z)=[z+e_1,z+e_{12}],\qquad
 E_1(z)=[z,z+e_{12}],\qquad
 E_2(z)=[z+e_2,z+e_{12}],
 \qquad n_1=\frac{-e_1+e_2}{\sqrt2}.
\end{equation*}
If $\mathcal H^1|_E$ denotes length measure restricted to an edge, then
the distributional Hessian of $V=\mathcal P v$ is
\begin{equation}
\begin{split}
 D^2V={}&\sum_{z\in\Z^2}\Delta_0v(z)\,e_1e_1^\top\,
                  \mathcal H^1|_{E_0(z)}\\
 &+\sqrt2\sum_{z\in\Z^2}\Delta_1v(z)\,n_1n_1^\top\,
                  \mathcal H^1|_{E_1(z)}\\
 &+\sum_{z\in\Z^2}\Delta_2v(z)\,e_2e_2^\top\,
                  \mathcal H^1|_{E_2(z)}.
\end{split}
\label{geo:hessian}
\end{equation}
All sums are locally finite. In particular, $\mathcal P v$ is convex if
and only if $\Delta_i v(z)\ge0$ for every $i$ and $z$.
\end{lemma}

\begin{proof}
On the southeast and northwest triangles of the square based at $z$,
the respective gradients are
\begin{equation*}
 p_{\rm SE}=\bigl(v(z+e_1)-v(z),\,
                     v(z+e_{12})-v(z+e_1)\bigr),\qquad
 p_{\rm NW}=\bigl(v(z+e_{12})-v(z+e_2),\,
                     v(z+e_2)-v(z)\bigr).
\end{equation*}
Across the diagonal in the direction $n_1$, their difference is
$p_{\rm NW}-p_{\rm SE}=\Delta_1v(z)(-e_1+e_2)
=\sqrt2\Delta_1v(z)n_1$.
Across $E_0(z)$ in the direction $e_1$, the second gradient component
is unchanged and the first jumps by
\begin{equation*}
 [v(z+e_1+e_{12})-v(z+e_{12})]-[v(z+e_1)-v(z)]
 =\Delta_0v(z).
\end{equation*}
Across $E_2(z)$ in the direction $e_2$, the first component is unchanged
and the second jumps by
\begin{equation*}
 [v(z+e_2+e_{12})-v(z+e_{12})]-[v(z+e_2)-v(z)]
 =\Delta_2v(z).
\end{equation*}

Integrating by parts on the triangles gives, on a shared edge with unit
normal $n$ directed from the minus side to the plus side, the matrix
density $(p_+-p_-)n^\top$. The tangential derivatives agree because the
interpolant is continuous along the edge; hence each gradient jump is
normal to that edge. Pairing the two triangle contributions proves
\eqref{geo:hessian}. There is no additional vertex term: the first
derivative of the locally piecewise constant gradient is already the
sum of these edge measures.

If all three differences are nonnegative, the slope of $V$ along every
line avoiding vertices and not lying on an edge is nondecreasing at
each crossing. Its restriction to such a line is convex. Approximation
by these lines and continuity give convexity on every line. Conversely,
convexity makes the normal derivative nondecreasing across the interior
of each edge, so the computed jumps are nonnegative.
\end{proof}

There is one edge of each orientation per unit lattice cell. The
diagonal has length $\sqrt{2}$, whereas the other two edges have length
one. Thus its coefficient $\sqrt2 a_1$ in the edge measure contributes
$2a_1$ per unit area. Consequently constant edge weights $a_i$ have mean Hessian
\begin{equation} \label{geo:normalization}
a_0e_1e_1^\top+2a_1n_1n_1^\top+a_2e_2e_2^\top=H_a.
\end{equation}
One can also check this normalization directly from the bounded,
$\Z^2$-periodic interpolation error $\mathcal P(Q_a|_{\Z^2})-Q_a$.
Indeed, on a translated unit square, the constant and linear terms in
$Q_a(z+w)=Q_a(z)+\nabla Q_a(z)\cdot w+Q_a(w)$ are reproduced exactly
by affine interpolation.

We apply the ergodic theorem on the canonical space of a stationary
vector-valued random field: $(\R^m)^{\Z^2}$ with its product Borel
$\sigma$-field, the law of the field, and the coordinate shifts. This is
a standard Borel probability space, and stationarity means that the
shifts preserve its probability measure. For jointly stationary fields,
we use their joint law and the invariant $\sigma$-field of the common action.

\begin{lemma}[Rectangular ergodic averages]
\label{geo:ergodic}
Let $(\tau_z)_{z\in\Z^2}$ be a measurable, measure-preserving
lattice-shift action on a standard probability space
$(\Omega,\mathcal F,\PP)$. Let $W(z)=W(0)\circ\tau_z$ be real-valued with
$\E|W(0)|<\infty$, and let $\mathcal I$ be the sigma field of events
invariant under every shift modulo null sets. For every bounded
axis-parallel rectangle $D\subset\R^2$ with nonempty interior,
\begin{equation} \label{geo:ergodic-average}
 \frac1{k^2}\sum_{z\in kD\cap\Z^2}W(z)
 \longrightarrow |D|\,\E[W(0)\mid\mathcal I]
 \quad\text{a. s. as }k\to\infty,
\end{equation}
where $|D|$ denotes planar area. Any prescribed countable collection of
rectangles and fields satisfying these assumptions for the same action
can be treated on one event of
probability one. For jointly stationary fields, the same shift action
and its common invariant sigma field are used for all of them.
\end{lemma}

\noindent\emph{Geometric meaning.}
The lattice window $kD$ grows in both directions, while the change of
variables $x=z/k$ brings it back to the fixed macroscopic rectangle
$D$. The rescaled lattice has mesh $1/k$, so one lattice cell has area
$1/k^2$; this explains the normalization in
\eqref{geo:ergodic-average}. The usual average per site tends to
$m=\E[W(0)\mid\mathcal I]$, whereas the sum normalized by $k^2$
tends to the density $m$ multiplied by the area $|D|$.
For the nonnegative fields used below, one may equivalently write
\[
\mu_k=\frac1{k^2}\sum_{z\in\Z^2}W(z)\,\delta_{z/k},
 \qquad \mu_k(D)\longrightarrow m|D|,
\]
where $\delta_x$ denotes a unit point mass at $x$. Thus the lemma
identifies a spatially constant macroscopic density on each
realization. That density may depend on translation-invariant
information in the realization. Stationarity does not require the
values at different sites to be independent.

\begin{proof}
We verify the hypotheses of Lindenstrauss's pointwise ergodic theorem
\cite[Theorem~1.2 and the proof of Theorem~3.3]{Lindenstrauss2001} for the group
$G=\Z^2$, then identify its limit and normalization. In our application,
we work with the joint law of the three slack fields on their canonical
configuration space. Stationarity means that coordinate shifts preserve
this law, as described above. We use the invariant $\sigma$-field of
this joint action throughout.

\emph{Step 1: count the sites and identify the area scale.}
Write $D=I_1\times I_2$, where $I_r$ is a bounded interval of length
$\ell_r>0$. Set
\[
 J_{r,k}=kI_r\cap\Z,\qquad n_{r,k}=|J_{r,k}|,
 \qquad F_k=kD\cap\Z^2=J_{1,k}\times J_{2,k}.
\]
Counting the integers between the two scaled endpoints gives
$n_{r,k}=k\ell_r+O(1)$, irrespective of whether an endpoint is included.
Consequently
\[
 |F_k|=n_{1,k}n_{2,k}
      =k^2\ell_1\ell_2+O_D(k)=|D|k^2+O_D(k),
 \qquad \frac{|F_k|}{k^2}\longrightarrow |D|.
\]
After discarding a finite initial segment, all $F_k$ are nonempty and
$|F_k|\ge\tfrac12|D|k^2$. The windows need not contain the origin
or be nested. For example, if $D=[1,2]^2$, the windows $D$, $2D$,
and $3D$ move away from the origin as they expand; see
Figure~\ref{fig:ergodic-dilation}.

\begin{figure}[htbp]
\centering
\begin{tikzpicture}[x=1cm,y=1cm,every node/.style={font=\small}]
\node[anchor=west] at (.15,6.1)
  {\textbf{(a)} Growing windows in lattice coordinates};
\node[anchor=west] at (8.1,6.1)
  {\textbf{(b)} A fixed window after rescaling};

\begin{scope}[shift={(1.0,1.0)},x=.68cm,y=.68cm]
  \draw[step=1,softgray!18,line width=.25pt] (0,0) grid (6,6);
  \fill[softgray!10] (1,1) rectangle (2,2);
  \fill[teal!10] (2,2) rectangle (4,4);
  \fill[inkblue!11] (3,3) rectangle (6,6);
  \draw[softgray,line width=.8pt] (1,1) rectangle (2,2);
  \draw[teal!70!black,dashed,line width=.9pt] (2,2) rectangle (4,4);
  \draw[inkblue,line width=1pt] (3,3) rectangle (6,6);
  \foreach \x in {1,2} {
    \foreach \y in {1,2} {\fill[inkblue] (\x,\y) circle (1.35pt);}
  }
  \foreach \x in {2,3,4} {
    \foreach \y in {2,3,4} {\fill[inkblue] (\x,\y) circle (1.35pt);}
  }
  \foreach \x in {3,4,5,6} {
    \foreach \y in {3,4,5,6} {\fill[inkblue] (\x,\y) circle (1.35pt);}
  }
  \draw[-stealth,line width=.65pt] (0,0)--(6.65,0);
  \draw[-stealth,line width=.65pt] (0,0)--(0,6.65);
  \foreach \t in {1,2,3,4,5,6} {
    \draw[line width=.4pt] (\t,0)--(\t,-.10);
    \draw[line width=.4pt] (0,\t)--(-.10,\t);
    \node[below,font=\scriptsize] at (\t,-.10) {$\t$};
    \node[left,font=\scriptsize] at (-.10,\t) {$\t$};
  }
  \node[below left] at (0,0) {$0$};
  \node[right] at (6.65,0) {$z_1$};
  \node[above] at (0,6.65) {$z_2$};
  \node[softgray] at (1.45,2.48) {$D$};
  \node[teal!70!black] at (2.65,4.43) {$2D$};
  \node[inkblue] at (4.9,6.44) {$3D$};
\end{scope}
\node[align=center,text width=7.0cm] at (3.65,0)
  {$D=[1,2]^2$: dilation also moves the window.\\
   The three windows are not nested.};

\fill[inkblue!5] (9.3,1.25) rectangle (13,4.95);
\fill[orange!25] (10.225,2.175) rectangle (11.15,3.1);
\foreach \j in {0,1,2,3,4} {
  \draw[inkblue!28,line width=.35pt]
    ({9.3+.925*\j},1.25)--({9.3+.925*\j},4.95);
  \draw[inkblue!28,line width=.35pt]
    (9.3,{1.25+.925*\j})--(13,{1.25+.925*\j});
}
\draw[inkblue,line width=1pt] (9.3,1.25) rectangle (13,4.95);
\draw[orange!75!black,line width=.8pt]
  (10.225,2.175) rectangle (11.15,3.1);
\foreach \x in {0,1,2,3,4} {
  \foreach \y in {0,1,2,3,4} {
    \fill[inkblue] ({9.3+.925*\x},{1.25+.925*\y}) circle (1.35pt);
  }
}
\node[above] at (11.15,5.18) {$x=z/k\in D$};
\node[left] at (9.2,1.25) {$1$};
\node[left] at (9.2,4.95) {$2$};
\node[below] at (9.3,1.16) {$1$};
\node[below] at (13,1.16) {$2$};
\draw[|-|,line width=.55pt] (10.225,1.02)--(11.15,1.02);
\node[below] at (10.6875,1.0) {$1/k$};
\node[font=\scriptsize] at (10.6875,2.6375) {$k^{-2}$};
\node[align=left,anchor=west,text width=1.8cm] at (13.6,2.6375)
  {area of\\one cell};
\draw[-stealth,orange!75!black,line width=.65pt]
  (13.5,2.6375)--(11.23,2.6375);
\node[align=center,text width=7.0cm] at (11.6,0)
  {Each dot carries its original weight $W(z)$.\\
   Shown with $k=4$ and mesh $1/k$.};
\end{tikzpicture}
\caption{Dilation and normalization. Left: for $D=[1,2]^2$, the
windows $D$, $2D$, and $3D$ expand and move away from the origin; their
lattice sites form $F_1$, $F_2$, and $F_3$. Right: rescaling $z\mapsto z/k$
returns $kD$ to the fixed rectangle $D$, with lattice mesh $1/k$
(shown for $k=4$). A lattice cell has area $k^{-2}$, which explains
the normalization in \eqref{geo:ergodic-average}. Boundary sites give
the order-$k$ discrepancy between $|F_k|$ and $k^2|D|$.}
\label{fig:ergodic-dilation}
\end{figure}

\emph{Step 2: fixed translations change only a negligible boundary layer.}
Fix $u=(u_1,u_2)\in\Z^2$. Translating an interval of consecutive
integers by $u_r$ changes at most $2|u_r|$ of its points. Translate
$F_k$ first horizontally and then vertically. By the triangle inequality
for symmetric differences, we have
\begin{equation*}
 |(F_k+u)\mathbin{\triangle}F_k|
 \le 2|u_1|n_{2,k}+2|u_2|n_{1,k}.
\end{equation*}
Dividing by $|F_k|=n_{1,k}n_{2,k}$, one has
\begin{equation*}
 \frac{|(F_k+u)\mathbin{\triangle}F_k|}{|F_k|}
 \le\frac{2|u_1|}{n_{1,k}}+\frac{2|u_2|}{n_{2,k}}
 \longrightarrow 0 \qquad \text{as }k\to \infty.
\end{equation*}
This is known as the F\o lner property. Geometrically, a fixed translation
changes strips of bounded width along a boundary of length $O_D(k)$,
while the whole rectangle contains order $k^2$ sites
(Figure~\ref{fig:ergodic-geometry}, left). The formulation using finite
sets of translations follows by a finite union bound; these are the
compact subsets of the discrete group $\Z^2$.

\emph{Step 3: all earlier difference sets fit in one comparable box.}
Temperedness is the additional condition
\cite[Definition~1.1]{Lindenstrauss2001}
\begin{equation*}
 \left|\bigcup_{j<k}F_j^{-1}F_k\right|\le C_D|F_k|.
\end{equation*}
For the additive group $\Z^2$, the set $F_j^{-1}F_k$ is exactly
$F_k-F_j=\{p-q:p\in F_k,\ q\in F_j\}$. Choose $R_D\ge1$ with
$D\subset[-R_D,R_D]^2$. For $j<k$, every such displacement satisfies
\[
 \|p-q\|_\infty\le R_Dk+R_Dj\le2R_Dk.
\]
Thus all the difference sets, simultaneously, lie in the single box
$[-2R_Dk,2R_Dk]^2\cap\Z^2$. Its number of lattice points gives
\begin{equation*}
 \left|\bigcup_{j<k}(F_k-F_j)\right|
 \le (4R_Dk+1)^2
 \le \frac{2(4R_D+1)^2}{|D|}\,|F_k|,
\end{equation*}
where the last inequality uses the lower bound from Step~1 and $k\ge 1$;
indices in the discarded initial segment are omitted. We count the
union inside one box, so overlaps are counted only once. Summing a
separate order-$k^2$ bound for each $j<k$ would lose this fact.
Neither nesting nor containment of the origin is used in the box
argument (Figure~\ref{fig:ergodic-geometry}, right).

\begin{figure}[htbp]
\centering
\begin{tikzpicture}[x=1cm,y=1cm,every node/.style={font=\small}]
\node[anchor=west] at (.15,6.15)
  {\textbf{(a)} A fixed shift changes boundary cells};
\node[anchor=west] at (8.1,6.15)
  {\textbf{(b)} One box controls all earlier differences};

\begin{scope}[shift={(.75,1.55)},x=.7cm,y=.7cm]
  \fill[inkblue!9] (1,1) rectangle (6,4);
  \fill[orange!23] (0,0) rectangle (6,1);
  \fill[orange!23] (0,1) rectangle (1,4);
  \fill[orange!23] (1,4) rectangle (7,5);
  \fill[orange!23] (6,1) rectangle (7,4);
  \draw[step=1,softgray!25,line width=.25pt] (0,0) grid (6,4);
  \draw[step=1,softgray!25,line width=.25pt] (1,1) grid (7,5);
  \foreach \x in {1,2,3,4,5} {
    \foreach \y in {1,2,3} {
      \fill[inkblue] ({\x+.5},{\y+.5}) circle (1.25pt);
    }
  }
  \foreach \x in {0,1,2,3,4,5} {
    \fill[orange!75!black] ({\x+.5},.5) circle (1.25pt);
  }
  \foreach \y in {1,2,3} {
    \fill[orange!75!black] (.5,{\y+.5}) circle (1.25pt);
    \fill[orange!75!black] (6.5,{\y+.5}) circle (1.25pt);
  }
  \foreach \x in {1,2,3,4,5,6} {
    \fill[orange!75!black] ({\x+.5},4.5) circle (1.25pt);
  }
  \draw[inkblue,line width=1pt] (0,0) rectangle (6,4);
  \draw[orange!75!black,dashed,line width=1pt] (1,1) rectangle (7,5);
  \draw[-stealth,inkblue,line width=.8pt] (-.05,4.12)--(.95,5.12);
  \node[above left] at (.42,4.65) {$u$};
  \node[inkblue,below] at (1.5,-.2) {$F_k$};
  \node[orange!75!black,above] at (4.4,5.15) {$F_k+u$};
\end{scope}
\node[align=center,text width=7.0cm] at (3.65,.55)
  {Changed cells: $|(F_k+u)\triangle F_k|=O_{D,u}(k)$.\\
   Total cells: $|F_k|\asymp_D k^2$.};

\begin{scope}[shift={(10.36,2.61)},x=.32cm,y=.32cm]
  \fill[inkblue!10] (-2,-2) rectangle (5,5);
  \fill[teal!9] (0,0) rectangle (6,6);
  \fill[orange!13] (2,2) rectangle (7,7);
  \draw[softgray,dashed,line width=.8pt] (-4,-4) rectangle (8,8);
  \draw[inkblue,line width=1pt] (-2,-2) rectangle (5,5);
  \draw[teal!70!black,dashed,line width=.9pt] (0,0) rectangle (6,6);
  \draw[orange!75!black,dotted,line width=1.1pt] (2,2) rectangle (7,7);
  \fill[inkblue] (0,0) circle (1.2pt);
  \node[below left] at (0,0) {$0$};
\end{scope}
\node[above] at (10.95,5.38) {Common box $[-k,2k]^2$};
\node[align=center] at (14.15,5.02) {$F_4-F_j$};
\node[anchor=west] at (13.65,4.45) {$j=1$};
\node[anchor=west] at (13.65,3.25) {$j=2$};
\node[anchor=west] at (13.65,2.05) {$j=3$};
\draw[-stealth,orange!75!black,line width=.6pt] (13.55,4.45)--(12.63,4.37);
\draw[-stealth,teal!70!black,line width=.6pt] (13.55,3.25)--(12.31,2.93);
\draw[-stealth,inkblue,line width=.6pt] (13.55,2.05)--(11.99,2.29);
\node[align=center,text width=7.3cm] at (11.65,.55)
  {$\displaystyle\bigcup_{j<k}(F_k-F_j)\subset[-k,2k]^2\cap\mathbb Z^2$.\\
   Count the sites in one box: $O_D(k^2)$.};
\node[align=center,text width=7.0cm,font=\scriptsize] at (3.65,-.43)
  {Each cell represents one lattice site.};
\node[align=center,text width=7.3cm,font=\scriptsize] at (11.65,-.43)
  {Example: $D=[1,2]^2$; the drawing uses $k=4$.};
\end{tikzpicture}
\caption{The two geometric conditions in the ergodic theorem.
Left: each cell represents one lattice site. A fixed translation changes
only the orange boundary cells, whose number grows linearly with $k$.
Right: for $D=[1,2]^2$ and $k=4$, the outlines are the convex hulls of
$F_4-F_1$, $F_4-F_2$, and $F_4-F_3$, namely $[2,7]^2$, $[0,6]^2$, and
$[-2,5]^2$. They are not nested, but they lie in one common box
$[-k,2k]^2$. Counting this box once bounds their union by order $k^2$.
For general $D$, Step~3 uses $[-2R_Dk,2R_Dk]^2$ instead.}
\label{fig:ergodic-geometry}
\end{figure}

\emph{Step 4: apply the pointwise theorem and identify the limit.}
Let $X=W(0)$, and define
\[
 \mathcal A_k X(\omega)
   =\frac1{|F_k|}\sum_{z\in F_k}X(\tau_z\omega)
   =\frac1{|F_k|}\sum_{z\in F_k}W(z,\omega).
\]
Steps~2 and~3 verify precisely the two conditions on the averaging
sets in the cited theorem. It follows that these averages converge
almost surely. The proof of
\cite[Theorem~3.3]{Lindenstrauss2001} identifies the
limit as $m=\E[X\mid\mathcal I]$: the invariant part $m$ is unchanged
by every average, and the part $X-m$, whose invariant conditional
expectation is zero, has averages tending to zero. Hence, we have
\begin{equation*}
 \mathcal A_k X=m+\mathcal A_k(X-m)\longrightarrow m
 \quad\text{a.s.}.
\end{equation*}
Invariance here is initially modulo null sets; since $\Z^2$ is
countable, the equalities $m\circ\tau_z=m$ hold for all lattice
shifts on one event of probability one.

The boundary estimate explains the cancellation underlying this
theorem. If $h$ is bounded and $u\in\Z^2$ is fixed, then we obtain
\begin{equation*}
 \left|\mathcal A_k(h\circ\tau_u-h)\right|
 \le \|h\|_\infty
      \frac{|(F_k+u)\mathbin{\triangle}F_k|}{|F_k|}
 \longrightarrow 0.
\end{equation*}
In the cited proof, finite sums of these bounded differences are
dense in the subspace of $L^1$ functions with zero invariant
conditional expectation. The maximal inequality for tempered
sequences extends the convergence to that entire subspace.
This is why the cardinality estimates suffice for the theorem's
hypotheses even though $W$ itself need not be bounded. A small number
of boundary sites alone would not bound their total unbounded weight.

Finally, the normalization in the lemma follows from
\begin{equation*}
 \frac1{k^2}\sum_{z\in F_k}W(z)
 =\frac{|F_k|}{k^2}\,\mathcal A_k X
 \longrightarrow |D|m \text{ as }k\to\infty.
\end{equation*}

\emph{Step 5: choose one event for the required family of limits.}
For each fixed field and rectangle, the preceding argument supplies
an event of probability one. Intersect these events over the
prescribed countable collection. The intersection still has
probability one. In particular, the three slack fields and all
rectangles with rational endpoints can be treated simultaneously.
Every field uses the same invariant sigma field of the joint action;
the temperedness constant may depend on the rectangle. No uniform
constant over the family and no rate of convergence are required.
\end{proof}

\noindent\emph{A nonergodic example.}
Let $C$ be uniform on $\{1,3\}$ and let $U$ be independent and uniform
on $\{0,1\}$. We define the positive stationary field
\begin{equation*}
 W(z)=C+\tfrac14(-1)^{z_1+z_2+U},
 \qquad
 \tau_y(C,U)=(C,U+y_1+y_2\pmod2).
\end{equation*}
Translations change the checkerboard phase $U$, while $C$ is invariant.
The invariant sigma field is therefore $\mathcal I=\sigma(C)$, and
$\E[W(0)\mid\mathcal I]=C$, although $\E W(0)=2$.
On a lattice rectangle, the checkerboard sum factors into two
alternating sums, each of absolute value at most one. Thus, we get
\begin{equation*}
 \frac1{k^2}\sum_{z\in F_k}W(z)
   =C\frac{|F_k|}{k^2}+\varepsilon_k,
 \qquad |\varepsilon_k|\le\frac1{4k^2},
\end{equation*}
and the limit is $C|D|$. The local oscillation averages out, while the
global choice $C=1$ or $C=3$ remains. This illustrates why the next
proposition uses the possibly random densities
$b_i=\E[A_i(0)\mid\mathcal I]$. The passage from those averaged
curvatures to a quadratic height profile requires the additional
convexity and compactness argument given there.

\Needspace{15\baselineskip}
\begin{proposition}[Quadratic asymptotics of stationary curvature]
\label{geo:homogenization}
Fix $s\in(0,\infty)^3$. Let $g:\Z^2\to\mathbb{R}$ be a random lattice
function, considered modulo affine functions, and suppose that its
slack field
\begin{equation*}
 A_i(z)=s_i-\Delta_i g(z)
\end{equation*}
is stationary. Assume that every $A_i(z)$ is strictly positive almost
surely and integrable. Let $\mathcal I$ be the invariant $\sigma$-field of
the vector-valued random field $(A_0,A_1,A_2)$ under the shifts
$(\tau_yA)_i(z)=A_i(z+y)$, $y\in\Z^2$, and set
\[
 b_i=\E[A_i(0)\mid\mathcal I].
\]
Then almost surely $0<b_i<\infty$ for all $i$. On the same event there
is a quadratic polynomial $q$, with
$\Delta_iq=s_i-b_i$, such that, for every fixed $v\in\Z^2$,
\begin{equation}
 \sup_{\substack{z\in\Z^2\\ |z|\le2R}}|g(z)-q(z)|=o(R^2),
 \qquad
 \sup_{\substack{z\in\Z^2\\ |z|\le2R}}
          |D_v(g-q)(z)|=o(R)
 \quad (R\to\infty).
 \label{geo:quadratic-asymptotics}
\end{equation}
The scale $R$ may be real, and the assertions hold simultaneously for
all fixed lattice directions. The Hessian of $q$ is $H_s-H_b$.
Its affine part can be chosen after fixing a representative of $g$;
adding an affine function to $q$ does not change the stated asymptotics.
\end{proposition}

The proof has four steps. Positivity of the slacks makes the interpolant
of $Q_s-g$ convex. We first average its curvature, obtaining the constant
matrix $H_b$. Curvature alone leaves an affine ambiguity, which we remove
by subtracting a supporting plane. With this normalization, convexity
supplies compactness and upgrades the curvature limit to uniform
convergence of the normalized functions. Finally, comparison with secant
slopes gives uniform control of all subgradients, including at edges and
vertices of the triangulation.

\begin{proof}
Finiteness of $b_i$ follows from integrability. If
$E_i=\{b_i=0\}\in\mathcal I$, then
$\E[A_i(0)\1_{E_i}]=\E[b_i\1_{E_i}]=0$.
Strict positivity of $A_i(0)$ therefore gives $\PP(E_i)=0$.
In particular, the matrix $H_b$ is positive definite, since
\[
 \xi^\top H_b\xi
 =b_0\xi_1^2+b_1(\xi_1-\xi_2)^2+b_2\xi_2^2>0
 \qquad(\xi\ne0).
\]
Work on an event of probability one on which all slacks are positive
and all the ergodic averages below converge. Fix a realization in this
event for the remainder of the proof. The vector $b$ is fixed once this
realization is chosen, although it may be random under the original law.

\emph{Step 1: average the curvature.}
Apply Lemma~\ref{geo:ergodic} to the three fields $A_i$ and all
rectangles with rational endpoints. On one event of probability one,
their sums, normalized by $k^{-2}$, converge to $b_i|D|$ on
every such rectangle. These limits also hold at real scales
$R\to\infty$. To see this, put $k=\lfloor R\rfloor$. For a fixed
rational rectangle $D$, choose rational inner and outer rectangles
$D^-\subset D\subset D^+$ by moving each side of $D$ a small rational
distance inward and outward. For all sufficiently large $k$,
$D^-\subset(R/k)D\subset D^+$. Nonnegativity gives
\[
 \frac{k^2}{R^2}\frac1{k^2}\sum_{z\in kD^-\cap\Z^2}A_i(z)
 \le \frac1{R^2}\sum_{z\in RD\cap\Z^2}A_i(z)
 \le \frac{k^2}{R^2}\frac1{k^2}\sum_{z\in kD^+\cap\Z^2}A_i(z).
\]
The outside terms tend to $b_i|D^-|$ and $b_i|D^+|$, respectively,
since $R/k\to1$. Letting the inner and outer rectangles tend to $D$
proves the limit for real $R$. These approximations can all be chosen from the
same countable family of rational rectangles.

Consequently, using approximation by rectangular step functions we have
\begin{equation}
 R^{-2}\sum_{z\in\Z^2}A_i(z)\psi(z/R)
 \longrightarrow b_i\int_{\R^2}\psi(x)\,dx,
 \qquad \psi\in C_c(\R^2).
 \label{geo:weighted-measures}
\end{equation}
The convergence holds on the same event for every $\psi$: first use
a countable uniformly dense family of continuous functions on each
compact box, and then use the bounded normalized mass on that box
to pass to arbitrary continuous test functions. More explicitly,
an error bounded by $\delta$ in the test function contributes at most
$\delta$ times that nonnegative normalized mass. This also justifies
the passage from rectangular step functions to continuous test functions.

We set
\begin{equation*}
 F=\mathcal P(Q_s|_{\Z^2}-g),\qquad
 F_R(x)=R^{-2}F(Rx).
\end{equation*}
$Q_s$ turns every slack into a nonnegative curvature
weight
\begin{equation*}
 \Delta_i(Q_s-g)(z)=s_i-\Delta_i g(z)=A_i(z).
\end{equation*}
Lemma~\ref{geo:edge} therefore shows that $F$ is convex. The proof
uses the convexity of this interpolant; $g$ itself may be nonconvex.
For a smooth function, $D^2F_R(x)=D^2F(Rx)$: two derivatives cancel
the prefactor $R^{-2}$. Passing to integrals contributes the Jacobian
$R^{-2}$ under $y=Rx$. The same change of variables in the definition
of distributional derivatives gives
\[
 \int\psi(x)\,dD^2F_R(x)
 =R^{-2}\int\psi(y/R)\,dD^2F(y).
\]
For $y\in E_i(z)$, replacing $\psi(y/R)$ by $\psi(z/R)$ has error
bounded by the modulus of continuity of $\psi$ at $3/R$.
Equation~\eqref{geo:weighted-measures} bounds the relevant normalized
weights on every compact set, so the total replacement error tends
to zero. A vertical or horizontal edge has length one. A diagonal
edge has length $\sqrt2$ and already carries the factor $\sqrt2$ in
\eqref{geo:hessian}. Its resulting coefficient is therefore $2b_1$.
Together with \eqref{geo:normalization}, these facts give
\begin{equation}
 D^2F_R\rightharpoonup H_b\,dx
 \quad\text{as locally finite matrix-valued measures}.
 \label{geo:hessian-limit}
\end{equation}
The convergence is entrywise against compactly supported continuous
test functions. These are positive semidefinite matrix-valued measures:
for every vector $\xi$, the scalar measure $\xi^\top D^2F_R\xi$ is
nonnegative. Individual matrix entries can still be signed. For such a
measure $M$, positivity gives
$|M_{j\ell}|\le(M_{jj}+M_{\ell\ell})/2\le\tr M$ as measures.
Thus a bound on the scalar trace controls the total variation of every
entry on compact sets.

\emph{Step 2: fix the affine part and obtain compactness.}
A Hessian determines a function only up to an affine term, so the
curvature limit alone does not bound the rescaled functions. We fix
that freedom by a supporting plane before using convexity.
Let $L$ be the affine extension of $F$ on the triangle
$[0,e_1,e_{12}]$. On the interior of this triangle the gradient is
$\nabla L$, and the convex supporting-plane inequality gives $F\ge L$
on all of $\R^2$. Thus
$\widetilde F=F-L\ge0$ and $\widetilde F(0)=0$. We write
\begin{equation*}
 G_R(x)=R^{-2}\widetilde F(Rx),\qquad
 \mu_R=\tr D^2G_R.
\end{equation*}
Subtracting an affine function does not change the Hessian.
By testing \eqref{geo:hessian-limit} against a nonnegative continuous
cutoff equal to one on a given ball, we obtain a uniform bound on
$\mu_R$ on that ball for all sufficiently large $R$.

We next explain why the curvature bound controls these normalized
functions. The geometry of the estimate is shown in
Figure~\ref{fig:curvature-compactness}.
For $r\ge 0$, we define the circular average
\begin{equation*}
 a_R(r)=\frac1{2\pi}\int_0^{2\pi}
 G_R(r\cos\theta,r\sin\theta)\,d\theta.
\end{equation*}
For each direction, the restriction of $G_R$ to the corresponding ray
is convex. Hence $a_R$ is convex; it is also nonnegative and vanishes
at zero, so it is nondecreasing. For almost every $r>0$, differentiating
the circular average and summing the divergence theorem over the
triangles meeting the disk yields
\begin{equation*}
 2\pi r a_R'(r)=\mu_R(B_r).
\end{equation*}
The paired interior-edge fluxes are precisely the Laplacian measure
in \eqref{geo:hessian}. At every differentiability radius, convexity gives
$0=a_R(0)\ge a_R(r)-r a_R'(r)$, or equivalently
$a_R(r)\le r a_R'(r)$. Fix $M>0$ and choose such a
radius in $[3M,4M]$. Then
\[
 a_R(r)\le\frac1{2\pi}\mu_R(B_{4M}).
\]
For $|x|\le M$, the ball $B(x,M)$ has barycenter $x$ and is contained
in $B_{2M}$. Jensen's inequality, nonnegativity, and monotonicity
of $a_R$ therefore give
\begin{align*}
 G_R(x)
 &\le\frac1{\pi M^2}\int_{B(x,M)}G_R(y)\,dy
 \le\frac1{\pi M^2}\int_{B_{2M}}G_R(y)\,dy\\
 &=\frac2{M^2}\int_0^{2M}t a_R(t)\,dt
 \le4a_R(r).
\end{align*}
Combining the last two estimates gives the explicit local bound
\[
 0\le\sup_{B_M}G_R\le\frac2\pi\mu_R(B_{4M}).
\]
The right side is bounded for all sufficiently large $R$, so $G_R$ is
locally uniformly bounded. The supporting-plane normalization is
essential here: it gives both nonnegativity and a common minimum at zero.

\begin{figure}[htbp]
\centering
\begin{tikzpicture}[x=.63cm,y=.63cm,every node/.style={font=\small}]
\fill[softgray!5] (0,0) circle (2);
\draw[softgray,dashed,line width=.6pt] (0,0) circle (3.5);
\draw[softgray,line width=.6pt] (0,0) circle (2);
\fill[inkblue!12] (.75,.35) circle (1);
\draw[inkblue,line width=.9pt] (.75,.35) circle (1);
\fill (0,0) circle (1.3pt);
\node[below left] at (0,0) {$0$};
\fill[inkblue] (.75,.35) circle (1.5pt);
\node[above left] at (.75,.35) {$x$};
\draw[inkblue] (.75,.35)--(1.75,.35);
\node[above,inner sep=2pt] at (1.25,.35) {$M$};
\node[softgray] at (-2.1,2.5) {$B_r$};
\node[softgray,fill=white,inner sep=1pt] at (-1.15,-1.35) {$B_{2M}$};
\node[inkblue,fill=white,inner sep=1pt] at (1.3,-.95) {$B(x,M)$};
\node[anchor=west,align=left] at (4.3,2.15)
 {$|x|\le M,\quad 3M\le r\le4M$\\[3pt]
  $B(x,M)\subset B_{2M}\subset B_r$};
\node[anchor=west,align=left] at (4.3,.2)
 {Jensen and circular averages:\\[3pt]
  $G_R(x)\le4a_R(r)$};
\node[anchor=west,align=left] at (4.3,-1.8)
 {Curvature controls the average:\\[3pt]
  $a_R(r)\le\mu_R(B_{4M})/(2\pi)$};
\end{tikzpicture}
\caption{The disks used in the compactness step of
Proposition~\ref{geo:homogenization}. These are averaging domains, not
level sets of $G_R$. Nonnegativity allows enlargement from $B(x,M)$ to
$B_{2M}$; convexity then bounds its average by a circular average at
$r\in[3M,4M]$. The curvature measure controls that circular average.}
\label{fig:curvature-compactness}
\end{figure}
It is also locally equi-Lipschitz. Recall that a subgradient
$p\in\partial G_R(x)$ satisfies
$G_R(y)\ge G_R(x)+p\cdot(y-x)$ for every $y$.
If $0\le G_R\le C$ on $B_{2M}$,
$x\in B_M$, and $p\in\partial G_R(x)$ is nonzero, the supporting
plane inequality at $x+Mp/|p|$ gives $|p|\le C/M$.
The subgradient bound gives a common Lipschitz constant on $B_M$.
Arzel\`a--Ascoli and a diagonal extraction therefore yield a locally
uniformly convergent subsequence from every sequence $R\to\infty$.

\emph{Step 3: identify the function limit.}
Any such limit $G$ is convex, nonnegative, and satisfies $G(0)=0$.
Local uniform convergence allows passage to distributional derivatives.
Using
\eqref{geo:hessian-limit} gives $D^2G=H_b\,dx$.
A distribution with zero Hessian on the connected space $\R^2$
is affine. Therefore, for some $\ell\in\R^2$ and $c\in\R$,
\[
 G(x)=Q_b(x)+\ell\cdot x+c.
\]
Since $G(0)=0$, we have $c=0$. This representation makes $G$
differentiable, and its minimum at zero gives
$0=\nabla G(0)=\ell$. Thus the supporting-plane normalization has
removed exactly the affine ambiguity left by the Hessian.
Every subsequential limit is $Q_b$. If the whole family failed to
converge locally uniformly, a sequence staying a fixed distance from
$Q_b$ on some compact set would have a convergent subsequence,
contradicting this identification. Hence
\begin{equation}
 G_R\longrightarrow Q_b
 \quad\text{locally uniformly as real }R\to\infty.
 \label{geo:function-limit}
\end{equation}

\emph{Step 4: pass from values to first differences.}
Uniform convergence of arbitrary functions would not control their
derivatives. Here convexity bounds every subgradient between two
difference quotients, and the limiting quadratic is differentiable.
Since $G_R$ is finite and convex on all of $\R^2$, its subdifferential
is nonempty at every point.
Set $\eta_R=\sup_{B_4}|G_R-Q_b|\to0$.
For $x\in B_3$, $p\in\partial G_R(x)$, $j=1,2$, and $0<h<1$,
the supporting plane inequalities imply
\[
 \frac{G_R(x)-G_R(x-he_j)}h\le p_j
 \le\frac{G_R(x+he_j)-G_R(x)}h.
\]
Since $Q_b$ is quadratic, it follows that
\[
 |p_j-\partial_jQ_b(x)|
 \le\frac{2\eta_R}{h}+\frac h2|(H_b)_{jj}|.
\]
These bounds hold at every point and for every subgradient, even when
$G_R$ has no gradient there; see Figure~\ref{fig:convex-slope-squeeze}.
For fixed $h$, the first term tends to zero uniformly in $x$ and $p$.
We may then let $h\downarrow0$, obtaining
\begin{equation}
 \delta_R:=\sup_{x\in B_3}\sup_{p\in\partial G_R(x)}
             |p-\nabla Q_b(x)|\longrightarrow0.
 \label{geo:subgradient-limit}
\end{equation}

\begin{figure}[htbp]
\centering
\begin{tikzpicture}[x=1.15cm,y=1.15cm,every node/.style={font=\small}]
\draw[-stealth,softgray,line width=.5pt] (-2.2,0)--(2.25,0);
\draw[-stealth,softgray,line width=.5pt] (0,-.78)--(0,2.48);
\draw[softgray,dashed,line width=.5pt] (-1.4,0)--(-1.4,1.21);
\draw[softgray,dashed,line width=.5pt] (1.4,0)--(1.4,1.21);
\draw[inkblue,line width=1.2pt] (-2,2.2)--(-1,.55)--(0,0)--(1,.55)--(2,2.2);
\draw[teal!70!black,dashed,line width=.9pt] (-1.4,1.21)--(0,0)--(1.4,1.21);
\draw[orange!75!black,line width=.9pt] (-1.85,-.6475)--(2,.7);
\fill[inkblue] (0,0) circle (1.7pt);
\fill[teal!70!black] (-1.4,1.21) circle (1.5pt);
\fill[teal!70!black] (1.4,1.21) circle (1.5pt);
\node[below,fill=white,inner sep=1pt] at (-1.4,-.06) {$-h$};
\node[below left,fill=white,inner sep=1pt] at (-.04,-.08) {$0$};
\node[below,fill=white,inner sep=1pt] at (1.4,-.06) {$h$};
\node[right] at (2.25,0) {$t$};
\node[teal!70!black,fill=white,inner sep=1pt] at (-1.05,1.03) {$s_-$};
\node[teal!70!black,fill=white,inner sep=1pt] at (.92,1.02) {$s_+$};
\node[orange!75!black,above,fill=white,inner sep=1pt] at (1.75,.65) {$p_j$};
\node[align=center,text width=5.8cm] at (0,2.9)
 {The convex restriction\\$t\mapsto G_R(x+te_j)-G_R(x)$};
\node[anchor=west,align=left] at (3,2.4)
 {$\displaystyle s_- = \frac{G_R(x)-G_R(x-he_j)}h$\\[8pt]
  $\displaystyle s_+ = \frac{G_R(x+he_j)-G_R(x)}h$};
\node[anchor=west,align=left] at (3,.95)
 {Every supporting slope satisfies\\[4pt]
  $\displaystyle s_-\le p_j\le s_+$.};
\node[anchor=west,align=left] at (3,-.15)
 {Comparison with the smooth quadratic:\\[5pt]
  $\displaystyle |p_j-\partial_jQ_b(x)|
    \le 2\eta_R/h+\tfrac h2|(H_b)_{jj}|$.};
\end{tikzpicture}
\caption{The secant squeeze used in Step~4. The blue curve is a convex
piecewise affine restriction, the dashed lines are secants, and the
orange line is a supporting line at the central vertex. Its slope lies
between the two secant slopes. The same bounds hold for every
supporting line, which is why the estimate includes nondifferentiable
points of the interpolant. Uniform closeness to the smooth quadratic
then controls both secant slopes.}
\label{fig:convex-slope-squeeze}
\end{figure}

Fix $v\in\Z^2$. For $|z|\le2R$ and sufficiently large $R$, both
$z/R$ and $(z+v)/R$ belong to $B_3$. The larger control ball $B_3$
provides room for the second endpoint even when $|z|=2R$. If $p$ and $p'$ are
subgradients at these two points, respectively, then
\[
 p\cdot v\le R^{-1}D_v\widetilde F(z)\le p'\cdot v.
\]
To compare this with the quadratic difference, use
\[
 \nabla Q_b((z+v)/R)-\nabla Q_b(z/R)=H_bv/R,
 \qquad
 \frac{D_vQ_b(z)}R=\nabla Q_b(z/R)\cdot v+\frac{Q_b(v)}R.
\]
Since $v^\top H_bv=2Q_b(v)\ge0$, the two subgradient bounds yield
\[
 \sup_{|z|\le2R}\frac{|D_v(\widetilde F-Q_b)(z)|}{R}
 \le |v|\delta_R+\frac{Q_b(v)}R\longrightarrow0.
\]
The corresponding value estimate follows directly by scaling:
\[
 \sup_{|z|\le2R}\frac{|\widetilde F(z)-Q_b(z)|}{R^2}
 \le\sup_{B_2}|G_R-Q_b|\longrightarrow0.
\]
Finally, at lattice vertices,
$F(z)=Q_s(z)-g(z)$. Therefore
\[
 q=Q_s-Q_b-L,
 \qquad g-q=-(\widetilde F-Q_b)
\]
has $\Delta_iq=s_i-b_i$ and satisfies
\eqref{geo:quadratic-asymptotics}. On the event of probability one
fixed above, the argument applies to every fixed lattice direction.
\end{proof}

\begin{remark}
\label{geo:nonergodic}
The vector $b$ and the quadratic $q$ may depend on the invariant
component. The identity $\E\Delta_i g=0$ does not force
$\E[\Delta_i g\mid\mathcal I]=0$. Thus $q$ need not vanish or be
convex. The convex function used in the proof is
$F=\mathcal P(Q_s|_{\Z^2}-g)$, while $q$ approximates $g$ itself.
For the finite modifications below, the relevant property of $q$ is
its strictly positive slack $s_i-\Delta_iq=b_i$.
Lemma~\ref{lem:local} supplies the probabilistic hypotheses of
Proposition~\ref{geo:homogenization} for every subsequential weak
limit law considered here.
\end{remark}

\section{Local facet accessibility}
\label{sec:acc}

Now in this section we construct a finitely supported perturbation that saturates a
prescribed rhombus inequality and preserves all the constraints.
First, a finite modification makes the configuration agree with a
quadratic on any prescribed finite set. The quadratic has a constant
positive slack in each orientation. A second perturbation saturates
the chosen inequality within this region. We prove the replacement
lemma first. In the final construction, however, we choose the second
perturbation first, so that the finite region on which the background
must agree with the quadratic is already specified.

Throughout this section, fix a single admissible configuration
$g:\Z^2\to\R$ at parameter $s$. Suppose that a quadratic polynomial $q$ and a
vector $b\in(0,\infty)^3$ satisfy
\begin{equation}
 \Delta_iq=s_i-b_i,\qquad
 w:=g-q,\qquad
 |w(z)|=o(|z|^2),\qquad |D_vw(z)|=o(|z|)
 \quad (|z|\to\infty).
 \label{acc:asymptotics}
\end{equation}
Thus $q$ is a \emph{strictly admissible quadratic}: its slack in
orientation $i$ is the constant $b_i>0$. The adjective refers to these
strict rhombus inequalities; the Hessian of $q$ may be indefinite.
The bounds in \eqref{acc:asymptotics} are uniform outside large
balls. For the first-difference estimate, it suffices to take the
finitely many nonzero directions $v$ appearing as offsets in the
rhombus stencils. Assume also that, for every
sufficiently large integer $M$,
\begin{equation}
 s_i-\Delta_i g(z)\ge M^{-6}
 \quad\text{whenever the stencil }(i,z)
 \text{ is contained in }[-M,M]^2.
 \label{acc:slack-lower-bound}
\end{equation}
By Lemma~\ref{lem:local} and Proposition~\ref{geo:homogenization},
a random field with any of the local limit laws satisfies these
properties almost surely. Fix a realization with these properties.
The remaining construction is deterministic, with $q$ and $b$ fixed;
its radii may depend on the whole configuration. The asymptotic
estimates control a slow interpolation from $q$ to $g$. The slack
bound \eqref{acc:slack-lower-bound} then permits this interpolation
to be truncated at a larger radius.

Write
\begin{equation}
 \cC_s(g)=\{u:\Z^2\to\R:\ \supp u\text{ is finite and }
                  \Delta_i(g+u)(z)\le s_i\text{ for all }i,z\}.
 \label{acc:perturbation-set}
\end{equation}
For every $u\in\cC_s(g)$, admissibility already gives
\[
 \Delta_i u(z)\le s_i-\Delta_i g(z).
\]
We will construct a finitely supported perturbation attaining this
upper bound. The resulting identity \eqref{acc:support} determines
every slack from $\cC_s(g)$ and will be used in the final transport
argument.

\subsection{Finite replacement by a quadratic}

\begin{lemma}[Finite replacement by a strictly admissible quadratic]
\label{acc:replacement}
For every finite $C\subset\Z^2$, there is an admissible $g_C$
such that $g_C-g$ has finite support and $g_C=q$ on $C$.
\end{lemma}

\begin{proof}
If the interpolation coefficient were a constant $\lambda\in[0,1]$,
then $(1-\lambda)g+\lambda q$ would have slack at least $\lambda b_i$
in orientation $i$. A spatially varying coefficient produces additional
difference terms. We choose a positive cutoff $\chi$ whose derivatives
are controlled \emph{relative to $\chi$}; this makes those errors
small on the same scale as the available margin $b_i\chi$.
The factor $\chi$ is essential in both the error and the margin:
far from the core, the interpolation creates only the small margin
$b_i\chi$. A usual compact cutoff has derivative bounds in terms of
its outer radius, but those bounds do not in general remain small
relative to its value near the edge of its support. We therefore
first use a strictly positive cutoff with a polynomial tail. Once
this interpolation is admissible, we truncate its very small tail
at a larger radius, using the original slack in
\eqref{acc:slack-lower-bound}. Figure~\ref{fig:replacement} separates
these two comparisons.

\begin{figure}[htbp]
\centering
\begin{tikzpicture}[every node/.style={font=\small}]
  \begin{scope}[shift={(0,0)}]
    \node[anchor=west] at (-1.9,2.1) {\textbf{(a)} Two different slack comparisons};
    \fill[softgray!4] (-1.9,-1.9) rectangle (1.9,1.9);
    \fill[orange!16] (0,0) circle (1.65);
    \fill[inkblue!8] (0,0) circle (1.39);
    \fill[inkblue!22] (0,0) circle (.64);
    \draw[softgray,dashed,line width=.7pt] (0,0) circle (1.52);
    \draw[orange!65!black,densely dotted,line width=.5pt]
      (0,0) circle (1.65);
    \draw[orange!65!black,densely dotted,line width=.5pt]
      (0,0) circle (1.39);
    \draw[inkblue,line width=.8pt] (0,0) circle (.64);
    \fill (0,0) circle (1.3pt);
    \draw[inkblue] (0,0)--(-.453,.453);
    \node[above right,inner sep=1pt] at (-.3,.3) {$R_0$};
    \draw[softgray] (0,0)--(-1.075,-1.075);
    \node[above left,inner sep=1pt] at (-.75,-.75) {$R$};
    \draw[inkblue,-stealth] (.28,.28)--(2.12,1.4);
    \node[anchor=west,align=left,text width=3.9cm] at (2.22,1.4)
      {Core: $g_R=q$\\slack $b_i$};
    \draw[inkblue,-stealth] (.92,.6)--(2.12,.48);
    \node[anchor=west,align=left,text width=3.9cm] at (2.22,.48)
      {Interior interpolation\\compare with $b_i\chi$};
    \draw[orange!65!black,-stealth] (1.48,-.28)--(2.12,-.48);
    \node[anchor=west,align=left,text width=3.9cm] at (2.22,-.48)
      {Crossing stencils\\original slack};
    \draw[softgray,-stealth] (1.76,-1.32)--(2.12,-1.4);
    \node[anchor=west,align=left,text width=3.9cm] at (2.22,-1.4)
      {Exterior: $g_R=g$\\constraints unchanged};
  \end{scope}

  \begin{scope}[shift={(8.55,-.6)}]
    \node[align=center] at (.8,2.7)
      {\textbf{(b)} A crossing stencil\\coefficients of $\Delta_1$};
    \begin{scope}
      \clip (-.4,-.35) rectangle (2.0,2.0);
      \fill[softgray!4] (-.4,-.35) rectangle (2.0,2.0);
      \fill[inkblue!8] (-5,.8) circle (6);
      \draw[orange!65!black,dashed,thick] (-5,.8) circle (6);
    \end{scope}
    \draw[softgray,thick] (0,0)--(1.6,0)--(1.6,1.6)--(0,1.6)--cycle;
    \draw[inkblue,line width=1pt] (0,0)--(1.6,1.6);
    \foreach \p in {(0,0),(0,1.6)}
      \fill[inkblue] \p circle (2.5pt);
    \foreach \p in {(1.6,0),(1.6,1.6)}
      \draw[softgray,fill=white,line width=.8pt] \p circle (2.5pt);
    \node[below left,inner sep=3pt] at (0,0) {$-1$};
    \node[below right,inner sep=3pt] at (1.6,0) {$+1$};
    \node[above left,inner sep=3pt] at (0,1.6) {$+1$};
    \node[above right,inner sep=3pt] at (1.6,1.6) {$-1$};
    \node[orange!65!black,fill=white,inner sep=1pt] at (1.03,2.06)
      {$\partial B_R$};
    \node[anchor=west] at (-.65,-.82)
      {\textcolor{inkblue}{Filled:} $u=-\chi w$ inside};
    \node[anchor=west] at (-.65,-1.3)
      {Open: $u=0$ outside};
  \end{scope}

  \node[align=center,text width=14.8cm] at (4.4,-2.88)
    {$\displaystyle u=g_R-g=-\mathbf1_{B_R}\chi w,\qquad
      |\Delta_i u(z)|\le\sum_{v\in S_i}|u(z+v)|
      \le C_p\eps R_0^{10}R^{-8}<(R+4)^{-6}.$};
\end{tikzpicture}
\caption{The finite replacement uses two distinct margins. In (a),
stencils wholly inside $B_R$ use the interpolated quadratic margin,
while the orange band marks crossing stencils. The radii are schematic;
the band's thickness is fixed in lattice units. Panel (b) magnifies a
crossing orientation-$1$ stencil: the displayed numbers are its signed
coefficients, and the filled vertices carry the height correction $u$.
Here $S_i$ is the four-vertex offset set in orientation $i$.
For every orientation, the four coefficients have magnitude one, so
the tail-height bound gives the displayed four-term estimate. With
$R_0$ already fixed, choose $R$ so this error is smaller than the
original slack $(R+4)^{-6}$; see \eqref{acc:truncation-error}.}
\label{fig:replacement}
\end{figure}

\emph{Step 1: A cutoff with controlled relative differences.}
Define the smooth step function
\[
 \beta(t)=
 \begin{cases}e^{-1/t},&t>0,\\0,&t\le0,\end{cases}
 \qquad
 H(t)=\frac{\beta(t)}{\beta(t)+\beta(1-t)}.
\]
Its denominator is positive everywhere; $0\le H\le1$, with
$H=0$ on $(-\infty,0]$ and $H=1$ on $[1,\infty)$.
Put
\[
 \zeta(t)=H(t/\log2),\qquad
 \theta(t)=\int_0^t\zeta(u)\,du.
\]
Then $\theta=0$ on $(-\infty,0]$, and for $t\ge\log2$,
\[
 \theta(t)=t-c_0,\qquad
 c_0=\int_0^{\log2}(1-\zeta(u))\,du\in[0,\log2].
\]
Fix $p=10$. The logarithmic radial variable makes each derivative
produce a factor of $|x|^{-1}$ without losing the factor $\chi$.
For $R_0\ge16$, to be chosen below, define
\begin{equation}
 \chi(x)=
 \begin{cases}
 \exp\{-p\theta(\log(|x|/R_0))\},&x\ne0,\\
 1,&x=0.
 \end{cases}
 \label{acc:cutoff}
\end{equation}
This function is smooth, takes values in $(0,1]$, and equals one
on $B_{R_0}$. Its tail is exactly
\begin{equation}
 \chi(x)=e^{pc_0}(R_0/|x|)^p,
 \qquad |x|\ge2R_0.
 \label{acc:cutoff-tail}
\end{equation}
For $r>R_0$, differentiating the radial profile gives
\[
 \frac{\chi'(r)}{\chi(r)}=-\frac{p\zeta}{r},\qquad
 \frac{\chi''(r)}{\chi(r)}
       =\frac{p^2\zeta^2+p\zeta-p\zeta'}{r^2},
\]
where $\zeta$ and $\zeta'$ are evaluated at $\log(r/R_0)$.
Thus
\begin{equation}
 |\nabla\chi(x)|\le C_p\frac{\chi(x)}{|x|},\qquad
 \|\nabla^2\chi(x)\|\le C_p\frac{\chi(x)}{|x|^2}
 \quad (|x|>R_0),
 \label{acc:cutoff-derivatives}
\end{equation}
and the derivatives vanish in the constant region.

Sample $\chi$ on the lattice. Each stencil has diameter less than
three, and each of its offsets from its base point has norm less
than three. If a stencil based at $x$ is not wholly contained in
$B_{R_0}$, then $|x|\ge R_0-3$. Along the segments joining its
vertices to $x$, the radius is comparable to $|x|$. The logarithmic
derivative bound in \eqref{acc:cutoff-derivatives} also makes the
cutoff values comparable to $\chi(x)$. The mean value theorem,
Taylor's formula, and the cancellation of the affine terms in each
stencil therefore give
\begin{equation}
 |\chi(x+v)-\chi(x)|\le C_p\frac{\chi(x)}{|x|},\qquad
 |\Delta_i\chi(x)|\le C_p\frac{\chi(x)}{|x|^2}.
 \label{acc:cutoff-differences}
\end{equation}
These estimates include stencils crossing the inner interface.
Smoothness and constancy on the inner side ensure that there is
no interface term. Fix one constant $C_p$ large enough for the cutoff
estimates above and the product and truncation estimates below. Their
constants depend only on the fixed profile, $p$, and the three stencils,
independently of $R_0$, $g$, $b$, and $\eps$.

\emph{Step 2: Admissibility of the interpolation.}
Choose $\eps>0$ so that
$C_p\eps\le\tfrac12\min_i b_i$, with $C_p$ including the
commutator constant in the next estimate. By
\eqref{acc:asymptotics}, choose $R_0\ge16$ large enough that
$C\subset B_{R_0}$ and, whenever $|x|\ge R_0/2$,
\begin{equation}
 |w(x)|\le\eps|x|^2,\qquad
 |w(x+v)-w(x)|\le\eps|x|
 \label{acc:small-remainder}
\end{equation}
for every nonzero stencil offset $v$.
Here $S_i$ is the set of the four stencil offsets and
$c_{i,v}\in\{-1,1\}$ are the coefficients of $\Delta_i$, so
\[
 \Delta_i u(x)=\sum_{v\in S_i}c_{i,v}u(x+v),\qquad
 \sum_vc_{i,v}=0,\qquad \sum_vc_{i,v}v=0.
\]
Direct expansion yields the exact discrete product identity
\begin{equation}
\begin{split}
 \Delta_i(\chi w)(x)-\chi(x)\Delta_iw(x)
 ={}&w(x)\Delta_i\chi(x)\\
 &+\sum_{v\in S_i}c_{i,v}
       [\chi(x+v)-\chi(x)][w(x+v)-w(x)].
\end{split}
\label{acc:commutator}
\end{equation}
On every stencil not wholly in the constant region, its base point
satisfies $|x|\ge R_0-3\ge R_0/2$, so
\eqref{acc:small-remainder} applies. The first term on the right of
\eqref{acc:commutator} has size at most
$(\eps|x|^2)(C_p\chi(x)/|x|^2)$. Each term in the sum has size at
most $(C_p\chi(x)/|x|)(\eps|x|)$. Thus the whole error is bounded
by $C_p\eps\chi(x)$. On a stencil in the constant region,
$\chi=1$ at every vertex and the commutator vanishes.

Set $\widetilde g=g-\chi w$. On a stencil of the first kind,
\begin{align*}
 \Delta_i\widetilde g(x)
 &\le(1-\chi(x))\Delta_i g(x)+\chi(x)(s_i-b_i)
                         +C_p\eps\chi(x)\\
 &\le s_i-\tfrac12b_i\chi(x).
\end{align*}
On a stencil in the constant region, $\widetilde g=q$ at all
vertices and its slack is $b_i$. Thus $\widetilde g$ is admissible
and equals $q$ on $C$. At this point the perturbation $-\chi w$
need not have finite support; the next step supplies that requirement.
The comparison has used only that the remainder
and its first differences become small relative to $|x|^2$ and $|x|$
after $R_0$ is chosen; no rate of convergence is needed.

\emph{Step 3: Truncating the tail to obtain finite support.}
For an integer $R>4R_0$, now put
\begin{equation}
 g_R(z)=g(z)-\1_{B_R}(z)\chi(z)w(z).
 \label{acc:finite-truncation}
\end{equation}
Stencils contained in $B_R$ retain the preceding validity, and
stencils disjoint from $B_R$ are unchanged from $g$. Every vertex
of a crossing stencil lies between radii $R-4$ and $R+4$.
At each such vertex, the removed tail has size at most
$C_p\eps R_0^pR^{2-p}$: the cutoff contributes $O(R_0^pR^{-p})$
and $w$ contributes at most $O(\eps R^2)$. Since the absolute
stencil coefficients sum to four, this gives
\begin{equation}
 |\Delta_i(g_R-g)(z)|
 \le C_p\eps R_0^p R^{2-p}
 =C_p\eps R_0^{10}R^{-8}
 \label{acc:truncation-error}
\end{equation}
on every crossing stencil. Its vertices lie in
$[-M,M]^2$, with the integer $M=R+4$, so its original slack is
at least $M^{-6}$ for all sufficiently large $R$.
The ratio of the bound in \eqref{acc:truncation-error} to this
slack tends to zero: it is $O(R^{8-p})$, and $p=10>8$.
Choose an integer $R>4R_0$ such that $R+4$ exceeds the threshold in
\eqref{acc:slack-lower-bound} and
\[
 C_p\eps R_0^{10}R^{-8}<(R+4)^{-6}.
\]
This is possible because $R_0$ has already been fixed. On every
crossing stencil, we now have
\[
 s_i-\Delta_i g_R(z)
 \ge s_i-\Delta_i g(z)-|\Delta_i(g_R-g)(z)|>0.
\]
The choices are made in the order $p$, $\eps$, $R_0$, and finally
$R$. In particular, the factor $R_0^{10}$ is a fixed constant when
$R$ is sent to infinity. The following cases account for every
stencil:
\begin{center}
\small
\renewcommand{\arraystretch}{1.12}
\begin{tabular}{@{}p{.31\linewidth}p{.61\linewidth}@{}}
\toprule
Location of the stencil & Reason the constraint remains valid\\
\midrule
Wholly in $B_{R_0}$ & The configuration is exactly $q$, with slack $b_i$.\\
Wholly in $B_R$, outside the first case & The product error is at most
$C_p\eps\chi$, leaving slack at least $b_i\chi/2$.\\
Crossing $\partial B_R$ & The truncation error is smaller than
$(R+4)^{-6}$, the available original slack.\\
Disjoint from $B_R$ & The configuration is unchanged from $g$.\\
\bottomrule
\end{tabular}
\end{center}
Thus $g_R$ is admissible everywhere. The choice $g_C=g_R$ satisfies
$\supp(g_C-g)\subset B_R\cap\Z^2$ and still equals $q$ on $C$,
as required.
\end{proof}

The exponent choices have a simple general form. If the original slack
bound is $M^{-\gamma}$, the crossing error is $O(R^{2-p})$ after
$R_0$ has been fixed. Its ratio to the available slack is
$O(R^{\gamma+2-p})$, so any fixed $p>\gamma+2$ suffices.
The proof uses $\gamma=6$ and $p=10$.

\subsection{A finitely supported perturbation for one rhombus}

Once a region agrees with $q$, a perturbation $r$ is admissible there
provided that $\Delta_jr\le b_j$ for all three orientations. These
are one-sided bounds: a negative rhombus difference increases the
available slack and causes no obstruction. To obtain equality in
one orientation, we put the height $-b_i/2$ along
the shared edge of the target rhombus and extend it along a lattice
line. The two negative coefficients of the target stencil then
contribute $b_i/2+b_i/2=b_i$. A long, slowly varying taper gives this
perturbation finite support while keeping its other two rhombus
differences small. Figure~\ref{fig:compact-witness} shows the
construction for orientation $0$.

\begin{lemma}[Finitely supported witnesses for each orientation]
\label{acc:witness}
For every $b\in(0,\infty)^3$ and every specified rhombus $(i,z_*)$,
there is a finitely supported $r:\Z^2\to\R$ such that
\[
 \Delta_jr(z)\le b_j\quad\text{for every }j,z,
 \qquad \Delta_ir(z_*)=b_i.
\]
\end{lemma}

\begin{proof}
Using the smooth step $H$ from the preceding proof, put
\[
 \eta(t)=1-H((t^2-1)/3),\qquad M_\eta=\|\eta'\|_\infty.
\]
Then $0\le\eta\le1$, $\eta=1$ on $[-1,1]$, and $\eta=0$
outside $[-2,2]$. For $L\ge2$, write
\[
 A_y=\eta(y/L),\qquad d_k=\1_{\{k=0\}}.
\]
In particular,
\begin{equation}
 A_0=A_1=1,\qquad 0\le A_y\le1,
 \qquad |A_{y+1}-A_y|\le M_\eta/L.
 \label{acc:stripe-cutoff}
\end{equation}

\emph{Orientation $0$: a vertical stripe.}
Let $c=b_0/2$ and
$r_0(x,y)=-c d_x A_y$. Direct substitution gives
\begin{equation}
 \Delta_0r_0(x,y)=
 \begin{cases}
 c(A_y+A_{y+1}),&x=-1,\\
 -cA_y,&x=0,\\
 -cA_{y+1},&x=-2,\\
 0,&\text{otherwise},
 \end{cases}.
 \label{acc:stripe-zero}
\end{equation}
The other two orientations give
\begin{align}
 \Delta_1r_0(x,y)
   &=c(d_x-d_{x+1})(A_y-A_{y+1}),\notag\\
 \Delta_2r_0(x,y)
   &=-c d_x(A_y-A_{y+1})
          +c d_{x+1}(A_{y+1}-A_{y+2}).
 \label{acc:stripe-zero-cross}
\end{align}
The only positive case in \eqref{acc:stripe-zero} is $x=-1$, where
$A_y+A_{y+1}\le2$ gives the required bound $b_0$. At the target
base point $(-1,0)$, the two vertices on $x=0$ have height $-c$
and the other two vertices have height zero. Hence
\[
 \Delta_0r_0(-1,0)=-r_0(0,0)-r_0(0,1)=2c=b_0.
\]
The cross-orientation formulas \eqref{acc:stripe-zero-cross}
contain only first differences of $A$. By
\eqref{acc:stripe-cutoff}, both have absolute value at most
$2cM_\eta/L=b_0M_\eta/L$. The choice
\[
 L\ge\max\{2,\ b_0M_\eta/\min(b_1,b_2)\}
\]
therefore suffices. The support is contained in the finite segment
$\{(0,y):|y|\le2L\}$. Increasing $L$ changes only the taper:
the central values remain $-c$, so the target equality remains exact
while the cross-orientation errors tend to zero.

\begin{figure}[htbp]
\centering
\begin{tikzpicture}[every node/.style={font=\small}]
\begin{scope}
\node at (0,2.02) {The equality rhombus};
\fill[inkblue!6] (-1,0)--(0,0)--(1,1)--(0,1)--cycle;
\draw[softgray,line width=.5pt] (-1,0)--(0,0)--(1,1)--(0,1)--cycle;
\draw[inkblue,densely dashed,line width=.8pt] (0,-.6)--(0,1.62);
\draw[inkblue,line width=1.3pt] (0,0)--(0,1);
\draw[fill=white,line width=.5pt] (-1,0) circle (1.6pt);
\draw[fill=white,line width=.5pt] (1,1) circle (1.6pt);
\fill[inkblue] (0,0) circle (2pt);
\fill[inkblue] (0,1) circle (2pt);
\node[below left] at (-1,0) {$0$};
\node[above right] at (1,1) {$0$};
\node[below right,text=inkblue] at (0,0) {$-c$};
\node[above left,text=inkblue] at (0,1) {$-c$};
\node[align=center] at (0,-1.02)
 {$c=b_0/2$\\$\Delta_0r_0(-1,0)=2c=b_0$};
\end{scope}
\begin{scope}[shift={(6.5,0)}]
\node at (0,2.02) {The taper along the stripe};
\draw[softgray,-stealth] (-2.5,0)--(2.6,0) node[right] {$t$};
\draw[softgray,-stealth] (-2.4,-.12)--(-2.4,1.65);
\node[left] at (-2.4,1.55) {$\eta(t)$};
\draw[softgray,densely dotted] (-2.4,1.2)--(-1,1.2);
\node[left] at (-2.4,1.2) {$1$};
\foreach \x/\lab in {-2/{-2},-1/{-1},0/{0},1/{1},2/{2}}{
 \draw[softgray] (\x,-.05)--(\x,.05);
 \node[below] at (\x,-.05) {$\lab$};
}
\draw[inkblue,line width=1.2pt]
 (-2.2,0)--(-2,0)
 .. controls (-1.65,0) and (-1.4,1.2) .. (-1,1.2)
 --(1,1.2)
 .. controls (1.4,1.2) and (1.65,0) .. (2,0)
 --(2.2,0);
\node[align=center] at (0,-1.02)
 {$A_y=\eta(y/L)$\\$|A_{y+1}-A_y|\le M_\eta/L$};
\end{scope}
\end{tikzpicture}
\caption{The finitely supported witness in Lemma~\ref{acc:witness}.
On the left,
the labels are perturbation heights at the four vertices of the
orientation-$0$ rhombus based at $(-1,0)$. Its two blue vertices lie
in the constant part of the stripe $x=0$, so the rhombus difference
is exactly $b_0$. The dashed line indicates the continuation of the
stripe beyond the displayed stencil. On the right, the taper is drawn
schematically: it equals one on $[-1,1]$ and zero outside $[-2,2]$.
Increasing $L$ preserves the equality near the center and reduces the
cross-orientation differences to $O(L^{-1})$.}
\label{fig:compact-witness}
\end{figure}

\emph{Orientation $1$: a diagonal stripe.}
Let $c=b_1/2$, $k=x-y$, and $r_1(x,y)=-c d_k A_y$.
In the coordinates $(k,y)$, translation by $e_1$, $e_2$, and
$e_{12}$ sends a point respectively to
$(k+1,y)$, $(k-1,y+1)$, and $(k,y+1)$. Substitution in the
stencils therefore gives
\begin{align}
 \Delta_1r_1(x,y)
   &=c d_k(A_y+A_{y+1})-c d_{k+1}A_y-c d_{k-1}A_{y+1},\notag\\
 \Delta_0r_1(x,y)
   &=c(d_{k+1}-d_k)(A_y-A_{y+1}),\notag\\
 \Delta_2r_1(x,y)
   &=-c d_k(A_y-A_{y+1})
          +c d_{k-1}(A_{y+1}-A_{y+2}).
 \label{acc:stripe-one}
\end{align}
The first expression is positive only at $k=0$, where it is at
most $2c=b_1$; equality holds at $(0,0)$ because $A_0=A_1=1$.
As in the vertical case, the other two expressions contain only
first differences of $A$, so their absolute values are at most
$b_1M_\eta/L$. Choose
\[
 L\ge\max\{2,\ b_1M_\eta/\min(b_0,b_2)\}.
\]
This witness has support in $\{(y,y):|y|\le2L\}$.

\emph{Orientation $2$: a horizontal stripe.}
Interchange the coordinates in the
orientation-$0$ construction and replace $b_0$ by $b_2$:
\[
 r_2(x,y)=-\frac{b_2}{2}d_y\eta(x/L),\qquad
 L\ge\max\{2,\ b_2M_\eta/\min(b_0,b_1)\}.
\]
Coordinate interchange exchanges $\Delta_0$ and $\Delta_2$ and
preserves $\Delta_1$. Thus \eqref{acc:stripe-zero} and
\eqref{acc:stripe-zero-cross}, with $x,y$ interchanged, give
$\Delta_2r_2\le b_2$, equality at $(0,-1)$, and absolute
cross-orientation bounds $b_2M_\eta/L$. Its support lies in
$\{(x,0):|x|\le2L\}$.

\emph{Placing the witness.}
Finally translate the appropriate prototype so that its equality
rhombus is the prescribed $(i,z_*)$. Translation commutes with
all three difference operators. Positivity of the other two
coordinates of $b$ ensures that the required $L$ is finite in
each case.
\end{proof}

\subsection{Combining the replacement and the perturbation}

First construct the finitely supported witness $r$, choosing its taper
length from the fixed vector $b$. Then make the background equal to
$q$ on \emph{every vertex of every stencil affected by $r$}, choosing
the replacement radii after this finite set has been specified.
Finally add $r$. The set includes the vertices just outside
$\supp r$, so every affected rhombus difference is computed exactly
from $q+r$.

\begin{proposition}[Local facet accessibility]
\label{acc:accessibility}
Under \eqref{acc:asymptotics} and \eqref{acc:slack-lower-bound},
every rhombus constraint can be saturated by a finite admissible
perturbation. More precisely, for each $i,z$ there exists
$u\in\cC_s(g)$ with $\Delta_i(g+u)(z)=s_i$. Consequently
\begin{equation}
 \max_{u\in\cC_s(g)}\Delta_i u(z)
       =s_i-\Delta_i g(z).
 \label{acc:support}
\end{equation}
\end{proposition}

\begin{proof}
Fix the target rhombus $(i,z)$. Apply Lemma~\ref{acc:witness}
with the vector $b$ from \eqref{acc:asymptotics}, and call the
resulting witness $r$. Let $C$ be the union of the vertices of
all stencils that meet $\supp r$. Each lattice site belongs to
only finitely many of the fixed four-vertex stencils, so $C$ is finite.
Indeed, each vertex in $C$ lies less than three lattice units from
some point of $\supp r$, since the stencil diameters are less than
three. By Lemma~\ref{acc:replacement}, there is an admissible $g_C$
such that $g_C-g$ has finite support and $g_C=q$ on $C$.

Set $\widehat g=g_C+r$. For every stencil meeting $\supp r$,
all of its vertices belong to $C$, and therefore
\[
 \Delta_j\widehat g(z')
 =\Delta_jq(z')+\Delta_jr(z')
 \le (s_j-b_j)+b_j=s_j.
\]
All other stencils are disjoint from $\supp r$, so they are unchanged
from the admissible configuration $g_C$. This accounts for every
constraint, including those near the boundary of the witness support.
The target stencil meets $\supp r$ because $\Delta_ir(z)=b_i>0$;
all of its vertices therefore lie in $C$, and
\[
 \Delta_i\widehat g(z)=(s_i-b_i)+b_i=s_i.
\]
Thus $u=\widehat g-g$ belongs to $\cC_s(g)$ and saturates the target
inequality. Its support is contained in the finite union
$\supp(g_C-g)\cup\supp r$. The cancellation of the auxiliary margin
$b_i$ can also be seen directly:
\[
 \Delta_i u(z)
 =\bigl[(s_i-b_i)-\Delta_i g(z)\bigr]+b_i
 =s_i-\Delta_i g(z).
\]
The replacement supplies the first bracket and the witness supplies
$b_i$, so the combined perturbation exhausts precisely the original
slack of $g$ at the target.
Admissibility gives $\Delta_i u(z)\le s_i-\Delta_i g(z)$ for
every $u\in\cC_s(g)$; the constructed perturbation attains this
bound and proves \eqref{acc:support}. 
\end{proof}

\begin{remark}
\label{acc:quantifiers}
For each fixed admissible configuration satisfying
\eqref{acc:asymptotics}--\eqref{acc:slack-lower-bound} and each
chosen rhombus, the construction gives a finitely supported
perturbation attaining \eqref{acc:support}. Its support may depend
on both the configuration and the rhombus, with no uniform bound
on its size. Thus the identity is pathwise and
does not require a measurable choice of perturbation. We will apply
it after establishing equality of the two sets of admissible
perturbations on one event of probability one.
\end{remark}

\section{Transport between periodic hive polytopes}
\label{ot:section}

We compare the uniform laws on two hive polytopes by quadratic optimal
transport and estimate its response to a fixed finite perturbation of
the heights. First, the divergence theorem bounds the expected traces
of the forward and inverse transport derivatives. Subtracting the
identity contribution $2d$ gives a nonnegative defect. Translation
invariance then distributes this expected trace among the height
coordinates. Finally, integration along a feasible segment gives the
finite-shift estimate used to pass to a joint local limit in
Section~\ref{lim:section}.

For a fixed finite perturbation $u$, write $h_n=\Pi_nu$ for its
projected torus direction. The eventual comparison concerns local
observables of $T_n(x+h_n)-T_n(x)-h_n$, where $T_n$ is the
source-to-target transport and both $x$ and $x+h_n$ must be admissible.
The perturbation is deterministic and fixed as $n$ grows. The local-limit
argument will use these estimates under the transport coupling, without
requiring convergence of the maps $T_n$ themselves.

Fix $s,t\in(0,\infty)^3$.  In this section they need not lie on an
affine segment of the limiting entropy.  Write
\[
 K_n=P_n(s),\qquad L_n=P_n(t),\qquad N=n^2,\qquad d=N-1.
\]
Each point $x\in H_n$ is a complete height configuration. The
quadratic transport cost between two such configurations is
\[
 \|x-y\|^2=\sum_{v\in\mathbb T_n}(x(v)-y(v))^2.
\]
Height-space volumes and inner products are inherited from $H_n$.
The transport derivatives $DT_n$ and their inverses act on the
$d$-dimensional space $H_n$, and their traces are taken on that space.
The gradients $\nabla F_n$ and
$\nabla f_n$ are taken with respect to the parameter in $(0,\infty)^3$.
Lemma~\ref{lem:variation} ensures that
$F_n$ and $f_n=F_n/N$ are continuously differentiable on the positive
orthant.  Define
\begin{equation}
 \mathcal D_n=(t-s)\cdot
       \bigl(\nabla f_n(s)-\nabla f_n(t)\bigr),
 \qquad
 M=\max_{0\le i\le2}\frac{t_i}{s_i},
 \qquad
 M'=\max_{0\le i\le2}\frac{s_i}{t_i}.
 \label{ot:defect}
\end{equation}
Concavity of $f_n$ gives $\mathcal D_n\ge0$. With this normalization
by the number of torus sites, the error for each fixed finite
perturbation and local observable will be bounded by
$\sqrt{\mathcal D_n}$ times a constant independent of $n$.
The normalization is important because the dimension of the height
space grows with $n$, while these perturbations and observables involve
fixed finite sets of sites.

\subsection{The transport maps and their boundary flux}

The forward and inverse maps are used together because both stretching
and contraction must be controlled. Observe that for a positive eigenvalue $\lambda$,
\[
 \lambda+\lambda^{-1}-2\ge0,
\]
with equality precisely at $\lambda=1$. This nonnegative expression is
the scalar form of the matrix defect below. Its two terms will come from
the two flux estimates.

We use the following standard consequence of quadratic optimal
transport and its interior regularity theory
\cite{Brenier1991,Caffarelli1992,DePhilippisFigalli2015}.

\Needspace{12\baselineskip}
\begin{theorem}[Interior quadratic transport]
\label{ot:standard-input}
Let $K,L$ be bounded convex bodies with nonempty interior in a
finite-dimensional Euclidean space.  There is a unique optimal coupling
of their uniform probability measures for the quadratic cost.  It is
induced by a map $T=\nabla\phi$, unique almost everywhere, where $\phi$
is convex.  The map $T$ has a smooth representative on $K^\circ$, and
the reverse optimal map $S$ has a smooth representative on $L^\circ$.
These representatives are mutually inverse diffeomorphisms of the
interiors.  For every $x\in K^\circ$,
\begin{equation}
 A(x):=DT(x)\succ0,\qquad
 \det A(x)=\frac{\vol L}{\vol K},\qquad
 DS(T(x))=A(x)^{-1}.
 \label{ot:jacobian}
\end{equation}
\end{theorem}

The interior smoothness assertion is the convex-target result in \cite[Theorem~1.1]{DePhilippisFigalli2015}; its transport
and Jacobian assertions are recalled in Theorem~2.2 and equation~(2.8)
of that paper.  The relevant densities here are constant and positive
on $K^\circ$ and $L^\circ$.  They are smooth and bounded above and below on those open sets.
Both bodies are convex, so the interior regularity theorem applies in
both directions; it requires no smoothness across the boundaries.

To obtain the stated inverse identities throughout the interiors,
argue as follows.  Convexity makes $DT$ symmetric and nonnegative definite.
Interior smoothness and the almost-everywhere Jacobian identity extend
that identity throughout $K^\circ$; its positive determinant then makes
$DT$ positive definite.  Continuity places $T(K^\circ)$ in $L$, and the
inverse function theorem makes its image locally open, hence contained
in $L^\circ$.  The same reasoning applies to $S$.  Reversing the optimal
coupling and using uniqueness gives the inverse identities almost
everywhere.  Their continuity extends them to the full interiors, and
differentiation gives the last identity in \eqref{ot:jacobian}.

The flux calculation uses only a common family of supporting normals.
We state it first in that form to separate the geometric estimate from
the lattice symmetry used in the next subsection.

\begin{proposition}[Transport between polytopes with common normals]
\label{ot:common-normal}
Let $\nu_1,\ldots,\nu_m$ be nonzero vectors in a $d$-dimensional
Euclidean space, $d\ge2$, with no two positive scalar multiples of one
another. Suppose
\[
 K(a)=\{x:\langle\nu_j,x\rangle\le a_j,\ 1\le j\le m\}
\]
is bounded for $a\in(0,\infty)^m$, and write
$\Phi(a)=\log\vol_d K(a)$. For $a,b\in(0,\infty)^m$, let $T$
transport the uniform law on $K(a)$ optimally to that on $K(b)$ for
the quadratic cost. If $X$ is uniform on $K(a)$ and $A=DT(X)$, then
\begin{align}
 \E\tr A&\le b\cdot\nabla\Phi(a),&
 \E\tr A^{-1}&\le a\cdot\nabla\Phi(b),
 \label{ot:general-flux}\\
 0\le\E\tr(A+A^{-1}-2\Id)
 &\le (b-a)\cdot\bigl(\nabla\Phi(a)-\nabla\Phi(b)\bigr).
 \label{ot:general-defect}
\end{align}
In particular, all displayed traces are integrable. The statement
also applies when several support parameters are constrained to be
equal, with the corresponding partial derivatives summed.
\end{proposition}

The forward bound pairs the target parameters with the geometry of
the source. In the unit normal direction $\nu_j/\|\nu_j\|$ of a
source facet, every point of the target has component at most
$b_j/\|\nu_j\|$. This bounds the outward flux per unit facet area.
The first-variation formula identifies the source facet area divided
by $\|\nu_j\|$ with a derivative of the source volume. Dividing
by that volume gives the logarithmic volume derivative in
$b\cdot\nabla\Phi(a)$. The proof justifies this geometric argument
on inner polytopes, without requiring boundary regularity of the map.

\begin{proof}
Positive support parameters put the origin in the interior. Lemma~
\ref{lem:variation} gives $C^1$ dependence of volume, including at
changes of combinatorial type, and scaling gives
$a\cdot\nabla\Phi(a)=d$.
For $0<\rho<1$, the body $\rho K(a)$ is compactly contained in
$K(a)^\circ$. Theorem~\ref{ot:standard-input} therefore permits the
ordinary divergence theorem there. On a facet with normal $\nu_j$,
the target constraint gives
\[
 \left\langle T(x),\frac{\nu_j}{\|\nu_j\|}\right\rangle
 \le \frac{b_j}{\|\nu_j\|}.
\]
Writing $G_j(a)=K(a)\cap\{\langle\nu_j,x\rangle=a_j\}$ and
counting each facet once, we obtain
\[
 \int_{\rho K(a)}\tr DT(x)\,dx
 \le \rho^{d-1}\sum_j
     \frac{b_j\vol_{d-1}G_j(a)}{\|\nu_j\|}
 =\rho^{d-1}b\cdot\nabla\vol_d K(a).
\]
Faces of smaller dimension contribute zero. Since $DT$ is positive
definite, monotone convergence as $\rho\uparrow1$ proves the forward
bound and its integrability after division by $\vol_d K(a)$.

Apply the same argument to the reverse map $S$ on $K(b)$. The
pushforward identity and $DS(T(x))=DT(x)^{-1}$ give
\[
 \frac{1}{\vol_d K(a)}\int_{K(a)}\tr DT(x)^{-1}\,dx
 =\frac{1}{\vol_d K(b)}\int_{K(b)}\tr DS(y)\,dy.
\]
This identifies the expectation of the inverse derivative under the
source law with the expectation of the reverse derivative under the
target law, with no additional volume factor. For every
positive definite $A$, the matrix $A+A^{-1}-2\Id$ is positive
semidefinite. Adding the flux bounds and using the two Euler
identities now gives
\[
 b\cdot\nabla\Phi(a)+a\cdot\nabla\Phi(b)-2d
 =(b-a)\cdot\bigl(\nabla\Phi(a)-\nabla\Phi(b)\bigr).
\]
Finally, restricting the independent support parameters to groups
of equal values gives the last assertion by the chain rule.
\end{proof}

Apply Theorem~\ref{ot:standard-input} to $K_n,L_n$ in $H_n$. Denote
the forward and reverse maps by $T_n,S_n$, respectively, and put
\[
 X_n\sim\operatorname{Unif}(K_n),\qquad
 Y_n=T_n(X_n),\qquad A_n(x)=DT_n(x).
\]
Thus $(X_n,Y_n)$ is the optimal coupling of the two uniform laws.
Expectations involving $A_n(X_n)$ are taken under the source law.
We assign arbitrary values to the maps on their boundaries. When a
shifted map appears with a feasibility indicator, the integrand is
defined to be zero outside that event. For each deterministic shift
$h_n$, the set $\partial K_n\cup(\partial K_n-h_n)$ has zero volume,
so these boundary values do not affect the expectation. We use the same
convention for $S_n$ under the uniform target law.

\begin{corollary}[Forward and inverse flux for hive polytopes]
\label{ot:flux}
The following expectations are finite and satisfy
\begin{equation}
 \E\tr A_n(X_n)\le t\cdot\nabla F_n(s),\qquad
 \E\tr A_n(X_n)^{-1}\le s\cdot\nabla F_n(t).
 \label{ot:flux-bounds}
\end{equation}
Consequently, with $B_n=A_n+A_n^{-1}-2\Id_{H_n}$, we have
$B_n\succeq0$ and
\begin{align}
 \frac1N\E\tr B_n(X_n)&\le\mathcal D_n,
       \label{ot:trace-defect}\\
 \frac1N\E\tr A_n(X_n)&\le\frac dN M,
 &\frac1N\E\tr A_n(X_n)^{-1}&\le\frac dN M'.
       \label{ot:trace-bounds}
\end{align}
\end{corollary}

\begin{proof}
The normals $\nu_{i,z}$ have norm $2$ and have no positive
proportional duplicates, as checked after Lemma~\ref{lem:variation}.
Group their support parameters by orientation and apply
Proposition~\ref{ot:common-normal}. Its first bound uses
$\partial_iV_n=\frac12\sum_z\vol_{d-1}F_{i,z}$, with the factor
$1/2$ coming from the norm of the normals as in
\eqref{eq:facet-variation}. This gives the two flux bounds.

To see how they give the normalized defect, use the two Euler identities
$s\cdot\nabla F_n(s)=d$ and $t\cdot\nabla F_n(t)=d$. Adding the flux
bounds and subtracting the trace of $2\Id_{H_n}$ gives
\begin{align*}
 0\le\E\tr B_n(X_n)
 &\le t\cdot\nabla F_n(s)+s\cdot\nabla F_n(t)-2d\\
 &=(t-s)\cdot\bigl(\nabla F_n(s)-\nabla F_n(t)\bigr)
   =N\mathcal D_n.
\end{align*}
The cancellation uses the dimension $d=N-1$, whereas the normalization
of $f_n$ and $\mathcal D_n$ uses the number of sites $N$.
Dividing by $N$ proves \eqref{ot:trace-defect}.
Finally, $\partial_iF_n\ge0$ and $t_i\le Ms_i$ imply
\[
 t\cdot\nabla F_n(s)\le M s\cdot\nabla F_n(s)=Md.
\]
Interchanging $s,t$ gives the other trace bound.
\end{proof}

\subsection{From global traces to fixed local derivatives}

Translation invariance gives the same expected diagonal contribution
at every site. We use this symmetry to bound the expected response of
each fixed pair of height coordinates, and hence of every fixed finite
observable. The argument requires no independence of the heights. It
controls these matrix entries in expectation; a small trace divided by
$N$ alone would not bound the operator norm in the growing height space.

For $z\in\mathbb T_n$, let $U_z$ be the orthogonal permutation of
height coordinates induced by lattice translation.  It preserves
$H_n$, both polytopes, and both uniform probability measures.  The map
$U_z^{-1}T_nU_z$ therefore has the same transport cost and the same
source and target laws as $T_n$.  Uniqueness and interior smoothness
give, everywhere on $K_n^\circ$,
\begin{equation}
 T_n(U_zx)=U_zT_n(x),\qquad
 A_n(U_zx)=U_zA_n(x)U_z^{-1},\qquad
 B_n(U_zx)=U_zB_n(x)U_z^{-1}.
 \label{ot:equivariance}
\end{equation}
The inverse maps satisfy the same identities.

For a torus site $v$, let $e_v$ be its coordinate vector and set
$p_v=\Pi_ne_v=e_v-N^{-1}\1$. This is the mean-zero change obtained
by increasing the height at $v$ by one and then subtracting the
resulting mean from every site. These vectors form the exact frame
\begin{equation}
 \sum_v p_v\otimes p_v=\Id_{H_n}.
 \label{ot:frame}
\end{equation}
There are $N$ frame vectors in the $d=N-1$ dimensional space, and
each satisfies $\|p_v\|^2=d/N$.
Indeed, for $x\in H_n$, the left side applied to $x$ is
$\sum_vp_vx(v)=x$.  It follows that
$\sum_v\langle p_v,Cp_v\rangle=\tr C$ for every operator $C$ on
$H_n$. Torus translations act transitively on the $N$ sites. By
\eqref{ot:equivariance} and translation invariance of the source law, the
expected summands are therefore equal for $C=A_n$ and $C=B_n$.
Consequently,
\begin{equation}
 \E\langle p_v,A_n(X_n)p_v\rangle
    =\frac1N\E\tr A_n(X_n),\qquad
 \E\langle p_v,B_n(X_n)p_v\rangle
    =\frac1N\E\tr B_n(X_n).
 \label{ot:diagonals}
\end{equation}
The factor $1/N$ comes from averaging over the $N$ sites, with the
redundancy of the frame accounted for by \eqref{ot:frame}.

\begin{lemma}[Local derivative estimate]
\label{ot:local-derivative}
Let $u:\Z^2\to\R$ have finite support, and let
$\ell(x)=\sum_v c_vx(v)$ be a finite linear form with
$\sum_vc_v=0$.  Embed these fixed supports in the torus for all
sufficiently large $n$, and put $h_n=\Pi_nu$.  Then
\begin{equation}
 \E\left|\ell\bigl((A_n(X_n)-\Id)h_n\bigr)\right|
 \le \lVert c\rVert_1\lVert u\rVert_1
       \sqrt{M\mathcal D_n}.
 \label{ot:local-estimate}
\end{equation}
For the inverse map and the uniform target law, the same estimate holds
with $M'$ in place of $M$.
\end{lemma}

Here $\lVert c\rVert_1=\sum_v|c_v|$ and
$\lVert u\rVert_1=\sum_v|u(v)|$. The projection makes $h_n$ a
permitted direction in $H_n$. The condition $\sum_vc_v=0$ makes the
observable insensitive to the constant correction in this projection.

\begin{proof}
For any symmetric positive definite matrix $A$, put
$B=A+A^{-1}-2\Id=(A-\Id)A^{-1}(A-\Id)$.  Euclidean
Cauchy--Schwarz gives
\begin{equation}
 |\langle a,(A-\Id)b\rangle|
 \le\langle a,Ba\rangle^{1/2}
       \langle b,Ab\rangle^{1/2}.
 \label{ot:matrix-cs}
\end{equation}
This follows by taking the inner product of
$A^{-1/2}(A-\Id)a$ with $A^{1/2}b$. The first factor contains the
small defect $B$, while the second is controlled by the forward trace
bound. Apply
\eqref{ot:matrix-cs} with $a=p_v,b=p_w$, and then apply
Cauchy--Schwarz to expectation.  Equations
\eqref{ot:trace-defect}--\eqref{ot:diagonals} yield
\begin{equation}
 \E\left|\langle p_v,(A_n(X_n)-\Id)p_w\rangle\right|
 \le\sqrt{\frac dN M\mathcal D_n}
 \le\sqrt{M\mathcal D_n}
 \label{ot:entries}
\end{equation}
for every pair of torus sites. Since
$h_n=\sum_wu(w)p_w$ and
$\ell(z)=\langle\sum_vc_vp_v,z\rangle$ for $z\in H_n$,
\[
 \ell\bigl((A_n-\Id)h_n\bigr)
 =\sum_{v,w}c_vu(w)
       \langle p_v,(A_n-\Id)p_w\rangle.
\]
Taking absolute values, applying \eqref{ot:entries}, and summing the
finitely many coefficients proves \eqref{ot:local-estimate}.
In particular, this applies to every
fixed rhombus functional, whose coefficient $\ell^1$ norm is $4$.

For the inverse map, its derivative at $Y_n$ is $A_n(X_n)^{-1}$,
and its trace defect is $B_n(X_n)$.  The same proof, using the second
estimate in \eqref{ot:trace-bounds}, gives the assertion with $M'$.
\end{proof}

\subsection{Integrating a deterministic finite perturbation}

The derivative estimate controls an infinitesimal response. To compare
the constraints before and after a fixed perturbation, we integrate that
response along the segment from $x$ to $x+h_n$. Both endpoints must be
feasible. Convexity then keeps the whole segment in the source polytope
and also controls the domains that appear after a change of variables;
see Figure~\ref{fig:feasible-shift}.

\begin{figure}[htbp]
\centering
\begin{tikzpicture}[scale=1.05,every node/.style={font=\small}]
\begin{scope}
\begin{scope}
\clip (.6,0) circle (1.55);
\fill[inkblue!18] (-.6,0) circle (1.55);
\end{scope}
\draw[softgray,line width=.7pt] (.6,0) circle (1.55);
\draw[softgray,dashed,line width=.7pt] (-.6,0) circle (1.55);
\node at (.95,1.78) {$K$};
\node at (-1.3,1.78) {$K-h$};
\node[inkblue] at (0,0) {$E$};
\node at (0,-1.95) {Feasible starting points};
\end{scope}
\begin{scope}[shift={(5.4,0)}]
\begin{scope}
\clip (1.2,0) circle (1.55);
\fill[inkblue!18] (0,0) circle (1.55);
\draw[inkblue,dashed,line width=.6pt] (0,0) circle (1.55);
\end{scope}
\begin{scope}
\clip (0,0) circle (1.55);
\draw[inkblue,dashed,line width=.6pt] (1.2,0) circle (1.55);
\end{scope}
\draw[softgray,line width=.7pt] (.6,0) circle (1.55);
\node at (.6,1.78) {$K$};
\node[inkblue] at (.6,.65) {$E+\theta h$};
\draw[inkblue,line width=.8pt,-stealth] (-.25,-.45)--(.95,-.45);
\foreach \x in {-.25,.35,.95}{\fill[inkblue] (\x,-.45) circle (1.5pt);}
\node[below,fill=white,inner sep=1pt] at (-.25,-.52) {$x$};
\node[above] at (.35,-.33) {$x+\theta h$};
\node[below,fill=white,inner sep=1pt] at (.95,-.52) {$x+h$};
\node at (.6,-1.95) {Shifted domain, $\theta=\tfrac12$};
\end{scope}
\end{tikzpicture}
\caption{The geometry of the finite-shift estimate, illustrated in two
dimensions. The shaded set on the left is $E=K\cap(K-h)$: it consists
of starting points for which both $x$ and $x+h$ are feasible. For every
$0\le\theta\le1$, convexity gives $E+\theta h\subset K$, as shown on
the right for $\theta=1/2$. This containment permits the shifted integral
to be bounded by an integral over $K$. The actual domains are convex
polytopes in $H_n$.}
\label{fig:feasible-shift}
\end{figure}

\Needspace{14\baselineskip}
\begin{lemma}[Finite-shift estimate]
\label{ot:finite-shift}
With $u,\ell,h_n$ as in Lemma~\ref{ot:local-derivative}, define
\[
 E_n(u)=\{x\in K_n:x+h_n\in K_n\}.
\]
Then
\begin{align}
 &\E\left[\1_{E_n(u)}(X_n)
   \left|\ell\bigl(T_n(X_n+h_n)-T_n(X_n)-h_n\bigr)\right|\right]
       \nonumber\\
 &\hspace{2em}\le
   \E\left|\ell\bigl((A_n(X_n)-\Id)h_n\bigr)\right|
   \le\lVert c\rVert_1\lVert u\rVert_1\sqrt{M\mathcal D_n}.
 \label{ot:finite-shift-bound}
\end{align}
The reverse estimate holds for $S_n$ and the uniform law on $L_n$,
with $M'$ replacing $M$.
\end{lemma}

The error compares transporting after the perturbation with perturbing
after transport: the two configurations are $T_n(X_n+h_n)$ and
$Y_n+h_n$, where $Y_n=T_n(X_n)$. For a feasible source perturbation,
the transported configuration is target-feasible almost surely.
Consequently, the absolute value of a rhombus functional applied to
their difference bounds the corresponding constraint violation of
$Y_n+h_n$. This is how the estimate
will transfer admissibility in Section~\ref{lim:section}.

The left side of \eqref{ot:finite-shift-bound} is an expectation under
the uniform source law, with the error set to zero when the shift is
infeasible. There is no conditioning on feasibility, so the estimate
requires no lower bound on $\PP(X_n\in E_n(u))$ and introduces no
reciprocal of this probability.

\begin{proof}
Write $K=K_n$ and $h=h_n$, and introduce the scalar observable
$\psi(x)=\ell(T_n(x)-x)$. The feasible starting set is
$E_n(u)=K\cap(K-h)$.
The set $\partial K\cup(\partial K-h)$ has zero volume.  Apart from
this null set, $x\in E_n(u)$ implies that both $x$ and $x+h$ lie in
$K^\circ$.  Their closed segment is a compact subset of $K^\circ$,
by convexity.  The fundamental theorem of calculus therefore gives
\[
 |\psi(x+h)-\psi(x)|
 \le\int_0^1
       \left|\ell\bigl((DT_n(x+\theta h)-\Id)h\bigr)\right|
       \,d\theta.
\]
In particular, any assigned boundary values of $T_n$ have no effect
on the expectation.  All integrands are nonnegative, so Tonelli's
theorem applies.  Convexity also gives
$E_n(u)+\theta h\subset K$ for $0\le\theta\le1$.  Translation
preserves Lebesgue measure on $H_n$, because $h\in H_n$.  Hence
\begin{align*}
 \frac1{V_n(s)}\int_{E_n(u)}|\psi(x+h)-\psi(x)|\,dx
 &\le\int_0^1\frac1{V_n(s)}
       \int_{E_n(u)+\theta h}
       \left|\ell\bigl((DT_n(z)-\Id)h\bigr)\right|\,dz\,d\theta\\
 &\le\frac1{V_n(s)}\int_K
       \left|\ell\bigl((DT_n(z)-\Id)h\bigr)\right|\,dz.
\end{align*}
Here $z=x+\theta h$ is a translation, so $dz=dx$.
The containment $E_n(u)+\theta h\subset K$ then allows each shifted
integration domain to be enlarged to $K$, since the integrand is
nonnegative. The last integral is the expected derivative error under
the uniform source law. It is finite by
Lemma~\ref{ot:local-derivative} and gives
\eqref{ot:finite-shift-bound}. Applying the same argument to $S_n$
under the uniform target law proves the reverse estimate.
\end{proof}

The support and values of $u$ are fixed while $n$ tends to infinity.
Thus $\lVert u\rVert_1$ is a fixed constant, and
$\mathcal D_n\to0$ will make the expected error vanish for this
perturbation. Subtracting the mean causes no change in feasibility:
$\Delta_i h_n(z)=\Delta_i u(z)$ for every fixed stencil and all
sufficiently large $n$. The next section applies this estimate to a countable family of fixed
perturbations, then extends the conclusion on one event of probability
one to all perturbations of finite support.

\section{Passage to the limit and strict convexity}
\label{lim:section}

Assume that $f=-\sigma$ has a nontrivial affine segment. We apply the
estimates of Section~\ref{ot:section} with two fixed parameters $s,t$
in its relative interior. First we transfer each deterministic rational
perturbation to the joint local limit. Countability and approximation
then give the transfer of all real perturbations of finite support on
one event of probability one. On that event, accessibility will
identify the parameters and give a contradiction.

\subsection{An affine segment gives a vanishing defect}

Concavity bounds a directional derivative between the two neighboring
secant slopes. If the limiting function is affine on the segment, those
secant slopes have the same limit. This observation supplies exactly the
directional information needed in \eqref{ot:defect}.

\begin{lemma}[Directional slopes on an affine segment]
\label{lim:slopes}
Suppose $f$ is affine on a nontrivial segment in $(0,\infty)^3$.
Choose distinct points $s,t$ in the relative interior of that segment.
Then the quantities in \eqref{ot:defect} satisfy
$\mathcal D_n\longrightarrow0$.
\end{lemma}

\begin{proof}
Put $\delta=t-s$ and $c=f(t)-f(s)$.  Choose $h>0$ sufficiently small
that $s\pm h\delta$ and $t\pm h\delta$ all belong to the original
segment.  For $a=s$ or $a=t$, concavity and differentiability of $f_n$
give
\[
 \frac{f_n(a+h\delta)-f_n(a)}h
 \le\nabla f_n(a)\cdot\delta
 \le\frac{f_n(a)-f_n(a-h\delta)}h.
\]
By Lemma~\ref{lem:entropy}, both outer expressions converge to $c$.
Indeed, $h$ was fixed before taking the limit, and affinity of $f$ gives
$f(a+h\delta)-f(a)=hc=f(a)-f(a-h\delta)$.
Thus $\nabla f_n(s)\cdot\delta\to c$ and
$\nabla f_n(t)\cdot\delta\to c$.  Their difference is
$\mathcal D_n$, which proves the claim.
\end{proof}

The argument uses only derivatives in the chord direction. It requires
neither convergence of the full parameter gradients nor differentiability
of $f$ at $s$ or $t$.

\subsection{Coupling the local limits}

Keep these parameters $s,t$ fixed, and let $(X_n,Y_n)$ have the
transport coupling constructed above. By Lemma~\ref{lem:local}, the
laws of the anchored random fields $\cN X_n$ and $\cN Y_n$ are tight
in the countable product space. Their joint laws are tight as well:
the product of two compact sets is compact, and the probability of
leaving this product is at most the sum of the two marginal probabilities
of leaving those sets. We may therefore pass to a subsequence, without
changing notation, and take a
pair of random fields $(g,h)$ with the limiting joint law, so that
\begin{equation}
 (\cN X_n,\cN Y_n)\ \Longrightarrow\ (g,h).
 \label{lim:joint-law}
\end{equation}
Here the arrow denotes weak convergence of joint laws. The laws of
$g$ and $h$ are local limits at parameters $s$ and $t$, respectively;
probabilities and expectations involving them refer to this coupling.
Rhombus differences are invariant under anchoring and continuous in
finitely many heights, so Lemma~\ref{lem:local} and the local geometric
results apply to each marginal law. Almost surely, every source and
target slack is strictly positive and \eqref{acc:support} holds for
every rhombus. The expected slack in each orientation is the
corresponding source or target parameter.

The transport map enters this weak-convergence argument through
\eqref{ot:finite-shift-bound}: for each fixed perturbation and rhombus
observable, the expected error tends to zero. Separate affine anchoring
of the two random fields leaves these observables unchanged.

Recall that
\[
 \cC_s(g)=\left\{u:\Z^2\to\R:
   \supp u\text{ is finite and }
   \Delta_i(g+u)(z)\le s_i\text{ for all }i,z\right\}.
\]
This set is unchanged when an affine function is added to $g$.

\subsection{Transferring all finite perturbations}

For each fixed perturbation, the finite-shift estimate controls the
probability that a feasible source perturbation violates a target
constraint. We first pass this estimate to the weak limit with a
strict source margin. A countable intersection and rational
approximation will then give transfer of every finite perturbation
on one event of probability one.

\begin{proposition}[Transfer of all finite perturbations]
\label{lim:transfer}
For the joint limit in \eqref{lim:joint-law},
\begin{equation}
 \cC_s(g)=\cC_t(h)\qquad\text{almost surely}.
 \label{lim:equal-sets}
\end{equation}
\end{proposition}

\begin{proof}
We divide the proof into several steps.\\
\emph{Step 1: a fixed rational perturbation.}
Fix a finite nonempty set $S\subset\Z^2$ and a rational-valued
function $u$ supported in $S$.  Let $R(S)$ be the finite collection of
rhombus stencils meeting $S$, including stencils on which
$\Delta_i u(z)=0$.  For all sufficiently large $n$, these sites and
stencils embed injectively in the torus.  Outside $R(S)$ the
perturbation has zero rhombus difference.
Using the whole family $R(S)$ keeps the affected constraints fixed
when $u$ is later replaced by a nearby function supported in $S$.

We define 
\[
 m_n(u)=\min_{(i,z)\in R(S)}
          \bigl(s_i-\Delta_iX_n(z)-\Delta_i u(z)\bigr).
\]
Since $X_n$ is already feasible and
$\Delta_i\Pi_nu=\Delta_i u$, the event $m_n(u)\ge0$ is exactly the
event $X_n+\Pi_nu\in K_n$.  On this event, apart from the null
shifted-boundary event handled in Lemma~\ref{ot:finite-shift}, the
point $T_n(X_n+\Pi_nu)$ belongs to $L_n$.  For every
$e=(i,z)\in R(S)$, its constraint is therefore at most $t_i$.
Any excess of $Y_n+u$ over this target bound is controlled by the
difference between $Y_n+\Pi_nu$ and that feasible transported point:
\begin{align}
 \bigl[\Delta_iY_n(z)+\Delta_i u(z)-t_i\bigr]_+
 &\le
 \left|\Delta_i\bigl(
    T_n(X_n+\Pi_nu)-Y_n-\Pi_nu\bigr)(z)\right|,
 \label{lim:violation}
\end{align}
where $r_+=\max\{r,0\}$.  Applying Markov's inequality and
\eqref{ot:finite-shift-bound} with the rhombus functional gives, for
every $\eta,\eps>0$,
\begin{align}
 &\PP\bigl(m_n(u)>\eta,
      \ \Delta_iY_n(z)+\Delta_i u(z)-t_i>\eps\bigr)
       \nonumber\\
 &\hspace{3em}\le
       \frac{4\lVert u\rVert_1}{\eps}
                \sqrt{M\mathcal D_n}
       \longrightarrow0.
 \label{lim:probability-bound}
\end{align}
The inclusion $\{m_n(u)>\eta\}\subset\{m_n(u)\ge0\}$ allows us
to use the finite-shift estimate. The strict source margin also makes
this event open in the local coordinates.

\emph{Step 2: passage to the joint local limit.}
For a perturbation $v$ supported in the fixed set $S$, write
\[
 m(v)=\min_{(i,z)\in R(S)}\bigl(s_i-\Delta_i(g+v)(z)\bigr).
\]
For fixed $u$, $\eta$, and $\eps$, the event in
\eqref{lim:probability-bound} is an open cylinder event in the anchored
source and target coordinates: its defining functions are continuous
in finitely many heights, and the inequalities are strict. The
Portmanteau theorem and \eqref{lim:joint-law} therefore give
\begin{align*}
 &\PP\bigl(m(u)>\eta,\ \Delta_i(h+u)(z)>t_i+\eps\bigr)\\
 &\quad\le\liminf_{n\to\infty}
 \PP\bigl(m_n(u)>\eta,\ \Delta_i(Y_n+u)(z)>t_i+\eps\bigr)=0.
\end{align*}
Taking the countable intersection over positive rational
$\eta,\eps$ and the finitely many $e\in R(S)$ yields, almost surely,
\begin{equation}
 \min_{(i,z)\in R(S)}
       \bigl(s_i-\Delta_i(g+u)(z)\bigr)>0
 \quad\Longrightarrow\quad u\in\cC_t(h).
 \label{lim:strict-transfer}
\end{equation}
Target constraints outside $R(S)$ remain valid because the
perturbation does not change them. Indeed, every strictly positive
source margin exceeds some positive rational $\eta$, and every
strict target violation exceeds some positive rational $\eps$.
The displayed zero-probability events therefore exclude all failures
of \eqref{lim:strict-transfer} for this $u$.

\emph{Step 3: one event and arbitrary real perturbations.}
There are countably many pairs consisting of a finite set $S$ and a
rational-valued function supported in $S$.  Hence there is one event
of probability one on which \eqref{lim:strict-transfer} holds for
all such pairs and all original source and target slacks are positive.
On this event, fix a realization of $(g,h)$. The remaining
inclusion argument is deterministic. Let $u\in\cC_s(g)$ be any real-valued perturbation
with finite support contained in $S$.  The case $u=0$ is
immediate. We first contract toward the zero perturbation, whose
relevant source inequalities are all strict; see
Figure~\ref{fig:rational-transfer}. For $0<\lambda<1$ and every
$(i,z)\in R(S)$,
\begin{align*}
 s_i-\Delta_i(g+\lambda u)(z)
 &=(1-\lambda)\bigl(s_i-\Delta_i g(z)\bigr)
       +\lambda\bigl(s_i-\Delta_i(g+u)(z)\bigr)\ >0.
\end{align*}
The minimum $m(\lambda u)$ of these finitely many slacks is positive.
More quantitatively,
\[
 m(\lambda u)\ge(1-\lambda)
    \min_{(i,z)\in R(S)}\bigl(s_i-\Delta_i g(z)\bigr)>0.
\]
The contraction is what supplies a strict source margin even if $u$
itself saturates one or more source constraints.

\begin{figure}[htbp]
\centering
\begin{tikzpicture}[scale=1.3,every node/.style={font=\small}]
\filldraw[fill=inkblue!5,draw=softgray,line width=.7pt]
 (-2,-1.1)--(1.5,-1.1)--(2,.4)--(1.1,1.6)--(-1.5,1.3)--(-2,.1)--cycle;
\node at (0,1.95) {Perturbations supported in $S$};
\node[softgray] at (-.9,.55) {admissible};
\fill[inkblue!16] (.69,.36) rectangle (1.17,.84);
\draw[inkblue,dashed,line width=.6pt] (.69,.36) rectangle (1.17,.84);
\draw[inkblue,line width=.8pt] (0,0)--(1.55,1);
\fill (0,0) circle (1.6pt);
\node[below left] at (0,0) {$0$};
\fill[inkblue] (.93,.6) circle (1.8pt);
\draw[softgray,line width=.5pt] (.88,.65)--(.4,1.08);
\node[above] at (.4,1.08) {$\lambda u$};
\fill[inkblue] (1.55,1) circle (1.8pt);
\node[above right] at (1.55,1) {$u$};
\fill (1.1,.43) circle (1.2pt);
\fill (.98,.55) circle (1pt);
\draw[softgray,line width=.5pt] (1.1,.43)--(1.75,-.08);
\node[below] at (1.75,-.08) {$u_k$};
\draw[softgray,-stealth,line width=.5pt] (2.25,.32)--(1.17,.6);
\node[anchor=west,align=left] at (2.35,.32)
 {Positive slack at $\lambda u$\\keeps nearby rational\\perturbations admissible.};
\end{tikzpicture}
\caption{A two-dimensional schematic of the admissible set in
$\R^S$, the space of perturbations supported in $S$, as used in Step~3.
The zero perturbation is an interior point because only finitely
many constraints meet $S$ and all their original slacks are positive.
Contracting $u$ to $\lambda u$, with $0<\lambda<1$, creates room for
rational approximants $u_k$. The proof first lets $k\to\infty$ for fixed
$\lambda$ and then lets $\lambda\uparrow1$.}
\label{fig:rational-transfer}
\end{figure}
Approximate
$\lambda u$ uniformly on $S$ by rational-valued functions $u_k$
supported in $S$.  Because each rhombus operator has total absolute
coefficient sum $4$,
\[
 |\Delta_i(u_k-\lambda u)(z)|
       \le4\lVert u_k-\lambda u\rVert_\infty.
\]
For sufficiently large $k$, the approximation error is below
$m(\lambda u)/8$. Every relevant source slack of $g+u_k$ is then
at least $m(\lambda u)/2>0$, so
\eqref{lim:strict-transfer} gives $u_k\in\cC_t(h)$.  Passing to the
limit in the finitely many affected target inequalities proves
$\lambda u\in\cC_t(h)$.  Letting $\lambda\uparrow1$ and using
closedness of those inequalities then gives $u\in\cC_t(h)$.
Strict source margins permit passage through the open events in
Step~2; the final target admissibility is recovered using closed
linear inequalities in the finite-dimensional space $\R^S$.
We have proved $\cC_s(g)\subset\cC_t(h)$.

\emph{Step 4: the reverse inclusion.}
The reverse transport sends $Y_n$ to $X_n$ almost surely and satisfies
the reverse estimate in Lemma~\ref{ot:finite-shift}.  Repeat the same
argument, with $s,t$ interchanged and $M'$ in place of $M$, along the
same joint subsequence \eqref{lim:joint-law}.  It gives
$\cC_t(h)\subset\cC_s(g)$ on another event of probability one.
Their intersection proves \eqref{lim:equal-sets}.
\end{proof}

Equation~\eqref{lim:equal-sets} holds for the entire perturbation
sets on one event of probability one. On this event, the values and
support of a chosen perturbation may depend on the realized fields;
no measurable selection is needed.

\FloatBarrier
\subsection{Identification of the parameters}

Accessibility recovers each slack from the set of admissible finite
perturbations. Since transfer makes these sets equal almost surely,
the corresponding slacks are equal almost surely. Their expectations
then identify the parameters.

\Needspace{10\baselineskip}
\begin{proof}[Proof of Theorem~\ref{thm:main}]
Suppose that $\sigma$ is not strictly convex.  Since $\sigma$ is
convex, equality at an interior point of a nontrivial chord implies
affinity on that whole chord.  Indeed, subtract its affine endpoint
interpolation.  The resulting convex function is nonpositive on the
chord and zero at its endpoints; if it were negative anywhere but
zero at an interior point, expressing that zero point as a convex
combination of a negative point and the appropriate endpoint would
contradict convexity.  Thus $f=-\sigma$ has a nontrivial affine
segment.

Choose distinct $s,t$ strictly inside this segment.
Lemma~\ref{lim:slopes} gives $\mathcal D_n\to0$, and the preceding
construction provides a coupling $(g,h)$ of the two local limits
satisfying \eqref{lim:equal-sets}. On the same event of probability one,
\eqref{acc:support} holds for both random fields.
For every fixed rhombus $(i,z)$ we therefore have
\begin{align*}
 s_i-\Delta_i g(z)
 &=\max_{u\in\cC_s(g)}\Delta_i u(z)\\
 &=\max_{u\in\cC_t(h)}\Delta_i u(z)
   =t_i-\Delta_i h(z).
\end{align*}
The maxima agree because they are taken over identical sets; we do
not select a random maximizer. The slacks are integrable, and their
expectations are preserved by Lemma~\ref{lem:local}, giving
\[
 \E\bigl(s_i-\Delta_i g(z)\bigr)=s_i,
 \qquad
 \E\bigl(t_i-\Delta_i h(z)\bigr)=t_i.
\]
Taking expectations proves $s_i=t_i$ for $i=0,1,2$, contradicting
$s\ne t$. These are the unconditional slack expectations preserved
by Lemma~\ref{lem:local} under the two marginal laws. The conditional
densities in Proposition~\ref{geo:homogenization} may still be random.
This proves strict convexity on $(0,\infty)^3$.
\end{proof}

Strict convexity follows from the preserved slack expectations for
arbitrary local limits; uniqueness or ergodicity of their laws is not
required. The accessibility construction is qualitative, since the
support of its perturbation may depend on the realized field and the
chosen rhombus. The next section extracts
uniform gaps at fixed parameter separation. An effective modulus on
normalized compact parameter sets and differentiability of $\sigma$
remain open here. A uniform positive Hessian lower bound on the whole
orthant would be incompatible with $\sigma(ca)=\sigma(a)-\log c$.

\section{Consequences of strict convexity}
\label{cons:section}

We first combine Theorem~\ref{thm:main} with the existing periodic
concentration theorem and a deterministic interpolation estimate.
We then record entropy gaps, curvature stability, and duality
consequences. The final proposition uses conservation of periodic
curvature to control the full curvature measures, heights, and weak
gradients of near minimizers, uniformly on compact parameter sets. Constants obtained from strict convexity are
qualitative: they are positive at each fixed parameter separation,
without an explicit modulus as that separation tends to zero.

\subsection{Concentration of periodic heights and first differences}

The probabilistic input gives small height fluctuations. The curvature
constraints then turn height control into first-difference control by
an estimate that holds for every admissible configuration. A uniform
deterministic bound supplies the moment conclusion, and affine
interpolation gives the continuum formulation.

\begin{proof}[Proof of Corollary~\ref{cons:concentration}] We will proceed as follows.\\
\emph{Step 1: obtain height concentration.}
Narayanan~\cite[Theorem~7.3 and equation~(7.2)]{Narayanan2025}
proves \eqref{cons:eq:concentration} whenever the surface tension is
strictly convex at the fixed parameter. In that paper the limiting
volume root is denoted by $\mathbf f(a)$ and uses the exponent
$1/(n^2-1)$. With the normalization of \eqref{eq:polytopes},
\[
 \log\mathbf f(a)
 =\lim_{n\to\infty}\frac{\log V_n(a)}{n^2-1}
 =f(a),
\]
so its surface tension agrees with $\sigma$.
For the ordered normalization used there, first permute the orientations
by the lattice symmetries in Section~\ref{sec:setup}, then replace
$a$ by $2a/m$, where $m=\min_i a_i$. Multiplication of heights by
$2/m$ changes the threshold $\eps n^2$ to $(2\eps/m)n^2$.
Theorem~\ref{thm:main} supplies the required strict convexity for every
positive $a$.

\emph{Step 2: control slopes by the height oscillation.}
The passage from heights to first differences uses an elementary
semiconcavity estimate, as in the related interpolation argument of
\cite[Lemma~5.16]{Narayanan2025}. We give it in the present
normalization. Set
\[
 A_1=a_0+a_1,\qquad A_2=a_1+a_2.
\]
By \eqref{alg:second-differences}, every $u\in P_n(a)$ satisfies
$D_{e_j}^2u\le A_j$. Fix a row with base point $z$ and write
$v(k)=u(z+ke_j)$ and $d_k=v(k+1)-v(k)$.
The inequality $d_{k+1}-d_k\le A_j$ limits how quickly a slope
can increase. Thus a large positive $d_k$ forces nearby preceding
increments to remain positive, while a large negative $d_k$ forces
nearby following increments to remain negative. Summing in the two directions gives,
for $1\le m\le n$,
\begin{align*}
 v(k+1)-v(k-m+1)&\ge m d_k-\frac{A_jm(m-1)}2,\\
 v(k+m)-v(k)&\le m d_k+\frac{A_jm(m-1)}2.
\end{align*}
Consequently,
\begin{equation}
 \|D_{e_j}u\|_\infty
 \le\frac{2\|u\|_\infty}{m}+\frac{A_j(m-1)}2,
 \qquad 1\le m\le n.
 \label{cons:eq:discrete-interpolation}
\end{equation}
When $m=n$, both endpoint differences in the preceding sums are
zero, so periodicity gives the sharper bound
\begin{equation}
 \|D_{e_j}u\|_\infty\le\frac{A_j(n-1)}2.
 \label{cons:eq:periodic-gradient-bound}
\end{equation}
If $H=\|u\|_\infty>0$, put $r=2\sqrt{H/A_j}$.
For $\lceil r\rceil\le n$, take $m=\lceil r\rceil$ in
\eqref{cons:eq:discrete-interpolation}: its two terms are at most
$\sqrt{A_jH}$ each. If $\lceil r\rceil>n$, then $r>n$,
and \eqref{cons:eq:periodic-gradient-bound} gives an even smaller
bound. Including the case $H=0$, we obtain
\begin{equation}
 \frac{\|D_{e_j}u\|_\infty}{n}
 \le2\sqrt{A_j\frac{\|u\|_\infty}{n^2}}.
 \label{cons:eq:square-root-interpolation}
\end{equation}
Thus \eqref{cons:eq:concentration} implies convergence of each
normalized gradient norm to zero in probability.

\emph{Step 3: use a uniform bound to obtain moments.}
To pass to moments, any two sites can be joined using at most
$n-1$ steps in each coordinate direction. Since $u$ has mean zero,
\eqref{cons:eq:periodic-gradient-bound} therefore gives
\[
 \frac{\|u\|_\infty}{n^2}
 \le\frac{(A_1+A_2)(n-1)^2}{2n^2},\qquad
 \frac1n\sum_{j=1}^2\|D_{e_j}u\|_\infty
 \le\frac{(A_1+A_2)(n-1)}{2n}.
\]
The nonnegative random variable inside parentheses in
\eqref{cons:eq:gradient-moments} is consequently bounded by
$A_1+A_2$, uniformly in $n$. Its convergence to zero in probability
implies convergence of every finite moment, proving
\eqref{cons:eq:gradient-moments}.

\emph{Step 4: identify the norm of the interpolated field.}
Finally, an affine function on a triangle attains its maximum and
minimum at vertices, and each partial derivative of the interpolant
is a coordinate edge difference divided by $n$. Every coordinate
edge occurs in an adjacent triangle. Hence
\[
 \|\widehat X_n\|_\infty=n^{-2}\|X_n\|_\infty,
 \qquad
 \|\partial_j\widehat X_n\|_\infty
   =n^{-1}\|D_{e_j}X_n\|_\infty,
\]
where the partial derivatives are weak derivatives. This proves
the stated $W^{1,\infty}$ formulation.
\end{proof}

The concentration statements concern each fixed $a$ and each fixed
$\eps>0$; no uniform rate in $a$ is asserted. The first-difference
and moment conclusions use deterministic interpolation and boundedness;
they introduce no additional probabilistic hypothesis. The stronger
$n^{7/4+\eps}$ height concentration statement in
\cite[Theorem~7.5]{Narayanan2025} requires an additional cone condition
on a supergradient of the limiting volume root. Strict convexity alone
does not verify that condition.

\subsection{Uniform entropy gaps and exponential volume gain}

For $a,b\in(0,\infty)^3$ and $0<\theta<1$, write
\begin{equation}
 \Gamma_\theta(a,b)
 =(1-\theta)\sigma(a)+\theta\sigma(b)
       -\sigma((1-\theta)a+\theta b).
 \label{cons:eq:gap}
\end{equation}
This is also the gain in $f$ at the interpolated parameter over the
linear interpolation of its endpoint values.  It is positive whenever
$a\ne b$.  Compactness makes that positivity uniform when the
parameters stay a fixed distance apart.

\begin{proposition}[A uniform gap for separated parameters]
\label{cons:uniform-gap}
Let $K\Subset(0,\infty)^3$ be compact and convex, let
$0<r\le\operatorname{diam}K$, and let $0<\eta\le1/2$.
Then
\begin{equation}
 c_{K,r,\eta}
 :=\min_{\substack{a,b\in K,\ |a-b|\ge r\\
                         \eta\le\theta\le1-\eta}}
             \Gamma_\theta(a,b)>0,
 \label{cons:eq:uniform-gap}
\end{equation}
where $|\cdot|$ denotes the Euclidean norm on parameter
space.  There is $n_0=n_0(K,r,\eta)$ such that, for every $n\ge n_0$
and every triple in \eqref{cons:eq:uniform-gap},
\begin{equation}
 V_n((1-\theta)a+\theta b)
 \ge \exp\!\left(\tfrac12 c_{K,r,\eta}n^2\right)
        V_n(a)^{1-\theta}V_n(b)^\theta.
 \label{cons:eq:volume-gain}
\end{equation}
\end{proposition}

\begin{proof}
The set of triples in \eqref{cons:eq:uniform-gap} is nonempty and
compact.  Lemma~\ref{lem:entropy} makes $\Gamma_\theta(a,b)$
continuous, and Theorem~\ref{thm:main} makes it positive throughout
that set.  Its minimum is therefore positive.

Let $\delta_n=\sup_{a\in K}|f_n(a)-f(a)|$.  Convexity of $K$ and
Lemma~\ref{lem:entropy} give $\delta_n\to0$ and
\begin{align*}
 &f_n((1-\theta)a+\theta b)
       -(1-\theta)f_n(a)-\theta f_n(b)\\
 &\hspace{25mm}\ge \Gamma_\theta(a,b)-2\delta_n
       \ge c_{K,r,\eta}-2\delta_n.
\end{align*}
Choose $n_0$ so that $\delta_n\le c_{K,r,\eta}/4$ for all
$n\ge n_0$, multiply by $n^2$, and exponentiate.
\end{proof}

The gain in \eqref{cons:eq:volume-gain} is exponential in the number
of sites, with qualitative constants $c_{K,r,\eta}$ and $n_0$.
A quadratic bound
$\Gamma_\theta(a,b)\ge C_K\theta(1-\theta)|a-b|^2$
would require additional information beyond strict convexity.

\subsection{Stability of curvature fields}

The same gap controls how much two curvature fields can disagree when
their integrated convexity defect is small.  This application concerns
the curvature vectors themselves and requires no differentiability of
$\sigma$.

\begin{corollary}[Integrated Jensen-gap stability]
\label{cons:field-stability}
Let $\Omega\subset\R^2$ be measurable with finite area, and let
$K\Subset(0,\infty)^3$ be compact and convex.  Suppose
$A,B:\Omega\to K$ are measurable.  Fix $0<\eta\le1/2$ and
$\theta\in[\eta,1-\eta]$, and define
\begin{equation}
 \mathcal J_\theta(A,B)
 =\int_\Omega \Gamma_\theta(A(x),B(x))\,dx.
 \label{cons:eq:integrated-gap}
\end{equation}
For every $0<r\le\operatorname{diam}K$,
\begin{equation}
 \bigl|\{x\in\Omega:|A(x)-B(x)|\ge r\}\bigr|
 \le \frac{\mathcal J_\theta(A,B)}{c_{K,r,\eta}}.
 \label{cons:eq:disagreement}
\end{equation}
Moreover, for every $1\le q<\infty$,
\begin{equation}
 \|A-B\|_{L^q(\Omega)}^q
 \le r^q|\Omega|
       +(\operatorname{diam}K)^q
          \frac{\mathcal J_\theta(A,B)}{c_{K,r,\eta}}.
 \label{cons:eq:lp-stability}
\end{equation}
Consequently, if $A_k,B_k$ take values in the same $K$ and
$\mathcal J_{\theta_k}(A_k,B_k)\to0$ with
$\theta_k\in[\eta,1-\eta]$, then $A_k-B_k\to0$ in measure and in
$L^q(\Omega)$ for every finite $q\ge1$.
\end{corollary}

\begin{proof}
The integrand in \eqref{cons:eq:integrated-gap} is nonnegative and is
at least $c_{K,r,\eta}$ wherever $|A-B|\ge r$.  Integration proves
\eqref{cons:eq:disagreement}.  Split the integral of $|A-B|^q$
between that set and its complement to obtain
\eqref{cons:eq:lp-stability}.  For the last assertion, first keep
$r>0$ fixed and let $k\to\infty$, then let $r\downarrow0$.
If $K$ is a singleton, all conclusions hold trivially because $A=B$
almost everywhere.
\end{proof}

For example, let $\mathcal A$ be a convex class of measurable
$K$-valued fields, and suppose $A_*\in\mathcal A$ minimizes
$\mathcal E(A)=\int_\Omega\sigma(A(x))\,dx$.  For any
$A\in\mathcal A$, admissibility of the midpoint gives
\begin{equation}
 \mathcal E(A)-\mathcal E(A_*)
 \ge 2\mathcal J_{1/2}(A,A_*)
 \ge 2c_{K,r,1/2}
       \bigl|\{x:|A(x)-A_*(x)|\ge r\}\bigr|.
 \label{cons:eq:energy-excess}
\end{equation}
Thus any near minimizer in this class has curvature close to $A_*$
in the sense of \eqref{cons:eq:disagreement} and
\eqref{cons:eq:lp-stability}.  This assertion assumes that a minimizer
exists; strict convexity does not itself prove existence or compactness
of a class of height functions.
For periodic continuum hives, the conserved curvature masses give
the stronger conclusion of Proposition~\ref{cons:periodic-rigidity}:
no compact density range is needed, singular curvature is controlled,
and near minimizers converge uniformly in height and in the essential
supremum norm of their weak gradients. In that proposition, compactness
is imposed only on
the mean parameter $a$ when uniform constants are wanted; the local
curvature density itself may range throughout the positive orthant.

\subsection{A dual parameterization by positive pressures}

A secondary consequence is a well-posed dual variational problem.
For a concave function, write
\[
 \partial^+f(a)
 =\{p\in\R^3:f(b)\le f(a)+p\cdot(b-a)
                         \text{ for all }b\in(0,\infty)^3\}.
\]
These supergradients can be viewed as pressures conjugate to the three
curvature bounds.  The conclusion below gives a unique parameter for
each positive pressure; it does not require the pressure at a given
parameter to be unique.

\begin{proposition}[Uniqueness in the dual variational problem]
\label{cons:dual}
For every $p\in(0,\infty)^3$, the minimum
\begin{equation}
 \Psi(p)=\min_{a\in(0,\infty)^3}\{\sigma(a)+p\cdot a\}
 \label{cons:eq:dual}
\end{equation}
is attained at a unique point $a(p)$.  The map $p\mapsto a(p)$ is
continuous, $\Psi$ is concave and $C^1$, and
\begin{equation}
 \nabla\Psi(p)=a(p),\qquad
 p\cdot a(p)=1,\qquad
 a(cp)=c^{-1}a(p),\quad \Psi(cp)=\Psi(p)+\log c
 \quad(c>0).
 \label{cons:eq:dual-identities}
\end{equation}
Every $p\in\partial^+f(a)$ has strictly positive coordinates, and
\begin{equation}
 p\in\partial^+f(a)\quad\Longleftrightarrow\quad a=a(p).
 \label{cons:eq:dual-supergradient}
\end{equation}
\end{proposition}

\begin{proof}
We break the proof into several steps.\\
\emph{Step 1: keep minimizing sequences away from the boundary and infinity.}
We first record the boundary control needed for attainment.  The
normalized volume bounds recalled in
\cite[Section~3.1, Lemma~1]{Narayanan2025}, together with the orientation
symmetries in Section~\ref{sec:setup} and \eqref{eq:normalization},
give, for $m=\min_i a_i$,
\begin{equation}
 \log(m/2)\le f(a)\le\log(e m).
 \label{cons:eq:boundary-entropy}
\end{equation}
In particular, $\sigma(a)\to+\infty$ as a bounded parameter vector
approaches the boundary of the positive orthant.  At infinity, putting
$R=\sum_i a_i$ and $p_* =\min_i p_i>0$, the same bound gives
\[
 \sigma(a)+p\cdot a\ge -\log(eR)+p_*R\longrightarrow+\infty.
\]
Hence every sublevel set of the objective in
\eqref{cons:eq:dual} is compact in the positive orthant.  Continuity
gives attainment, and strict convexity gives uniqueness.  These
sublevel bounds are uniform when $p$ ranges over a compact subset of
the positive orthant.  A convergent sequence of pressures therefore
has its minimizers in a common compact set; every subsequential limit
minimizes the limiting objective.  Uniqueness proves continuity of
$a(p)$.

\emph{Step 2: differentiate the value and use scaling.}
The infimum of affine functions of $p$ is concave.  The minimizing
property gives, whenever $p+h>0$ coordinatewise,
\[
 h\cdot a(p+h)\le\Psi(p+h)-\Psi(p)\le h\cdot a(p).
\]
Continuity of $a(p)$ proves differentiability and
$\nabla\Psi(p)=a(p)$, with a continuous gradient.
Scaling the polytopes and passing to the limit yields
$\sigma(ca)=\sigma(a)-\log c$.  Substitution in
\eqref{cons:eq:dual} then gives the two scaling identities in
\eqref{cons:eq:dual-identities}.  Minimizing the objective along the
ray $c\mapsto ca(p)$ and differentiating at $c=1$ gives
$p\cdot a(p)=1$.

\emph{Step 3: identify the pressures with supergradients.}
Finally, $f$ is coordinatewise nondecreasing by inclusion of the
polytopes.  It is strictly increasing in each coordinate: equality at
two distinct points of a coordinate segment would, by monotonicity,
make $f$ constant on that segment, contrary to strict concavity.
For $p\in\partial^+f(a)$ and any $t>0$, the supergradient inequality
therefore gives
\[
 p_i\ge\frac{f(a+t e_i^{\mathrm{par}})-f(a)}{t}>0,
\]
where $e_i^{\mathrm{par}}$ denotes the $i$th coordinate vector of parameter
space.  Rearranging the defining supergradient inequality proves
\eqref{cons:eq:dual-supergradient}.
\end{proof}

The $C^1$ regularity in Proposition~\ref{cons:dual} belongs to the
dual function $\Psi$.  It does not establish differentiability of
$\sigma$: distinct positive pressures can, in principle, select the
same parameter $a$.  Likewise, neither dual uniqueness nor
Corollary~\ref{cons:field-stability} asserts uniqueness of an
infinite-volume Gibbs state.

\subsection{Periodic variational rigidity with singular curvature}

Periodicity supplies an additional constraint that is absent for fixed
triangular boundary traces: the total mass of each directional curvature
measure is prescribed. It therefore gives stability of the full
curvature measures, heights, and weak gradients of near minimizers.

The continuum operators corresponding to the three rhombus differences are
\begin{equation}
 \mathcal L_0=\partial_{xx}+\partial_{xy},\qquad
 \mathcal L_1=-\partial_{xy},\qquad
 \mathcal L_2=\partial_{yy}+\partial_{xy}.
 \label{cons:eq:continuum-operators}
\end{equation}
Let $\mathbb T^2=\R^2/\Z^2$ carry Lebesgue measure of total mass one.
Fix $a\in(0,\infty)^3$, and let $u$ be a continuous periodic function
with $\int_{\mathbb T^2}u=0$ such that
\[
 \kappa_i=a_i\,dx-\mathcal L_i u\ge0,\qquad
 \kappa_i=b_i\,dx+\kappa_i^s,\qquad
 S_i=\kappa_i^s(\mathbb T^2),
 \quad i=0,1,2.
\]
Here $b_i$ is the curvature density per unit area, while $\kappa_i^s$
is the singular part and $S_i$ is its total mass. For example, a jump
of the weak gradient can place singular curvature on a curve.
Set $b=(b_0,b_1,b_2)$, $S=(S_0,S_1,S_2)$, and
$\mathcal E_{\rm per}(u)=\int_{\mathbb T^2}\sigma(b)\,dx$.
Although this energy uses only $b$, periodicity fixes the total mass
of each $\kappa_i$. Singular mass therefore changes the mean of the
bulk density; the proof uses this relation to control both parts.
Here $\sigma(c)=+\infty$ for $c\in[0,\infty)^3$ with a zero coordinate.
For a finite signed measure $\mu$ on $\mathbb T^2$, we use the convention
$\|\mu\|_{\rm TV}=|\mu|(\mathbb T^2)$.

\begin{proposition}[Periodic rigidity and stability]
\label{cons:periodic-rigidity}
The unique minimizer of $\mathcal E_{\rm per}$ in this class is $u=0$,
with value $\sigma(a)$.  No hypothesis on the singular curvature is
required.  More precisely, choose $p\in\partial^+f(a)$, so that
$p_{\min}:=\min_i p_i>0$, and write
\[
 D_{a,p}(c)=\sigma(c)-\sigma(a)+p\cdot(c-a),
 \qquad c\in(0,\infty)^3.
\]
Write $|v|_1=\sum_{i=0}^2|v_i|$.  For every
$0<r<\min_i a_i$, set
\begin{equation}
 c_{a,p,r}:=\min_{|c-a|_1=r}D_{a,p}(c)>0,
 \qquad C_{a,p,r}:=\max\{r/c_{a,p,r},p_{\min}^{-1}\}.
 \label{cons:periodic-constant}
\end{equation}
Every finite-energy admissible $u$ has nonnegative
excess $\delta_a(u)=\mathcal E_{\rm per}(u)-\sigma(a)$, and
\begin{align}
 \delta_a(u)
 &=p\cdot S+\int_{\mathbb T^2}D_{a,p}(b(x))\,dx,
 \label{cons:periodic-defect}\\
 \sum_i S_i&\le\frac{\delta_a(u)}{p_{\min}},\qquad
 \int_{\mathbb T^2}|b-a|_1\,dx
 \le r+\frac{r}{c_{a,p,r}}\delta_a(u),
 \label{cons:periodic-curvature-stability}\\
 \sum_i\|\kappa_i-a_i\,dx\|_{\rm TV}
 &=\int_{\mathbb T^2}|b-a|_1\,dx+\sum_iS_i
 \le r+C_{a,p,r}\delta_a(u),
 \label{cons:periodic-total-variation}\\
 \|u\|_\infty
 &\le3r+3C_{a,p,r}\delta_a(u).
 \label{cons:periodic-height-stability}
\end{align}
Every continuous admissible $u$ belongs to $W^{1,\infty}$. With
$A_1=a_0+a_1$ and $A_2=a_1+a_2$, its weak derivatives satisfy
\begin{equation}
 \|\partial_j u\|_\infty
 \le\min\left\{\frac{A_j}{2},\,2\sqrt{A_j\|u\|_\infty}\right\},
 \qquad j=1,2.
 \label{cons:periodic-gradient-stability}
\end{equation}
Consequently, any sequence whose energies tend to $\sigma(a)$ has
$b\to a$ in $L^1$, $\kappa_i\to a_i\,dx$ in total variation, and
$u\to0$ in $W^{1,\infty}$. For any nonempty compact
$K\Subset(0,\infty)^3$ and
$0<r<m_K:=\min_{a\in K,\,i}a_i$, the constants
$C_{a,p,r}$ can be bounded uniformly over
$a\in K$ and $p\in\partial^+f(a)$. The curvature densities need not
lie in a fixed compact subset of the positive orthant.
\end{proposition}

The estimates follow a sequence of controls: energy excess bounds
both parts of the curvature measure; the full Hessian then controls
height; and one-sided curvature bounds control the weak gradient.
The last step makes the constants uniform as the mean parameter varies.

\begin{proof}
\emph{Step 1: use the fixed curvature masses to split the energy excess.}
Testing each periodic distribution $\mathcal L_i u$ against the
constant function gives
\begin{equation}
 \kappa_i(\mathbb T^2)=a_i,
 \qquad \int_{\mathbb T^2}b_i\,dx=a_i-S_i.
 \label{cons:periodic-mass}
\end{equation}
The logarithmic bound \eqref{cons:eq:boundary-entropy} makes the
negative part of the energy integrable.  Finite energy forces
$b\in(0,\infty)^3$ almost everywhere.  The supergradient inequality
and strict concavity give $D_{a,p}(c)\ge0$, with equality exactly at
$c=a$.  All coordinates of $p$ are positive by
Proposition~\ref{cons:dual}; a supergradient exists because $f$ is
finite and concave on the open positive orthant.
Integrating the definition of $D_{a,p}$
and using \eqref{cons:periodic-mass} proves
\eqref{cons:periodic-defect}, including nonnegativity of the excess.

\emph{Step 2: convert the convexity defect into full curvature control.}
The defect $D_{a,p}$ is the vertical gap above the supporting plane to
$\sigma$ at $a$ with slope $-p$. We first bound it away from zero on
a small sphere about $a$, then use convexity along rays to control
every point outside that sphere.
The sphere $\{|c-a|_1=r\}$ is a compact subset of the positive
orthant, so continuity and strict positivity give
$c_{a,p,r}>0$.  If $|c-a|_1\ge r$, put
$z=a+r(c-a)/|c-a|_1$.  Convexity and $D_{a,p}(a)=0$ give
\[
 c_{a,p,r}\le D_{a,p}(z)
 \le\frac{r}{|c-a|_1}D_{a,p}(c),
 \qquad
 |c-a|_1\le\frac{r}{c_{a,p,r}}D_{a,p}(c).
\]
This estimate applies to the entire positive orthant; no upper bound
or positive lower bound on the density $b$ is required.  Splitting
between $\{|b-a|_1<r\}$ and its complement yields
\[
 \int_{\mathbb T^2}|b-a|_1\,dx
 \le r+\frac{r}{c_{a,p,r}}
             \int_{\mathbb T^2}D_{a,p}(b)\,dx.
\]
Together with $\sum_iS_i\le p\cdot S/p_{\min}$ and
\eqref{cons:periodic-defect}, this proves
\eqref{cons:periodic-curvature-stability} and the inequality in
\eqref{cons:periodic-total-variation}. Keeping the two contributions
to the energy excess separate explains the maximum in $C_{a,p,r}$:
\begin{align*}
 \int_{\mathbb T^2}|b-a|_1\,dx+\sum_iS_i
 &\le r+\frac{r}{c_{a,p,r}}\int_{\mathbb T^2}D_{a,p}(b)\,dx
          +\frac{p\cdot S}{p_{\min}}\\
 &\le r+C_{a,p,r}\delta_a(u).
\end{align*}
The equality in \eqref{cons:periodic-total-variation} follows
because $(b_i-a_i)\,dx$ and the nonnegative measure $\kappa_i^s$
are mutually singular.

\emph{Step 3: recover the height from the full Hessian.}
To pass from curvature measures to a uniform height bound, we separate
the parts depending on one coordinate from the part involving both.
For completeness, every continuous mean-zero periodic function with
a finite measure Hessian satisfies
\begin{equation}
 \|u\|_\infty\le
 |\partial_{xx}u|(\mathbb T^2)
 +|\partial_{xy}u|(\mathbb T^2)
 +|\partial_{yy}u|(\mathbb T^2).
 \label{cons:periodic-hessian-height}
\end{equation}
For smooth $u$, let $R(y)=\int_0^1u(s,y)\,ds$ and
$C(x)=\int_0^1u(x,t)\,dt$. Both averages have mean zero because $u$
does. Subtracting them leaves a term controlled by the mixed
derivative. The double-centering identity is
\[
 u(x,y)-R(y)-C(x)
 =\int_0^1\!\int_0^1
 \bigl(u(x,y)-u(s,y)-u(x,t)+u(s,t)\bigr)\,ds\,dt.
\]
The fundamental theorem of calculus bounds its absolute value by
$\|\partial_{xy}u\|_{L^1}$.  A one-dimensional mean-zero periodic
function $v$ satisfies $\|v\|_\infty\le\|v'\|_{L^1}
\le\|v''\|_{L^1}$: the first inequality follows by averaging
$v(x)-v(s)$, and the second by applying the same bound to the
mean-zero function $v'$ and then integrating.  Applying this to
$R$ and $C$ proves \eqref{cons:periodic-hessian-height} for smooth
functions.  Periodic mollification, which does not increase the
total variation of any Hessian component and converges uniformly
for continuous $u$, gives the stated measure-valued version.

Write $\mu_i=\kappa_i-a_i\,dx=-\mathcal L_i u$.  Then
\[
 \partial_{xx}u=-\mu_0-\mu_1,
 \qquad \partial_{xy}u=\mu_1,
 \qquad \partial_{yy}u=-\mu_2-\mu_1.
\]
Consequently \eqref{cons:periodic-hessian-height} implies
\[
 \|u\|_\infty
 \le3\sum_i|\mu_i|(\mathbb T^2)
 =3\left(\int_{\mathbb T^2}|b-a|_1\,dx+\sum_i S_i\right).
\]
This proves \eqref{cons:periodic-height-stability}.

\emph{Step 4: control weak gradients by the height oscillation.}
The argument is the continuum counterpart of the row estimate
\eqref{cons:eq:square-root-interpolation}.
For the gradient estimate, the curvature inequalities give
$\partial_{jj}u\le A_j\,dx$ in distributions. Let $u_\varepsilon$
be a periodic mollification and put $H=\|u\|_\infty$.
Then $\partial_{jj}u_\varepsilon\le A_j$ and
$\|u_\varepsilon\|_\infty\le H$. On the periodic lift to $\R^2$,
the one-dimensional Taylor inequality gives, for every $h>0$,
\[
 u_\varepsilon(z\pm he_j)-u_\varepsilon(z)
 \le \pm h\partial_j u_\varepsilon(z)+\frac{A_jh^2}{2}.
\]
The left sides are at least $-2H$, so the two signs give
$|\partial_j u_\varepsilon|\le2H/h+A_jh/2$.
For $H>0$, take $h=2\sqrt{H/A_j}$ to obtain
$|\partial_j u_\varepsilon|\le2\sqrt{A_jH}$.
Taking $h=1$ instead, periodicity makes both left sides zero and
gives $|\partial_j u_\varepsilon|\le A_j/2$.
The case $H=0$ is immediate. The uniformly bounded derivatives
make the uniform limit $u$ Lipschitz. Passing to distributional
derivatives preserves these bounds and proves
\eqref{cons:periodic-gradient-stability}.

\emph{Step 5: make the constants uniform over the mean parameters.}
For uniformity, fix a nonempty compact $K\Subset(0,\infty)^3$.
We keep all supergradients over $K$ in one graph, so no continuous
choice of a pressure is needed.
The supergradient graph
$G_K=\{(a,p):a\in K,\ p\in\partial^+f(a)\}$ is compact and
its pressure coordinates have a common positive lower bound.
Indeed, with $h=m_K/2$,
\[
 \frac{f(a+h e_i^{\rm par})-f(a)}h
 \le p_i\le
 \frac{f(a)-f(a-h e_i^{\rm par})}h.
\]
Both quotients are continuous in $a$, and the first is strictly
positive by coordinatewise strict increase of $f$. Thus the
supergradients are uniformly bounded and uniformly positive.
The graph is closed by continuity in the defining supergradient
inequality. For $0<r<m_K$, it follows that
\begin{equation}
 \begin{aligned}
 p_K&:=\min_{(a,p)\in G_K,\,i}p_i>0,\\
 c_{K,r}&:=\min_{\substack{(a,p)\in G_K\\|c-a|_1=r}}
                   D_{a,p}(c)>0,\qquad
 C_{K,r}:=\max\{r/c_{K,r},p_K^{-1}\}.
 \end{aligned}
 \label{cons:periodic-uniform-constants}
\end{equation}
The second minimum is over a compact set with $c$ in the positive
orthant, and its integrand is strictly positive. Hence
$C_{a,p,r}\le C_{K,r}$ throughout $G_K$.
Taking the excess to zero with $r$ fixed, and then letting
$r\downarrow0$, proves the stability conclusions. If the excess is
zero, the height estimate gives $u=0$, which is admissible and has
energy $\sigma(a)$.
\end{proof}

The number $r$ is a curvature tolerance. For each fixed $r$, small
energy excess bounds the remaining error; after taking that limit,
$r$ can be made arbitrarily small. The following infimum records the
best bound among these choices. We therefore define
\begin{equation}
 \omega_{a,p}(e)=
 \inf_{0<r<\min_i a_i}\{r+C_{a,p,r}e\},\qquad e\ge0.
 \label{cons:periodic-modulus}
\end{equation}
Then $\omega_{a,p}(e)\to0$ as $e\downarrow0$. For every finite-energy
admissible $u$, the norm defined in Section~\ref{sec:setup} satisfies
\begin{align*}
 \sum_i\|\kappa_i-a_i\,dx\|_{\rm TV}
 &\le\omega_{a,p}(\delta_a(u)),\\
 \|u\|_{W^{1,\infty}}
 &\le3\omega_{a,p}(\delta_a(u))
 +2(\sqrt{A_1}+\sqrt{A_2})
       \sqrt{3\omega_{a,p}(\delta_a(u))}.
\end{align*}
Indeed, one first fixes $r$ in \eqref{cons:periodic-modulus}, lets
$e\downarrow0$, and then lets $r\downarrow0$.
For a nonempty compact $K\Subset(0,\infty)^3$, define
\[
 \omega_K(e):=\inf_{0<r<m_K}\{r+C_{K,r}e\},\qquad
 B_K:=\max_{a\in K}
       \bigl(\sqrt{a_0+a_1}+\sqrt{a_1+a_2}\bigr).
\]
The same order of limits gives $\omega_K(e)\to0$ as $e\downarrow0$,
and \eqref{cons:periodic-uniform-constants} yields, uniformly for
finite-energy admissible $u$ with parameter $a\in K$,
\begin{equation}
 \begin{aligned}
 \sum_i\|\kappa_i-a_i\,dx\|_{\rm TV}
 &\le\omega_K(\delta_a(u)),\\
 \|u\|_{W^{1,\infty}}
 &\le3\omega_K(\delta_a(u))
       +2B_K\sqrt{3\omega_K(\delta_a(u))}.
 \end{aligned}
 \label{cons:periodic-uniform-modulus}
\end{equation}
In particular, both errors tend to zero whenever $a_n\in K$ and
$\delta_{a_n}(u_n)\to0$, even if the parameters vary.
Figure~\ref{fig:periodic-curvature-budget} illustrates the conserved
curvature mass and the weak derivative with an explicit periodic function.

\begin{figure}[htbp]
\centering
\begin{tikzpicture}[every node/.style={font=\small}]
  \node at (1.6,4.25) {\textbf{(a)} Curvature};
  \node at (7,4.25) {\textbf{(b)} Height};
  \node at (12.6,4.25) {\textbf{(c)} Weak derivative};

  \fill[inkblue!7] (.2,.55) rectangle (3,3.35);
  \draw[inkblue,thick] (.2,.55) rectangle (3,3.35);
  \foreach \x in {.2,3}
    \draw[inkblue,-stealth,thick] (\x,1.35)--(\x,1.9);
  \foreach \y in {.55,3.35} {
    \draw[inkblue,-stealth,thick] (.6,\y)--(1,\y);
    \draw[inkblue,-stealth,thick] (.85,\y)--(1.25,\y);
  }
  \draw[orange!75!black,line width=1.6pt] (1.6,.55)--(1.6,3.35);
  \node[orange!75!black] at (1.6,3.76) {$S_0=s$};
  \draw[orange!75!black,-stealth] (1.6,3.58)--(1.6,3.37);
  \node at (.72,1.02) {$\mathbb T^2$};
  \node[below left] at (.2,.55) {$0$};
  \node[below] at (1.6,.55) {$\tfrac12$};
  \node[below right] at (3,.55) {$1$};
  \node[left] at (.2,3.35) {$1$};
  \node[anchor=west] at (3.18,.61) {$x$};
  \node at (-.04,3.64) {$y$};
  \node at (1.6,-.18) {$b=(a_0-s,a_1,a_2)$};

  \begin{scope}[shift={(4.9,1.6)},x=4.2cm,y=18cm]
    \draw[softgray,-stealth] (-.025,0)--(1.06,0) node[right] {$x$};
    \draw[softgray,-stealth] (0,-.058)--(0,.113)
      node[above] {$u_s/s$};
    \draw[softgray,densely dotted] (0,{1/12})--(.5,{1/12});
    \draw[orange!75!black,dashed] (.5,{-1/24})--(.5,{1/12});
    \draw[inkblue,line width=1.4pt]
      (0,{-1/24})
      .. controls ({1/6},{-1/24}) and ({1/3},0)
      .. (.5,{1/12})
      .. controls ({2/3},0) and ({5/6},{-1/24})
      .. (1,{-1/24});
    \foreach \x in {0,1}
      \fill[inkblue] (\x,{-1/24}) circle (1.6pt);
    \fill[orange!75!black] (.5,{1/12}) circle (1.9pt);
    \draw[softgray] (-.014,{1/12})--(.014,{1/12});
    \draw[softgray] (-.014,{-1/24})--(.014,{-1/24});
    \node[left] at (-.018,{1/12}) {$\tfrac1{12}$};
    \node[left] at (-.018,{-1/24}) {$-\tfrac1{24}$};
    \node[above left,inner sep=2pt] at (0,0) {$0$};
    \node[below,fill=white,inner sep=1pt] at (.5,-.003) {$\tfrac12$};
    \node[below] at (1,0) {$1$};
  \end{scope}
  \node at (7,-.18) {$\|u_s\|_\infty=s/12$};

  \begin{scope}[shift={(10.5,1.95)},x=4.2cm,y=2.5cm]
    \draw[softgray,-stealth] (-.025,0)--(1.06,0) node[right] {$x$};
    \draw[softgray,-stealth] (0,-.60)--(0,.70)
      node[above] {$\partial_xu_s/s$};
    \draw[softgray,densely dotted] (0,.5)--(.5,.5);
    \draw[softgray,densely dotted] (0,-.5)--(.5,-.5);
    \draw[inkblue,line width=1.4pt] (0,0)--(.5,.5);
    \draw[inkblue,line width=1.4pt] (.5,-.5)--(1,0);
    \foreach \y in {-.5,.5} {
      \draw[inkblue,fill=white,line width=.8pt] (.5,\y) circle (2pt);
      \draw[softgray] (-.014,\y)--(.014,\y);
    }
    \draw[orange!75!black,dashed,-stealth,line width=.9pt]
      (.54,.47)--(.54,-.47);
    \node[orange!75!black,anchor=west,fill=white,inner sep=1pt]
      at (.575,.08) {$-1$};
    \foreach \x in {0,1}
      \fill[inkblue] (\x,0) circle (1.6pt);
    \node[left] at (-.018,.5) {$\tfrac12$};
    \node[left] at (-.018,-.5) {$-\tfrac12$};
    \node[above left,inner sep=2pt] at (0,0) {$0$};
    \node[below,fill=white,inner sep=1pt] at (.5,-.015) {$\tfrac12$};
    \node[below] at (1,0) {$1$};
  \end{scope}
  \node at (12.6,-.18) {$\|\partial_xu_s\|_\infty=s/2$};

  \node[align=center,text width=15.3cm] at (7.35,-1.05)
    {$\displaystyle
      \mathcal E_{\rm per}(u_s)-\sigma(a)
      =\sigma(a_0-s,a_1,a_2)-\sigma(a)
      \ge p_0s>0.$};
\end{tikzpicture}
\caption{Curvature, height, and weak derivative of the explicit periodic
function
$u_s(x,y)=\frac{s}{2}
(\operatorname{dist}(x,\mathbb Z)^2-\frac1{12})$, where $0<s<a_0$.
This function has mean zero. Matching arrows in (a) identify opposite
sides, and the orange seam carries
$\kappa_0^s=s\mathcal H^1\!\restriction_{\{x=1/2\}}$.
The exact profile in (b) is continuous. In (c),
$\partial_xu_s/s=x$ on $(0,1/2)$ and $x-1$ on $(1/2,1)$;
the open points are one-sided values, and the arrow shows the
normalized jump $-1$. Thus the derivative jumps by $-s$, creating
singular curvature of mass $s$. Periodicity leaves bulk curvature
$a_0-s$, which gives the displayed energy cost for any
$p\in\partial^+f(a)$. Since $\partial_yu_s=0$, the displayed norms
also give $\|u_s\|_{W^{1,\infty}}=7s/12$.}
\label{fig:periodic-curvature-budget}
\end{figure}

At an isotropic parameter $a=t(1,1,1)$, averaging a supergradient over
the orientation symmetries and using $p\cdot a=1$ permits the choice
$p=(3t)^{-1}(1,1,1)$. In particular, the singular-mass estimate becomes
the explicit bound
\[
 \sum_iS_i\le3t\bigl(\mathcal E_{\rm per}(u)-\sigma(t,t,t)\bigr).
\]

The moduli $\omega_{a,p}$ and $\omega_K$ are qualitative: their
definitions use positive convexity gaps without explicit lower bounds.
The additional rigidity in this periodic variational problem comes
from the mass identities \eqref{cons:periodic-mass}. Fixed boundary
traces on a triangle do not prescribe these three curvature masses.

\section{Variational rigidity and conditional limit shapes}
\label{var:section}

We now apply Theorem~\ref{thm:main} to the continuum variational
problem and the laws of rescaled random hives. All minimizers have
the same absolutely continuous curvature and the same diagonal trace.
The large-deviation principle then gives convergence in probability
of the diagonal under the boundary assumptions below. For the full
surface, uniqueness follows if one minimizer has an absolutely
continuous curvature measure in at least one orientation. We keep
this additional hypothesis explicit because the bulk term in the
rate functional depends on the curvature density and does not
directly see its singular part.

\subsection{The continuum rate functional}

Let $T=\{(x,y):0\le x\le y\le1\}$ and use the directional
operators \eqref{cons:eq:continuum-operators}. A Lipschitz continuum
hive is a function $h$ on $T$ for which
$\kappa_i[h]:=-\mathcal L_i h$ is a nonnegative Radon measure in
$T^\circ$, for $i=0,1,2$. The sign agrees with the periodic convention:
for a quadratic background $h=-Q_a+u$, one has
$-\mathcal L_i h=a_i-\mathcal L_i u$. Here $h$ is the full height
function, so its curvature is written directly as $-\mathcal L_i h$.
This is the Lipschitz rhombus-concavity
class of \cite[Definitions 4 and 6]{NarayananSheffield2026}.
Indeed, mollifying in the interior and integrating each directional
operator over a parallelogram gives its signed four-corner inequality;
continuity extends that inequality to parallelograms meeting the
boundary.  Conversely, summing the fine-lattice rhombus inequalities against a
nonnegative smooth test function and using discrete summation by parts
gives $-\mathcal L_i h\ge0$ in the sense of distributions.
Write the Lebesgue decomposition as
\begin{equation}
 \kappa_i[h]=a_{h,i}\,dx\,dy+\kappa_i^s[h],\qquad
 a_h=(a_{h,0},a_{h,1},a_{h,2}).
 \label{var:decomposition}
\end{equation}
These three measures determine the full distributional Hessian:
\begin{equation}
 -D^2h=\kappa_0[h]e_1e_1^\top
       +\kappa_1[h](e_1-e_2)(e_1-e_2)^\top
       +\kappa_2[h]e_2e_2^\top.
 \label{var:hessian}
\end{equation}
In particular, every continuum hive is concave.

Let $\alpha,\beta\in C^2([0,1])$ be strongly concave, with both
functions zero at $0$ and $1$, and let $\mathcal H_{\alpha,\beta}$
be the class of continuum hives satisfying
\[
 h(0,y)=\alpha(y),\qquad h(x,1)=\beta(x).
\]
The left and upper boundary traces are prescribed, while the trace
on the diagonal side remains free and contributes its own energy.
For $h\in\mathcal H_{\alpha,\beta}$, put
$\gamma_h(t)=h(t,t)$ and $\nu_h=\gamma_h'$ almost everywhere.
Thus $\nu_h$ is bounded and nonincreasing and
$\int_0^1\nu_h(t)\,dt=0$.  Define
\begin{align}
 \mathcal E(h)&=\int_T\sigma(a_h(x,y))\,dx\,dy,
 \label{var:bulk}\\
 \mathcal B(\nu)&=-2\int_{0<s<t<1}
       \log\!\left(\frac{\nu(s)-\nu(t)}{t-s}\right)\,ds\,dt.
 \label{var:boundary}
\end{align}
Here $\sigma(a)=+\infty$ when a coordinate of $a\in[0,\infty)^3$
vanishes, and $-\log0=+\infty$.  The nonnegative quotient in
\eqref{var:boundary} is the continuum Vandermonde quotient.  With
$\lambda=\alpha'$ and $\mu=\beta'$, the hive rate function is
\begin{equation}
 I_1(h)=\log\bigl(V(\lambda)V(\mu)\bigr)
              +\mathcal B(\nu_h)+2\mathcal E(h),
 \qquad \log V(\nu)=-\mathcal B(\nu).
 \label{var:rate}
\end{equation}
We extend $I_1$ by $+\infty$ outside $\mathcal H_{\alpha,\beta}$ in
$L^\infty(T)$, identifying a continuous hive with its unique
continuous representative.  We use the normalization at speed $n^2/2$ of arXiv version~4,
\cite[Definition 27, equation (7.3), and Theorem 8]{NarayananSheffield2026}.
Its factors of $2$ in the two integral formulas differ from the
corresponding displays in the published
version~\cite{NarayananSheffield2024}.
The denominator in \eqref{var:boundary} is $t-s>0$, consistently
with the decreasing-spectrum convention.

We next check that the rate is well defined and that it attains a
finite minimum. These are the analytic inputs needed before comparing
minimizers or applying the LDP.

\emph{Integrability of the negative parts.}
The volume bounds in \cite[Lemma 6]{NarayananSheffield2024} and
\eqref{eq:normalization} give, for $m=\min_i a_i>0$,
\begin{equation}
 -\log(e m)\le\sigma(a)\le\log(2/m).
 \label{var:log-bounds}
\end{equation}
The curvature measures have finite mass: indeed,
$-\Delta h=\kappa_0[h]+2\kappa_1[h]+\kappa_2[h]$, and the divergence
theorem applied to interior mollifications on inner parallel triangles
bounds this mass by a constant times the Lipschitz norm of $h$;
exhaustion gives the claim.  In view of \eqref{var:log-bounds},
$\sigma(a_h)^-\le1+\sum_i a_{h,i}$, so the negative part of
$\sigma(a_h)$ is integrable.  The negative part of the integrand in
\eqref{var:boundary} is also integrable,
since $\nu_h$ is bounded and $|\log(t-s)|$ is integrable on the
triangle.  Consequently, a finite value of $I_1$ makes both terms
finite and forces $a_h\in(0,\infty)^3$ almost everywhere.

\emph{Compactness and a finite-rate competitor.}
The two fixed boundary profiles give a common Lipschitz bound for
$\mathcal H_{\alpha,\beta}$, by \cite[Lemma 1]{NarayananSheffield2026}.  The
rhombus inequalities and boundary traces are preserved by uniform
limits, so Arzel\`a--Ascoli makes $\mathcal H_{\alpha,\beta}$ compact
in the uniform topology.  The rate $I_1$ is lower semicontinuous by
\cite[Lemmas 42 and 46]{NarayananSheffield2026}.
There is a finite-rate competitor: if
$0<\eps<\min_{[0,1]}\{-\alpha'',-\beta''\}$, then
\[
 h_\eps(x,y)=\alpha(y)+\beta(x)-\eps x(1-y)
\]
has curvature vector
$(-\beta''(x)-\eps,\eps,-\alpha''(y)-\eps)$ in a compact subset
of the positive orthant, and has strongly concave diagonal trace.
Thus the minimum of $I_1$ is attained and finite.

\subsection{Rigidity at the minimum}

The next lemma converts a sign condition on one directional curvature
measure into equality of heights. The three zero boundary traces are
decisive: two rectangles give opposite bounds on the same interior
value. We will apply it to the difference of two minimizers after
identifying their bulk curvature and boundary traces.

\begin{lemma}[One directional measure and three boundary traces]
\label{var:one-direction}
Let $g$ be Lipschitz on $T$, with $g=0$ on $\partial T$.  If
$-\mathcal L_i g$ is a nonnegative distribution for at least one
$i\in\{0,1,2\}$, then $g\equiv0$.
\end{lemma}

\begin{proof}
First suppose $i=1$, so that $\partial_{xy}g\ge0$.  On any rectangle
compactly contained in $T^\circ$, mollify on a neighborhood of the
rectangle, integrate the nonnegative mixed derivative, and let the
mollification scale tend to zero.  Uniform convergence gives the
corresponding four-corner inequality for $g$.

Fix $0<x<y<1$.  Apply this inequality on
$[u,x]\times[y,v]$, with $0<u<x<y<v<1$, and let $u\downarrow0$ and
$v\uparrow1$.  Apply it also on $[u,x]\times[x+\eta,y]$, with
$0<u<x<x+\eta<y<1$, and let $u\downarrow0$ and then $\eta\downarrow0$.
Continuity and the three zero boundary traces give, respectively,
\begin{align*}
 0&\le g(x,1)-g(0,1)-g(x,y)+g(0,y)=-g(x,y),\\
 0&\le g(x,y)-g(0,y)-g(x,x)+g(0,x)=g(x,y).
\end{align*}
Thus $g=0$ in the interior, and hence on $T$.

For $i=0$ or $i=2$, respectively, use the affine bijections of $T$
onto itself and the pullbacks
\[
 G_0(r,s)=g(s-r,s),\qquad
 G_2(r,s)=g(r,1+r-s),\qquad 0\le r\le s\le1.
\]
Both affine maps permute the three sides of $T$, so the pullbacks
have zero boundary traces. For smooth $g$, the chain rule gives
\[
 \begin{aligned}
 \partial_{rs}G_0(r,s)
   &=-(\partial_{xx}g+\partial_{xy}g)(s-r,s),\\
 \partial_{rs}G_2(r,s)
   &=-(\partial_{xy}g+\partial_{yy}g)(r,1+r-s).
 \end{aligned}
\]
Mollification gives the same identities in distributions. Their
right sides are the pullbacks of $-\mathcal L_0g$ and
$-\mathcal L_2g$, respectively, and are therefore nonnegative.
The case already proved applies.
\end{proof}

\begin{proposition}[Rigidity of continuum minimizers]
\label{var:rigidity}
All minimizers of $I_1$ over $\mathcal H_{\alpha,\beta}$ have the same
absolutely continuous curvature vector $a_h$ almost everywhere and the
same diagonal trace $\gamma_h$.  Moreover, if two minimizers $h_0,h_1$
satisfy, for at least one orientation $i$,
\begin{equation}
 \kappa_i^s[h_0]\le\kappa_i^s[h_1],
 \label{var:domination}
\end{equation}
as measures, then $h_0=h_1$.  In particular, if one minimizer has
$\kappa_i^s[h_0]=0$ for at least one $i$, it is the unique minimizer
in the full continuum class.
\end{proposition}

The proof separates the information carried by the two energy terms.
Equality in the bulk term identifies curvature densities; equality
in the boundary term identifies the diagonal trace. The remaining
comparison concerns singular measures, where Lemma~\ref{var:one-direction}
turns the ordering hypothesis into equality of heights.

\begin{proof}
To proceed, we will follow the following steps.
\emph{Step 1: identify the absolutely continuous curvature.}
The class is convex, and both $a_h$ and $\nu_h$ depend linearly on $h$.
Theorem~\ref{thm:main} makes $\mathcal E$ convex, and convexity of
$-\log$ makes $\mathcal B$ convex.  For two minimizers $h_0,h_1$, their
midpoint must therefore be a minimizer, and the two nonnegative Jensen
gaps in \eqref{var:rate} must separately vanish.  The bulk gap is the
integral of
\[
 \frac{\sigma(a_{h_0})+\sigma(a_{h_1})}{2}
       -\sigma\!\left(\frac{a_{h_0}+a_{h_1}}2\right).
\]
It is zero only where $a_{h_0}=a_{h_1}$, by strict convexity and the
almost-everywhere positivity just established.  This proves equality
of the curvature densities.

\emph{Step 2: identify the diagonal trace.}
In the boundary term (see (\ref{var:boundary})), the strict convexity of $-\log$ gives
\[
 \nu_{h_0}(s)-\nu_{h_0}(t)
   =\nu_{h_1}(s)-\nu_{h_1}(t)
 \quad\text{for almost every }0<s<t<1.
\]
Fubini's theorem implies that $\nu_{h_1}-\nu_{h_0}$ is a constant
almost everywhere.  Both functions have integral zero, so that
constant vanishes.  Since $\gamma_{h_0}(0)=\gamma_{h_1}(0)=0$, their
diagonal traces agree everywhere.  This boundary conclusion uses only
convexity of $\sigma$; strict convexity supplies the additional bulk
rigidity.

\emph{Step 3: use the ordering of singular curvature.}
Finally, under \eqref{var:domination}, the difference $g=h_1-h_0$
has zero trace on all three sides and satisfies
\[
 -\mathcal L_i g=\kappa_i^s[h_1]-\kappa_i^s[h_0]\ge0,
\]
in the specified orientation, because its absolutely continuous
curvature vanishes.  Lemma~\ref{var:one-direction} gives $g=0$.
If one minimizer has no singular curvature in that orientation,
domination holds against every other minimizer.
\end{proof}

Thus, for any fixed minimizer $h_*$, the full set of minimizers is
exactly
\begin{equation}
 \left\{h\in\mathcal H_{\alpha,\beta}:
       a_h=a_{h_*}\text{ a.e.},\quad \gamma_h=\gamma_{h_*}\right\}.
 \label{var:minimizer-class}
\end{equation}
The inclusion from right to left follows directly from
\eqref{var:rate}.  Moreover, two distinct minimizers must have
incomparable singular-curvature measures in every orientation:
ordering them in either direction would invoke
Proposition~\ref{var:rigidity}. Whether such distinct minimizers
exist is not settled by this argument.

Figure~\ref{fig:boundary-rigidity} shows the two rectangle inequalities
used in Lemma~\ref{var:one-direction}. They force a difference of
minimizers to vanish once one directional curvature measure has a
fixed sign.

\begin{figure}[htbp]
\centering
\begin{tikzpicture}[x=1cm,y=1cm,every node/.style={font=\small}]
  \begin{scope}
    \node at (2,4.82) {$R_+=[0,x]\times[y,1]$};
    \fill[inkblue!9] (0,2.35) rectangle (1.45,4);
    \draw[inkblue,very thick] (0,0)--(0,4)--(4,4)--cycle;
    \draw[inkblue,dashed,thick] (0,2.35)--(1.45,2.35)--(1.45,4);
    \node[inkblue] at (.65,3.17) {$R_+$};
    \node at (2.65,3.25) {$T$};
    \node[below left] at (0,0) {$(0,0)$};
    \node[above left] at (0,4) {$(0,1)$};
    \node[above right] at (4,4) {$(1,1)$};
    \foreach \p in {(0,2.35),(0,4),(1.45,4)} {
      \fill[inkblue] \p circle (2pt);
    }
    \fill (1.45,2.35) circle (2.2pt);
    \node[below left,inner sep=3pt] at (1.45,2.35) {$(x,y)$};
    \node[align=center,text width=6.7cm] at (2,-.98)
      {$\displaystyle
        g(x,1)-g(0,1)\ge g(x,y)-g(0,y)$\par\smallskip
       $\displaystyle 0\ge g(x,y)$.};
  \end{scope}
  \begin{scope}[shift={(7.2,0)}]
    \node at (2,4.82) {$R_-=[0,x]\times[x,y]$};
    \fill[inkblue!9] (0,1.45) rectangle (1.45,2.35);
    \draw[inkblue,very thick] (0,0)--(0,4)--(4,4)--cycle;
    \draw[inkblue,dashed,thick]
      (0,1.45)--(1.45,1.45)--(1.45,2.35)--(0,2.35);
    \node[inkblue] at (.65,1.9) {$R_-$};
    \node at (2.65,3.25) {$T$};
    \node[below left] at (0,0) {$(0,0)$};
    \node[above left] at (0,4) {$(0,1)$};
    \node[above right] at (4,4) {$(1,1)$};
    \foreach \p in {(0,1.45),(0,2.35),(1.45,1.45)} {
      \fill[inkblue] \p circle (2pt);
    }
    \fill (1.45,2.35) circle (2.2pt);
    \node[above left,inner sep=3pt] at (1.45,2.35) {$(x,y)$};
    \node[below right,inner sep=3pt] at (1.45,1.45) {$(x,x)$};
    \node[align=center,text width=6.7cm] at (2,-.98)
      {$\displaystyle
        g(x,y)-g(0,y)\ge g(x,x)-g(0,x)$\par\smallskip
       $\displaystyle g(x,y)\ge0$.};
  \end{scope}
\end{tikzpicture}
\caption{One directional curvature measure determines a function
with zero boundary trace on $T=\{0\le x\le y\le1\}$.
All three blue sides have value zero. If
$\partial_{xy}g=-\mathcal L_1g\ge0$, the two shaded rectangles give
the displayed increment inequalities. Each rectangle has three
corners on the boundary: $R_+$ gives $g(x,y)\le0$, while $R_-$ gives
$g(x,y)\ge0$. The boundary rectangles are justified by continuity
from interior rectangles. Thus $g=0$, without a concavity assumption
on $g$; see Lemma~\ref{var:one-direction}.}
\label{fig:boundary-rigidity}
\end{figure}
\FloatBarrier

\subsection{Boundary concentration and conditional limit shapes}

For a Lipschitz hive, the condition
$\kappa_i^s[h]=0$ for all $i$ is equivalent to $h\in W^{2,1}(T)$,
by \eqref{var:hessian}.  More generally, $\mathcal E$ is strictly
convex on every convex subclass of
$W^{2,1}(T)\cap\mathcal H_{\alpha,\beta}$ where it is finite.
Indeed, if two densities differ on a set of positive area, integration
of pointwise strict convexity gives a strict inequality.  Otherwise
their difference has zero distributional Hessian, is affine, and is
zero because of the two fixed boundary traces.  Such a class has at most one minimizer, but existence within
that class remains to be proved. Proposition~\ref{var:rigidity}
gives a weaker sufficient condition: if a minimizer of the full problem
has an absolutely continuous curvature measure in one orientation,
then it is unique. This property of a minimizer is an additional
hypothesis beyond Theorem~\ref{thm:main}; the smooth competitor above
does not establish it. Proposition~\ref{var:flat-directions} shows
why strict convexity of the full functional cannot provide a general
uniqueness argument.

To pass from the variational problem to random hives, sample an
augmented hive from the uniform law in
\cite[Theorem 8]{NarayananSheffield2026} and let $h_n$ be its
triangular restriction. The laws below are the induced laws of these
restrictions. Use the boundary sequences
\begin{equation}
 \begin{aligned}
 \lambda_n(j)&=n^2\!\left[\alpha(j/n)-\alpha((j-1)/n)\right],\\
 \mu_n(j)&=n^2\!\left[\beta(j/n)-\beta((j-1)/n)\right],
 \qquad 1\le j\le n.
 \end{aligned}
 \label{var:discrete-boundary}
\end{equation}
Let $\widehat h_n$ be the rescaled height function obtained by
piecewise-affine interpolation on the northeast triangulation of $T$,
with
$\widehat h_n(x,y)=n^{-2}h_n(nx,ny)$ at the vertices
$T\cap n^{-1}\mathbb Z^2$, and set
$\widehat\gamma_n(t)=\widehat h_n(t,t)$.
By the cited theorem, the laws of $\widehat h_n$ satisfy a
large-deviation principle (LDP) at speed $n^2/2$ with rate function
$I_1$. The same LDP holds in $C(T)$ with the uniform norm: this space
embeds isometrically as a closed subspace of $L^\infty(T)$, and each
random function $\widehat h_n$ is continuous. Restriction to the
diagonal is continuous for this norm. The rate is normalized so that
$\min I_1=0$.

The same principle gives both concentration statements below. On a
closed subset of the compact admissible class that contains no
minimizer, the rate has a strictly positive minimum. The LDP then
makes that set exponentially unlikely. For the diagonal, it is enough
that all minimizers have the same trace; for the full surface, the
additional hypothesis gives a single minimizing height.

\begin{corollary}[Concentration of the diagonal trace]
\label{var:diagonal-concentration}
Let $\gamma_*$ be the common diagonal trace of the minimizers of
$I_1$.  Under the boundary assumptions of this section,
$\widehat\gamma_n\to\gamma_*$ uniformly in probability.
More precisely, for every $\delta>0$,
\begin{equation}
 \begin{split}
 \limsup_{n\to\infty}\frac{2}{n^2}
  \log\PP\bigl(\|\widehat\gamma_n-\gamma_*\|_\infty\ge\delta\bigr)
 &\le-d_\delta,\\
 d_\delta:=\inf_{\substack{h\in\mathcal H_{\alpha,\beta}\\
                        \|\gamma_h-\gamma_*\|_\infty\ge\delta}}
                   I_1(h)&>0,
 \end{split}
 \label{var:diagonal-ldp}
\end{equation}
where the infimum of the empty set is $+\infty$.
\end{corollary}

\begin{proof}
By Proposition~\ref{var:rigidity}, every hive with rate zero has
diagonal trace $\gamma_*$. The subset of
$\mathcal H_{\alpha,\beta}$ whose diagonal trace is at uniform
distance at least $\delta$ from $\gamma_*$ is compact.  Lower
semicontinuity therefore makes $d_\delta$ strictly positive unless
that set is empty.  Applying the LDP upper bound to the closed subset
$\{h\in C(T):\|h|_{\mathrm{diag}}-\gamma_*\|_\infty\ge\delta\}$
gives \eqref{var:diagonal-ldp}, because the rate is infinite outside
$\mathcal H_{\alpha,\beta}$.
\end{proof}

Diagonal concentration uses convexity of $\sigma$, strict convexity
of the boundary logarithmic term, and the rate formula and LDP of
\cite{NarayananSheffield2026}. Theorem~\ref{thm:main} also identifies
the bulk curvature density of every minimizer. Together with the
regularity hypothesis below, this gives concentration of the full
rescaled height function.

\begin{corollary}[A conditional continuum limit shape]
\label{var:limit-shape}
Assume that $I_1$ has a minimizer $h_*$ over the full class
$\mathcal H_{\alpha,\beta}$ for which $\kappa_i^s[h_*]=0$ for at least
one $i\in\{0,1,2\}$. For the rescaled random hives with boundary
sequences \eqref{var:discrete-boundary}, $\widehat h_n\to h_*$
uniformly in probability. More precisely, for every $\delta>0$,
\begin{equation}
 \begin{split}
 \limsup_{n\to\infty}\frac{2}{n^2}
  \log\PP\bigl(\|\widehat h_n-h_*\|_\infty\ge\delta\bigr)
 &\le-c_\delta,\\
 c_\delta:=\inf_{\substack{h\in\mathcal H_{\alpha,\beta}\\
                         \|h-h_*\|_\infty\ge\delta}}I_1(h)&>0,
 \end{split}
 \label{var:ldp-concentration}
\end{equation}
with the same empty-set convention.
\end{corollary}

\begin{proof}
Proposition~\ref{var:rigidity} makes $h_*$ the unique minimizer in the
full class, and the rate normalization gives $I_1(h_*)=0$.
Compactness and lower semicontinuity make the infimum over the closed
set in \eqref{var:ldp-concentration} strictly positive unless that
set is empty.  The LDP upper bound now gives
\eqref{var:ldp-concentration}.
\end{proof}

\appendix
\section{Flat directions produced by singular curvature}
\label{var:singular-appendix}

The rate functional can have nontrivial constant-energy segments
even when the local integrand is strictly convex and the boundary
profiles are smooth and strongly concave. We construct such a segment
by changing only singular curvature. Every hive on the segment has
strictly higher rate than a smooth competitor with the same three
boundary traces. The construction therefore demonstrates failure of
strict convexity of the full functional while leaving uniqueness at
its minimum unresolved.

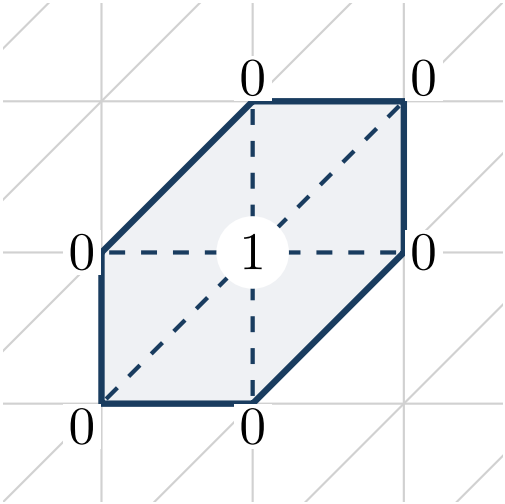
\begin{figure}[htbp]
\centering
\begin{tikzpicture}[x=1cm,y=1cm,every node/.style={font=\small}]
  \begin{scope}[shift={(2,2.2)}]
    \begin{scope}
      \clip (-1.65,-1.65) rectangle (1.65,1.65);
      \foreach \a in {-2,-1,0,1,2} {
        \draw[black!18] (\a,-2)--(\a,2);
        \draw[black!18] (-2,\a)--(2,\a);
      }
      \foreach \a in {-2,-1,0,1} {
        \foreach \b in {-2,-1,0,1} {
          \draw[black!18] (\a,\b)--({\a+1},{\b+1});
        }
      }
    \end{scope}
    \fill[inkblue!7] (-1,-1)--(0,-1)--(1,0)--(1,1)--(0,1)--(-1,0)--cycle;
    \foreach \p in {(-1,-1),(0,-1),(1,0),(1,1),(0,1),(-1,0)} {
      \draw[inkblue,thick,dashed] (0,0)--\p;
    }
    \draw[inkblue,very thick] (-1,-1)--(0,-1)--(1,0)--(1,1)--(0,1)--(-1,0)--cycle;
    \node[circle,fill=white,inner sep=2pt] at (0,0) {$1$};
    \node[below left,fill=white,inner sep=1pt] at (-1,-1) {$0$};
    \node[below,fill=white,inner sep=1pt] at (0,-1) {$0$};
    \node[right,fill=white,inner sep=1pt] at (1,0) {$0$};
    \node[above right,fill=white,inner sep=1pt] at (1,1) {$0$};
    \node[above,fill=white,inner sep=1pt] at (0,1) {$0$};
    \node[left,fill=white,inner sep=1pt] at (-1,0) {$0$};
    \node at (0,-1.95) {Nodal values of $\varphi$};
  \end{scope}
  \node[anchor=west,align=left,text width=7.6cm] at (4.8,3.55)
    {Affine on each triangle:
     \[
       (D^2\varphi)_{\mathrm{ac}}=0,
       \qquad D^2\varphi\ne0.
     \]
     The Hessian is carried by mesh edges.};
  \draw[inkblue,very thick] (4.9,2.15)--(5.8,2.15);
  \node[anchor=west] at (6.0,2.15) {positive normal jump};
  \draw[inkblue,thick,dashed] (4.9,1.62)--(5.8,1.62);
  \node[anchor=west] at (6.0,1.62) {negative normal jump};
  \node[anchor=west,align=left,text width=7.6cm] at (4.8,.63)
    {Positive background edge weights allow both perturbations
     $\pm\eps\varphi$ without changing the absolutely continuous
     curvature density.};
\end{tikzpicture}
\caption{An interior nodal hat on the triangulation used in
Section~\ref{sec:geo}. Its value is one at the central vertex and zero
at every other mesh vertex, and it vanishes outside the six displayed
triangles. Across an edge $e$, its distributional Hessian has the form
$w_e n_e n_e^\top\mathcal H^1\!\restriction_e$.
The scalar $w_e$ is negative on the dashed radial edges and positive
on the solid rim; its magnitude is not encoded by line width.
The perturbation changes the singular curvature while preserving the
absolutely continuous Hessian.}
\label{fig:singular-hat}
\end{figure}

Figure~\ref{fig:singular-hat} shows the local perturbation used in
the construction. Its distributional Hessian is supported on mesh
edges.

\Needspace{14\baselineskip}
\begin{proposition}[Equal-energy competitors with smooth boundary]
\label{var:flat-directions}
There are smooth strongly concave boundary profiles
$\alpha,\beta$ and distinct Lipschitz continuum hives
$h_-,h_+\in\mathcal H_{\alpha,\beta}$ with identical traces on all
three sides of $T$, such that the absolutely continuous curvature
vector is the same for every point of their segment and takes values
in a compact subset of $(0,\infty)^3$.  Consequently $\mathcal E$
and $I_1$ are finite and constant on that segment.  There is also
a smooth hive $h_q$ with the same three boundary traces such that
\begin{equation}
 \mathcal E(h_q)<\mathcal E(h_-)=\mathcal E(h_+),\qquad
 I_1(h_q)<I_1(h_-)=I_1(h_+).
 \label{var:flat-suboptimal}
\end{equation}
\end{proposition}

The construction uses separate sources of curvature. A smooth
quadratic supplies positive curvature per unit area, and a
piecewise-affine interpolant supplies positive curvature on mesh
edges. The nodal hat changes only the latter. This allows two distinct
heights to have the same bulk density and boundary trace.

\begin{proof}
We will proceed with several steps.\\
\emph{Step 1: build the background and the local perturbation.}
Fix $a,b\in(0,\infty)^3$.  On a sufficiently fine translated square
lattice, triangulated by the northeast diagonals as in
Lemma~\ref{geo:edge}, let $P$ be the continuous piecewise-affine
interpolant of $Q_b$.  The edge-Hessian identity shows that each
$\mathcal L_iP$ is a nonnegative measure supported on the edges of
its corresponding orientation, with strictly positive density on
every such edge.  Indeed, on a mesh of spacing $\ell$, those densities
with respect to edge length are
$\ell b_0$, $\ell b_1/\sqrt2$, and $\ell b_2$, respectively.

Choose an interior vertex whose closed nodal star is contained in
$T^\circ$.  Let $\varphi$ be the nodal hat equal to $1$ at that
vertex and $0$ at all other mesh vertices.  Then $\varphi$ is nonzero,
its support is that star, and every $\mathcal L_i\varphi$ is a signed
measure on finitely many mesh edges, with no absolutely continuous
part.  Choose $\chi\in C_c^\infty(T^\circ)$ with $0\le\chi\le1$
and $\chi=1$ on a neighborhood of the closed star.  For constants
$M>0$ and $\eps>0$ to be chosen, set
\[
 F_\pm=M Q_a+\chi P\pm\eps\varphi,
 \qquad h_\pm=-F_\pm+L,
\]
where the same affine function $L$ makes the three vertex values zero.

\emph{Step 2: preserve both parts of the curvature.}
We choose $M$ first to absorb the bounded density errors created by
the cutoff. Once the mesh and this background are fixed, we choose
$\eps$ small enough to preserve the positive edge measures for both
signs of the hat perturbation.
The distributional product rule gives
\begin{equation}
 D^2(\chi P)=\chi D^2P+
 \bigl(PD^2\chi+\nabla\chi\otimes\nabla P
                  +\nabla P\otimes\nabla\chi\bigr)\,dx\,dy.
 \label{var:cutoff-product}
\end{equation}
The matrix in parentheses is bounded and compactly supported.
Since $\mathcal L_iQ_a=a_i$, taking $M$ sufficiently large makes the
absolutely continuous densities of all $\mathcal L_iF_\pm$ bounded
above and bounded strictly away from zero.  Those densities do not
depend on the sign.

The singular parts are
\[
 (\mathcal L_iF_\pm)^s
       =\chi\mathcal L_iP\pm\eps\mathcal L_i\varphi.
\]
On every affected edge, $\chi=1$ and the background measure has
strictly positive constant density.  The absolute edge densities of
$\mathcal L_i\varphi$ are $1/\ell$, $1/(\sqrt2\ell)$, and $1/\ell$
in the three orientations.  Thus, for example,
$0<\eps<\ell^2\min_i b_i$ makes both signs nonnegative
simultaneously.  On every other edge nonnegativity already holds.
Hence $h_\pm$ are continuum hives.

\emph{Step 3: check the boundary traces and the constant energy.}
Near the boundary both compactly supported perturbations vanish, so
the two hives have the common trace of $-M Q_a+L$.  Its second
derivatives along the left, upper, and diagonal sides are,
respectively,
$-M(a_1+a_2)$, $-M(a_0+a_1)$, and $-M(a_0+a_2)$.
Thus the three boundary profiles are smooth and strongly concave.
The hives are distinct because their difference is $-2\eps\varphi$.
Every point of their segment has the same absolutely continuous
curvature and the same boundary trace.  Continuity of $\sigma$ on
compact subsets of the positive orthant makes the common bulk energy
finite, and the common strongly concave diagonal trace makes the
boundary term finite.  The asserted constancy follows.

\emph{Step 4: compare the segment with a lower-energy smooth hive.}
For the strict comparison, set $h_q=-M Q_a+L$.  This smooth hive has
constant curvature $Ma$ and the same three boundary traces.  Let
\[
 S_i=\int_T\chi\,d(\mathcal L_iP),\qquad S=(S_0,S_1,S_2).
\]
Every $S_i$ is strictly positive, since $\chi=1$ near the nodal star
and the background has positive edge weights in every orientation.
Because $\chi P$ is compactly supported in $T^\circ$,
$\int_T\mathcal L_i(\chi P)=0$.  Its singular part is
$\chi\mathcal L_iP$, so the absolutely continuous part has integral
$-S_i$.  The hat has no absolutely continuous curvature.  Hence, using
$|T|=1/2$, the common mean curvature of $h_-$ and $h_+$ is
\[
 \bar a:=2\int_T a_{h_\pm}(x,y)\,dx\,dy=Ma-2S.
\]
Thus the added singular mass is balanced by a decrease in the mean
bulk curvature, because the compactly supported perturbation has
zero total directional curvature. This decrease is the input to the
Jensen comparison below.
The construction makes the pointwise densities uniformly positive;
thus $0<\bar a_i<Ma_i$ for every $i$.  With
$r=\max_i\bar a_i/(Ma_i)\in(0,1)$, Jensen's inequality, coordinatewise
monotonicity of $\sigma$, and logarithmic homogeneity give
\[
 \begin{aligned}
 \mathcal E(h_\pm)
 &\ge\tfrac12\sigma(\bar a)
 \ge\tfrac12\sigma(rMa)\\
 &=\tfrac12\sigma(Ma)-\tfrac12\log r
 >\tfrac12\sigma(Ma)=\mathcal E(h_q).
 \end{aligned}
\]
The boundary terms agree, proving \eqref{var:flat-suboptimal}.
\end{proof}

The example gives flat directions strictly above the minimum. It
neither produces distinct minimizers nor shows that the sufficient
regularity condition in Corollary~\ref{var:limit-shape} is necessary.

\medskip

\textbf{Acknowledgment. } The work of H. N. was supported by the Department of Atomic Energy, Government of India [project
number RTI4014], and by the Infosys-Chandrasekharan virtual center for Random Geometry at
the Tata Institute of Fundamental Research (TIFR). T.V. was partially supported by an AMS--Simons travel grant.
\\
\textbf{Declaration of AI usage.}
OpenAI’s Astra 6.0 suggested the argument
involving the use of the Brenier map for optimal transport and the pointwise ergodic
theorem of Lindenstrauss. During the
process of writing the manuscript we also used an LLM for some supplementary technical arguments
as well as polishing the writing. The authors take
responsibility for its correctness.

\bibliographystyle{plainnat}
\bibliography{references}
\end{document}